\pdfoutput=1
\documentclass[12pt,a4paper,dvipsnames]{amsart}

\usepackage{Mang2026b}

\DeclareMathAlphabet{\originalcal}{OMS}{cmsy}{m}{n}

\title[Half-liberations of $\mathbb{T}$-invariant varieties]{A remark about half-liberations of $\mathbb{T}$-invariant varieties}
\author{Alexander Mang}
\address{Saarland University, Mathematics Department, Saarbrücken, Germany,
  \href{mailto:mang@math.uni-saarland.de}{mang@math.uni-saarland.de}}
\email{\href{mailto:alex@alexandermang.net}{alex@alexandermang.net}}
\urladdr{\href{https://alexandermang.net}{https://alexandermang.net}}
\date{\today} 

\newcommand{\Scoordalg}[1]{\mathcal{O}(#1)}
\newcommand{\Scontfunc}[1]{C(#1)}

\newcommand{\Glength}{\ell}
  
\newcommand{\Glengthalt}{\Glength'}

\newcommand{\Glayer}{\mu}
\newcommand{\GlayerI}[1]{\Glayer_{#1}}

\newcommand{\Gslice}{\nu}
\newcommand{\GsliceI}[1]{\Gslice_{#1}}

\newcommand{\Gpos}{k}

\newcommand{\Gposalt}{\Gpos'}

\newcommand{\Gposaltalt}{\Gpos''}

\newcommand{\Gdegree}{p}
\newcommand{\Gdegreealt}{\Gdegree'}
\newcommand{\GdegreeI}[1]{\Gdegree_{#1}}

\newcommand{\anyind}{i}
\newcommand{\anyindX}[1]{\anyind_{#1}}

\newcommand{\Tsumof}[1]{|#1|}

    \newcommand{\Tslice}{\mathscr{q}}
    
    \newcommand{\TsliceOX}[2]{\Tslice(#1,#2)}
    \newcommand{\TsliceX}[1]{\Tslice(#1,\themod)}
    \newcommand{\Tlayer}{\mathscr{r}}
    
    \newcommand{\TlayerOX}[2]{\Tlayer(#1,#2)}
    \newcommand{\TlayerX}[1]{\Tlayer(#1,\themod)}

\newcommand{\TllS}{\mathscr{d}}

\newcommand{\TllX}[3]{\TllS(#2,#3,#1)}

\newcommand{\Sblack}{\mathnormal{\bullet}}
\newcommand{\Swhite}{\mathnormal{\circ}}
\newcommand{\Sempty}{\emptyset}
\newcommand{\Scolors}{\{\Swhite,\Sblack\}}
\newcommand{\Scolormonoid}{\Sintegersnn\ast\Sintegersnn}
\newcommand{\Scolormulti}[1]{(\Sintegersnn\ast\Sintegersnn)^{\Ssetmonoidalproduct #1}}

\newcommand{\Scolorwreath}[1]{\Scolormulti{#1}\rtimes\Scyclicgroup{#1}}

\newcommand{\auxrelation}{\mathnormal{\curvearrowleft}}
\newcommand{\auxrelationX}{\mathbin{\curvearrowleft}}
\newcommand{\goodrelation}[1]{\mathnormal{\curvearrowleft}^{\wr}_{#1}}
\newcommand{\goodrelationX}[1]{\mathbin{\curvearrowleft}^{\wr}_{#1}}

\newcommand{\leftleadsto}{\reflectbox{$\leadsto$}}
\newcommand{\nleftleadsto}{\reflectbox{$\not\leadsto$}}
\newcommand{\erasableto}{\mathnormal{\leftleadsto}}
\newcommand{\erasabletoX}{\mathbin{\leftleadsto}}

\newcommand{\nerasabletoX}{\mathbin{ \nleftleadsto}}

\newcommand{\Perasableto}[1]{\mathnormal{\leftleadsto^\oplus_{#1}}}
\newcommand{\PerasabletoX}[1]{\mathbin{\leftleadsto^\oplus_{#1}}}

\newcommand{\wrerasableto}[1]{\mathnormal{\leftleadsto^\wr_{#1}}}
\newcommand{\wrerasabletoX}[1]{\mathbin{\leftleadsto^\wr_{#1}}}

  \newcommand{\colsum}{\sigma}
  \newcommand{\colsumX}[1]{\sigma(#1)}
    \newcommand{\Wslice}{\mathsf{n}}
    \newcommand{\WsliceOX}[3]{\Wslice(#1,#2,#3)}
    \newcommand{\WsliceX}[2]{\Wslice(#1,#2,\themod)}
    \newcommand{\Wlayer}{\mathsf{m}}
    \newcommand{\WlayerOX}[3]{\Wlayer(#1, #2,#3)}
    \newcommand{\WlayerX}[2]{\Wlayer(#1, #2,\themod)}
\newcommand{\WllS}{\mathsf{d}}

\newcommand{\WllX}[3]{\WllS(#1,#2,#3)}

\newcommand{\WlengthX}[3]{\mathsf{f}(#1,#2,#3)}
\newcommand{\WinvOX}[4]{\mathsf{p}(#1,#2,#3,#4)}

\newcommand{\circlegroup}{\mathbb{T}}
\newcommand{\Gcompspace}{X}
\newcommand{\thedim}{n}
\newcommand{\themod}{w}

\newcommand{\Mstrings}[1]{M_{#1}}
\newcommand{\descwrmorph}[1]{\varphi^{\sigma}_{#1}}
\newcommand{\descwrmorphX}[2]{\descwrmorph{#1}(#2)}

\begin{document}
\begin{abstract}
  For those closed nc subspaces  $X$ of the free complex sphere
  which are $\mathbb{T}$-invariant Banica and Bichon's proposed nc space $X^{\{w\}}$ 
  can be described quite explicitly at the full $\ast$-polynomial level for any positive integer $w$. This description is remarkably parallel to the  one previously given at the holomorphic polynomial level. 
\end{abstract}
\maketitle
\section{Introduction}
\label{division:intro}
\newcommand{\theorigmod}{w}
\newcommand{\theorigdim}{n}
In \cite{BanicaBichon2017b}, Banica and Bichon defined  in implicit terms a family of operations on a certain class of nc compact spaces and proved that they produced interesting liberations if applied to classical spaces. In the present paper, an explicit description of these  functors is given at the polynomial level in a special case of particularly symmetric not necessarily classical inputs.
\begin{itemize}
    \item  Section~\ref{division:intro-main_result} summarizes this main result for the reader already familiar with \cite{BanicaBichon2017b}.
\item The exact definition of Banica and Bichon's operations is recalled and put into context in Section~\ref{division:intro-context}   below.
\end{itemize}
  \subsection{Main result}
  \label{division:intro-main_result}
  \newcommand{\leftdegree}{p}
  \newcommand{\rightdegree}{q}
  \newcommand{\leftel}{a}
  \newcommand{\leftelI}[1]{\leftel_{#1}}
  \newcommand{\rightel}{b}
  \newcommand{\rightelI}[1]{\rightel_{#1}}
  \newcommand{\anyel}{a}
  \newcommand{\anyelX}[1]{\anyel_{#1}}
  \newcommand{\anyelI}[1]{\anyel_{#1}}  
  \newcommand{\anyelIX}[2]{\anyel_{#1,#2}}
  \newcommand{\Gcounter}{t}
  \newcommand{\theoriglayer}{j}
  \newcommand{\theuniorigdim}{m}
  \newcommand{\theoriradius}{r}    

  For any integers $\themod$ and $\Gpos$ with $1\leq\themod$ let $\TsliceOX{\Gpos}{\themod}$ and $\TlayerOX{\Gpos}{\themod}$ be the unique integers with $\Gpos=(\TsliceOX{\Gpos}{\themod}-1)\themod+\TlayerOX{\Gpos}{\themod}$ and $1\leq  \TlayerOX{\Gpos}{\themod}\leq \themod$.
  For any dimension $\theorigdim\in\Sintegersnn$ with $1\leq \theorigdim$ and any $\circlegroup$\-/invariant closed nc subspace $\Gcompspace$ of the free complex sphere  $S^{\theorigdim-1}_{\Scomps,+}$
the coordinate $\ast$\-/algebra $\Scoordalg{\Gcompspace}$ is $\Sintegers$\-/graded.
 For any such $\Gcompspace$ and any parameter $\theorigmod\in\Sintegersnn$ with $1\leq \theorigmod$ the coordinate $\ast$\-/algebra $\Scoordalg{\Gcompspace^{\{\theorigmod\}}}$ of the closed nc subspace $\Gcompspace^{\{\theorigmod\}}$ of $S^{\theorigdim-1}_{\Scomps,+}$ defined in \cite[Definition~6.9]{BanicaBichon2017b} is isomorphic to the following well\-/defined $\ast$\-/algebra. The underlying complex vector space is the direct sum
  \begin{IEEEeqnarray*}{rCl}
\bigoplus_{\Gdegree\in\Sintegers}\left(  (\Scoordalg{\Gcompspace}_{\TsliceOX{\Gdegree}{\theorigmod}})^{\otimes \TlayerOX{\Gdegree}{\theorigmod}}\otimes (\Scoordalg{\Gcompspace}_{\TsliceOX{\Gdegree}{\theorigmod}-1})^{\otimes (\theorigmod-\TlayerOX{\Gdegree}{\theorigmod})}\right).
\end{IEEEeqnarray*}
If $\GdegreeI{\Gcounter}\in\Sintegers$ and if for any $\theoriglayer\in\{1,\ldots,\theorigmod\}$ the element $\anyelIX{\Gcounter}{\theoriglayer}$ belongs to $\Scoordalg{\Gcompspace}_{\TsliceOX{\GdegreeI{\Gcounter}}{\theorigmod}}$ if $\theoriglayer\leq \TlayerOX{\GdegreeI{\Gcounter}}{\theorigmod}$ and to 
$\Scoordalg{\Gcompspace}_{\TsliceOX{\GdegreeI{\Gcounter}}{\theorigmod}-1}$ otherwise for any $\Gcounter\in\{1,2\}$, then 
\begin{IEEEeqnarray*}{rCl}
\textstyle\left(\bigotimes_{\theoriglayer=1}^{\theorigmod}\anyelIX{1}{\theoriglayer}\right)\left(\bigotimes_{\theoriglayer=1}^{\theorigmod}\anyelIX{2}{\theoriglayer}\right)&=&\textstyle\bigotimes_{\theoriglayer=1}^{\theorigmod}\left(\anyelIX{1}{\theoriglayer}\anyelIX{2}{\TlayerOX{\theoriglayer-\GdegreeI{1}}{\theorigmod}}\right).
\end{IEEEeqnarray*}
And for any $\Gdegree\in\Sintegers$, if for any $\theoriglayer\in\{1,\ldots,\theorigmod\}$ the element $\anyelX{\theoriglayer}$ is in $\Scoordalg{\Gcompspace}_{\TsliceOX{\Gdegree}{\theorigmod}}$ if $\theoriglayer\leq \TlayerOX{\Gdegree}{\theorigmod}$ and in
$\Scoordalg{\Gcompspace}_{\TsliceOX{\Gdegree}{\theorigmod}-1}$ otherwise, then
\begin{IEEEeqnarray*}{rCl}
  \textstyle\left(\bigotimes_{\theoriglayer=1}^{\theorigmod}\anyelX{\theoriglayer}\right)^\ast=  \textstyle\bigotimes_{\theoriglayer=1}^{\theorigmod}\anyelX{\TlayerOX{\theoriglayer+\Gdegree}{\theorigmod}}^\ast.
\end{IEEEeqnarray*}
For any $\anyind\in\{1,\ldots,\theorigdim\}$ the image of the coodinate function $z_{\anyind}$ of $\Scoordalg{S^{\theorigdim-1}_{\Scomps,+}}$ is the element $z_{\anyind}\otimes 1^{\otimes (\theorigmod-1)}$, where $z_{\anyind}$ is now the image of the previous $z_{\anyind}$ in $\Scoordalg{\Gcompspace}$.
\par
In the language of \cite[Section~9.3.1]{Mang2026a}
this confirms  $\Scoordalg{\Gcompspace^{\{\themod\}}}\cong \mathfrak{L}^{\Sintegers}_{\themod,\SvectcatX{\Scomps}}(\Scoordalg{\Gcompspace})$ for such $\Gcompspace$, as claimed there. 
  \subsection{Context}
  \label{division:intro-context}
  
    The operations which are the subject of this ar\-ticle were suggested by Banica and Bichon as a way of producing interesting nc analogs of  compact real algebraic subvarieties of $\Scomps^{\theorigdim}$.
  \subsubsection{Non-commutative subspaces of free spheres}
In \cite{BanicaBichon2017b},  Banica and Bichon studied closed nc subspaces of the \emph{free complex sphere $S^{\theorigdim-1}_{\Scomps,+}$} from \cite{Banica2015}. By definition, $S^{\theorigdim-1}_{\Scomps,+}$ is the formal Gelfand spectrum of the en\-ve\-lo\-ping $C^\ast$\-/algebra $\Scontfunc{S^{\theorigdim-1}_{\Scomps,+}}$ of the universal $\ast$\-/algebra $\Scoordalg{S^{\theorigdim-1}_{\Scomps,+}}$ ge\-ne\-ra\-ted by $\theorigdim$ coordinate functions $z_1,\ldots,z_{\theorigdim}$ with 
  \begin{IEEEeqnarray*}{rCCCl}
\textstyle    \sum_{i=1}^{\theorigdim} z_iz_i^\ast&=&1&=&\textstyle\sum_{i=1}^{\theorigdim} z_i^\ast z_i.  
\end{IEEEeqnarray*}
\par
For any closed nc subspace  $\Gcompspace$ of $S^{\theorigdim-1}_{\Scomps,+}$ the $\ast$\-/subalgebra $\Scoordalg{\Gcompspace}$ of $\Scontfunc{\Gcompspace}$ generated by the images of the coordinate functions $z_1,\ldots,z_{\theorigdim}$ is a quotient $\ast$\-/algebra of $\Scoordalg{S^{\theorigdim-1}_{\Scomps,+}}$. 
How\-e\-ver, the sur\-jec\-ti\-ve  $\ast$\-/algebra mor\-phism from the en\-ve\-lo\-ping $C^\ast$\-/al\-ge\-bra of $\Scoordalg{\Gcompspace}$ to $\Scontfunc{\Gcompspace}$ is ge\-ne\-ral\-ly not in\-jec\-ti\-ve. The spe\-cial $\Gcompspace$ for which this is the case are cal\-led nc \emph{algebraic} subsets of $S^{\theorigdim-1}_{\Scomps,+}$ in \cite[De\-fi\-ni\-tion~1.6]{BanicaBichon2017b}. They are precisely the enveloping $C^\ast$\-/algebras of quotient $\ast$\-/algebras of $\Scoordalg{S^{\theorigdim-1}_{\Scomps,+}}$.
\par
Of course, $S^{\theorigdim-1}_{\Scomps,+}$ is an nc algebraic  subset of itself. A classical example  is given by the \emph{complex sphere $S^{\theorigdim-1}_{\Scomps}$}. In order to obtain $\Scoordalg{S^{\theorigdim-1}_{\Scomps}}$, the $\ast$\-/algebra $\Scoordalg{S^{\theorigdim-1}_{\Scomps,+}}$ needs to be quotiented by the relations $[z_{i_1},z_{i_2}]$ and $[z_{i_1},z_{i_2}^\ast]$ for any indices $i_1,i_2$, where $[\cdot,\cdot]$ is the commutator. If $\theorigdim$ is the square $\theuniorigdim^2$ of a positive integer $\theuniorigdim$, then a further example of an nc algebraic subset of $S^{\theorigdim-1}_{\Scomps,+}$ is a rescaled version of Wang's \emph{free unitary quantum group $U_{\theuniorigdim}^+$} from \cite{Wang1995b}. 
Its classical subspace, a rescaling of the \emph{unitary group $U_{\theuniorigdim}$}, is yet another nc algebraic subset of $S^{\theorigdim-1}_{\Scomps,+}$. 

\subsubsection{\texorpdfstring{$\circlegroup$\-/Invariance}{T-Invariance}}
{
\newcommand{\anycol}{e}
\newcommand{\anycolX}[1]{\anycol_{#1}}
Like its classical subspace $S^{\theorigdim-1}_{\Scomps}$, the free complex sphere $S^{\theorigdim-1}_{\Scomps,+}$ admits an action by the circle group $\circlegroup$. Any $\lambda\in\circlegroup$ acts via the $\ast$\-/morphism with $z_i\mapsto \lambda z_i$ for any index $i$. The action induces a $\Sintegers$\-/grading of $\Scoordalg{S^{\theorigdim-1}_{\Scomps,+}}$ where for any indices $i_1,\ldots,i_{\Glength}$ and any elements $\anycolX{1},\ldots,\anycolX{\Glength}$ of $\{1,\ast\}$ the degree of the $\ast$\-/monomial $z_{i_1}^{\anycolX{1}} \cdots z_{i_{\Glength}}^{\anycolX{\Glength}}$ is given by the difference between the respective numbers of $1$ and $\ast$ among  $\anycolX{1},\ldots,\anycolX{\Glength}$.
\par
A closed nc subspace $\Gcompspace$ of $S^{\theorigdim-1}_{\Scomps,+}$ is called \emph{$\circlegroup$\-/invariant} if the $\circlegroup$\-/action descends from $\Scontfunc{S^{\theorigdim-1}_{\Scomps,+}}$ to $\Scontfunc{\Gcompspace}$. For  such $\Gcompspace$ the coordinate $\ast$\-/algebra $\Scoordalg{\Gcompspace}$ in\-he\-rits the $\Sintegers$\-/grading of $\Scoordalg{S^{\theorigdim-1}_{\Scomps,+}}$.
Besides obviously $S^{\thedim-1}_{\Scomps,+}$ itself, also each of $S^{\thedim-1}_{\Scomps}$ and $U_{\theuniorigdim}$ and $U^+_{\theuniorigdim}$ is $\circlegroup$\-/invariant.
}
\subsubsection{The construction}
Banica and Bichon proposed a  template for potentially interesting operations on the class of closed nc subspaces $\Gcompspace$ of $S^{\theorigdim-1}_{\Scomps,+}$ in \cite[De\-fi\-ni\-tion~6.9]{BanicaBichon2017b}. Explicitly, they suggested to consider for any such $\Gcompspace$ and any positive integer $\theorigmod$ a certain $C^\ast$\-/subalgebra of
\begin{IEEEeqnarray*}{rCl}
 \Scontfunc{\Gcompspace}^{\otimes \theorigmod}\rtimes \Scyclicgroup{\theorigmod}, 
\end{IEEEeqnarray*}
where $\Scyclicgroup{\theorigmod}$ permutes the $\theorigmod$ tensor factors $\Scontfunc{\Gcompspace}$ cyclically. Namely, it was the image $\Scontfunc{\Gcompspace^{\{\themod\}}}$ of the $\ast$\-/algebra morphism from $\Scontfunc{S^{\theorigdim-1}_{\Scomps,+}}$ with 
\begin{IEEEeqnarray*}{rCl}
 z_i& \mapsto & z_{i}\otimes 1^{\otimes (\theorigmod-1)}\otimes \tau 
\end{IEEEeqnarray*}
for any index $i$, where $\tau$ is the canonical generator of $\Scyclicgroup{\theorigmod}$.
\par
This template becomes a definition by fixing an interpretation of   $\Scontfunc{\Gcompspace}^{\otimes \theorigmod}$. Any choice of  tensor product of $C^\ast$\-/algebras results in the same  $\Scoordalg{\Gcompspace^{\{\theorigmod\}}}$, though, the image of the $\ast$\-/algebra morphism from $\Scoordalg{S^{\theorigdim-1}_{\Scomps,+}}$ with $ z_i\mapsto z_{i}\otimes 1^{\otimes (\theorigmod-1)}\otimes \tau$ for any $i$.  For nuclear $\Scontfunc{\Gcompspace}$, in particular for classical $\Gcompspace$, even $\Scontfunc{\Gcompspace^{\{\themod\}}}$ is independent of the choice.
\par
Banica and Bichon asked to find a presentation of $\Scontfunc{\Gcompspace^{\{\theorigmod\}}}$ starting from one of $\Scontfunc{\Gcompspace}$.  In \cite[Theorem~5.4]{BanicaBichon2017b}, they showed that $(S^{\theorigdim-1}_{\Scomps})^{\{\theorigmod\}}$ is the \emph{$\theorigmod$\-/half\-/liberated complex sphere $S^{\theorigdim-1}_{\Scomps,\theorigmod}$} of \cite[De\-fi\-ni\-tion~3.3]{BanicaBichon2017b}. The new relations to be added to $\Scontfunc{S^{\theorigdim-1}_{\Scomps,+}}$ in order to produce $\Scontfunc{S^{\theorigdim-1}_{\Scomps,\theorigmod}}$ are $[z_{i_1}\cdots z_{i_{\theorigmod}},z_{i_{\theorigmod+1}}\cdots z_{i_{2\theorigmod}}]$ and $[z_{i_1}\cdots z_{i_{\theorigmod}},z_{i_{\theorigmod+1}}^\ast\cdots z_{i_{2\theorigmod}}^\ast]$, again for any possible combinations of indices $i_1,\ldots,i_{2\theorigmod}$. Similarly, by \cite[Theorem~7.3]{BanicaBichon2017b} the \emph{$\theorigmod$\-/half\-/liberated unitary quantum group $U^{\ast}_{\theorigmod,\theuniorigdim}$} of \cite[De\-fi\-ni\-tion~7.1]{BanicaBichon2017b} is exactly $(U_{\theuniorigdim})^{\{\theorigmod\}}$. 

\subsubsection{The remark}
The present article shows how for any $\circlegroup$\-/invariant closed nc subspace $\Gcompspace$ of $S^{\theorigdim-1}_{\Scomps,+}$ 
the coordinate $\ast$\-/algebra $\Scoordalg{\Gcompspace^{\{\theorigmod\}}}$ can be decomposed into a direct sum of \enquote{twisted} tensor products of the homogeneous components of $\Scoordalg{\Gcompspace}$.
Thus, a $\Scomps$\-/basis of $\Scoordalg{\Gcompspace^{\{\theorigmod\}}}$ may be read off of any homogeneous $\Scomps$\-/basis of $\Scoordalg{\Gcompspace}$. And, the structure constants of $\Scoordalg{\Gcompspace^{\{\theorigmod\}}}$ are then evident from those of  $\Scoordalg{\Gcompspace}$.
\par
The result is particularly useful  in the case where $\Scoordalg{\Gcompspace}$ has a $\ast$\-/bialgebra structure and the homogeneous component $\Scoordalg{\Gcompspace}_{\Gdegree}$ is a subcoalgebra for any $\Gdegree\in\Sintegers$. Then, any decomposition of $\Scoordalg{\Gcompspace}$ into simple coalgebras translates into one of $\Scoordalg{\Gcompspace^{\{\themod\}}}$. In particular, the representation theory of $U^{\ast}_{\theorigmod,\theuniorigdim}$ is revealed this way. This is going to be the subject of a separate article.
\par
The main result can be viewed as an analog of one of the findings of \cite{Mang2026a}. That article considered closed nc subspaces $\Gcompspace$ of $S^{\thedim-1}_{\Scomps,+}$ only in terms of the algebras $\mathcal{H}(\Gcompspace)$ of holomorphic polynomials on $\Gcompspace$, i.e., the mere complex subalgebras of $\Scontfunc{\Gcompspace}$ generated by the images of the coordinate functions $z_1,\ldots,z_{\thedim}$, not necessarily $\ast$\-/closed. It was observed that, if $\Gcompspace$ is $\circlegroup$\-/invariant, then    $\mathcal{H}(\Gcompspace^{\{\themod\}})$ is isomorphic to the complex algebra with underlying vector space
  \begin{IEEEeqnarray*}{rCl}
\textstyle\bigoplus_{\Gdegree\in\Sintegersnn}\left(  (\mathcal{H}(\Gcompspace)_{\TsliceOX{\Gdegree}{\theorigmod}})^{\otimes \TlayerOX{\Gdegree}{\theorigmod}}\otimes (\mathcal{H}(\Gcompspace)_{\TsliceOX{\Gdegree}{\theorigmod}-1})^{\otimes (\theorigmod-\TlayerOX{\Gdegree}{\theorigmod})}\right)
\end{IEEEeqnarray*}
and with  multiplication defined in the same way as in the main result of the present article. Thus, the latter shows that the operation $\Gcompspace\mapsto \Gcompspace^{\{\themod\}}$ admits analogous descriptions at the level of $\ast$\-/polynomials and at the level of holomorphic polynomials only, provided $\Gcompspace$ is $\circlegroup$\-/invariant.

  \subsection{Notation}
  \label{division:intro-notation}

In this article, $0\in\Sintegersnn$ and $\SYnumbers{\Glength}\Seqpd \{1,\ldots,\Glength\}$ for any $\Glength\in\Sintegersnn$. Thus, in particular,  $\SYnumbers{0}=\emptyset$.
\par
As in Section~\ref{division:intro-main_result}, for any $\Gpos\in\Sintegers$ the unique pair $(\Gslice,\Glayer)\in \Sintegers\Ssetmonoidalproduct\SYnumbers{\themod}$ with $\Gpos=(\Gslice-1)\themod+\Glayer$ will be denoted by $(\TsliceX{\Gpos},\TlayerX{\Gpos})$. 

\subsection{Funding acknowledgment}
Funded by Deutsche Forschungsgemeinschaft (DFG, German Research Foundation) - 549208639.
\subsection{AI statement}
No AI tools were used.

    \newcommand{\anycol}{e}
  \newcommand{\anycolX}[1]{\anycol_{#1}}
  \newcommand{\anycolI}[1]{\anycol_{#1}}
  \newcommand{\anycolIX}[2]{\anycol_{#1,#2}}
    \newcommand{\anycolalt}{\anycol'}
  \newcommand{\anycolaltX}[1]{\anycolalt_{#1}}
    \newcommand{\anycolab}{\anycol^{-}}
  \newcommand{\anycolabX}[1]{\anycolab_{#1}}

 \newcommand{\Mstring}{d}
 \newcommand{\MstringX}[1]{\Mstring_{#1}}
 \newcommand{\MstringXX}[2]{\Mstring_{#1\vert #2}}
 \newcommand{\MstringlenX}[1]{\Mstringlen_{#1}}
 \newcommand{\Mstringind}{j}
 \newcommand{\MstringindX}[1]{\Mstringind_{#1}}
 \newcommand{\MstringindXX}[2]{\Mstringind_{#1\vert #2}}
 \newcommand{\Mstringalt}{\Mstring'}
 \newcommand{\MstringaltX}[1]{\Mstringalt_{#1}}
 \newcommand{\MstringaltXX}[2]{\Mstringalt_{#1\vert #2}}
 \newcommand{\Mstringindalt}{\Mstringind'}
 \newcommand{\MstringindaltX}[1]{\Mstringindalt_{#1}}
 \newcommand{\MstringindaltXX}[2]{\Mstringindalt_{#1\vert #2}} 
 \newcommand{\Mlevel}{t}
 \newcommand{\Mlevelalt}{\Mlevel'}
 \newcommand{\MlevelI}[1]{\Mlevel_{#1}}
 \newcommand{\MstringI}[1]{\Mstring^{#1}}
 \newcommand{\MstringIX}[2]{\Mstring^{#1}_{#2}}
 \newcommand{\MstringIXX}[3]{\Mstring^{#1}_{#2\vert #3}}
 \newcommand{\MstringindI}[1]{j^{#1}}
 \newcommand{\MstringindIX}[2]{\Mstringind^{#1}_{#2}}
 \newcommand{\MstringindIXX}[3]{\Mstringind^{#1}_{#2\vert #3}}

 \newcommand{\wrmorph}[1]{\varphi_{#1}}
 \newcommand{\wrmorphX}[2]{\wrmorph{#1}(#2)}
   \newcommand{\wrmonoid}[1]{(\Scolormonoid)\wr\Scyclicgroup{#1}}

\newcommand{\gens}[1]{z_{#1}}
\newcommand{\goodset}[2]{D_{#1,#2}}
\newcommand{\frmonoid}{F}
\newcommand{\frmonoidX}[1]{\frmonoid_{#1}}
\newcommand{\bigwrmorph}[2]{\varphi_{#1,#2}}
\newcommand{\bigwrmorphX}[3]{\varphi_{#1,#2}(#3)}
\newcommand{\sphereprojX}[1]{\sigma_{#1}}
\newcommand{\spaceprojX}[1]{\pi_{#1}}
\newcommand{\embe}[2]{\iota_{#1,#2}}

\section{\texorpdfstring{Explicit formulas for images of $\ast$-monomials}{Explicit formula for images of *-monomials}}
\label{division:explicit_formula_for_ast_monomials}
For any closed nc subspace of  $\Gcompspace$ the coordinate $\ast$\-/algebra  $\Scoordalg{ \Gcompspace^{\{\themod\}}}$ is defined as the image of a specific morphism $\Sfromto{\Scoordalg{S^{\thedim-1}_{\Scomps,+}}}{\Scoordalg{\Gcompspace}^{\otimes\themod}\rtimes\Scyclicgroup{\themod}}$. 
The first step in the proof of the main result is to obtain explicit formulas for the images of $\ast$\-/monomials in the coordinate functions under this inducing morphism (see Co\-rol\-la\-ry~\ref{result:value_computation-linear_version}). 
\subsection{About the inducing morphism}
\label{division:explicit_formula_for_ast_monomials-the_defining_morphism}
Technically, much of this and also the following sections will not be about the aforementioned morphism directly, but about an ancestor through whose linear extension its lift to the free $\ast$\-/algebra factorizes. 

\subsubsection{The ancestor}
\newcommand{\anystarmonoid}{M} 
 Let $\frmonoidX{\thedim}$ be the  $\ast$\-/monoid freely generated by  $\thedim$ elements. The generators will be denoted by  $\gens{1},\ldots,\gens{\thedim}$, and the neutral element by $1$. 
 \par
Differently from Section~\ref{division:intro}, the cyclic group $\Scyclicgroup{\themod}$ of order $\themod$ will be seen as the set $\SYnumbers{\themod}$
with the operation with $(\GlayerI{1},\GlayerI{2})\mapsto \TlayerOX{\GlayerI{1}+\GlayerI{2}}{\themod}$ for any two elements $\GlayerI{1},\GlayerI{2}$ of $\SYnumbers{\themod}$, with the neutral element $\themod$, and with the involution with $\Glayer\mapsto \TlayerOX{-\Glayer}{\themod}$ for any $\Glayer\in\SYnumbers{\themod}$. In particular, the canonical generator $\tau$ corresponds to the element $1$. This change of convention makes working with crossed products more convenient.
 \par 
For any  $\ast$\-/monoid $\anystarmonoid$, commutative or not,    $\anystarmonoid^{\Ssetmonoidalproduct\themod}$ will denote the direct product of  $\themod$ copies of  $\anystarmonoid$, and  $\anystarmonoid^{\Ssetmonoidalproduct\themod}\rtimes\Scyclicgroup{\themod}$  the crossed product of  $\anystarmonoid^{\Ssetmonoidalproduct\themod}$ with $\Scyclicgroup{\themod}$. As a reminder, the elements of the latter are simply all pairs $(\Mstring,\Mlevel)$ of elements $\Mstring$ of $\anystarmonoid^{\Ssetmonoidalproduct\themod}$ and $\Mlevel$ of $\SYnumbers{\themod}$. For any two such pairs  $(\MstringI{1},\MlevelI{1})$ and $(\MstringI{2},\MlevelI{2})$ the monoid operation  maps $((\MstringI{1},\MlevelI{1}),(\MstringI{2},\MlevelI{2}))$ to the pair with first component $(\MstringIX{1}{\Glayer}\MstringIX{2}{\TlayerOX{\Glayer-\MlevelI{1}}{\themod}})_{\Glayer\in\SYnumbers{\themod}}$ and second component $\TlayerOX{\MlevelI{1}+\MlevelI{2}}{\themod}$. The involution of  $\anystarmonoid^{\Ssetmonoidalproduct\themod}\rtimes\Scyclicgroup{\themod}$ sends any element $(\Mstring,\Mlevel)$ to the pair with first component $((\MstringX{\TlayerOX{\Glayer+\Mlevel}{\themod}})^\ast)_{\Glayer\in\SYnumbers{\themod}}$   and second component $\TlayerOX{-\Mlevel}{\themod}$.
\par
Finally, let $\bigwrmorph{\themod}{\thedim}$ be the unique morphism $\Sfromto{\frmonoidX{\thedim}}{(\frmonoidX{\thedim})^{\Ssetmonoidalproduct\themod}\rtimes\Scyclicgroup{\themod}}$ of $\ast$\-/monoids which maps $\gens{\anyind}$ to  $((\gens{\anyind},1,\ldots,1),1)$ for any $\anyind\in\SYnumbers{\thedim}$. Beware that, unlike the ones preceding it, the final $1$ in this nested tuple is not the neutral element but what was called $\tau$ before. 
\par
If,  $a^\Swhite\Seqpd a$ and $a^\Sblack\Seqpd a^\ast$ for any element $a$ of any $\ast$\-/monoid, then, the objective of Section~\ref{division:explicit_formula_for_ast_monomials} is to give explicit formulas for the nested $\themod+1$  components of  $\bigwrmorph{\themod}{\thedim}(\prod_{\Gpos=1}^{\Glength}\gens{\anyindX{\Gpos}}^{\anycolX{\Gpos}})$ for any $\Glength\in\Sintegersnn$, any $\anyind\in\SYnumbers{\thedim}^{\Ssetmonoidalproduct \Glength}$ and any $\anycol\in\Scolors^{\Ssetmonoidalproduct \Glength}$.
\subsubsection{Relationship with the defining morphism}

As the free vector space functor  $\Scomps[\Sargph]$ is strong monoidal, for any $\ast$\-/monoid $\anystarmonoid$ the monoid algebra $\Scomps[\anystarmonoid^{\Ssetmonoidalproduct\themod}]$ can be identified with $\Scomps[\anystarmonoid]^{\otimes \themod}$, and, likewise,
$\Scomps[\anystarmonoid^{\Ssetmonoidalproduct\themod}\rtimes\Scyclicgroup{\themod}]$ with $\Scomps[\anystarmonoid]^{\otimes \themod}\rtimes\Scyclicgroup{\themod}$. In particular, $\Scomps[\bigwrmorph{\themod}{\thedim}]$ can be interpreted as a morphism $\Sfromto{\Scomps[\frmonoidX{\thedim}]}{\Scomps[\frmonoidX{\thedim}]^{\otimes \themod}\rtimes\Scyclicgroup{\themod}}$ of $\ast$\-/algebras.
\par 
The strong monoidality of  $\Scomps[\Sargph]$ implies moreover that the monoid algebra $\Scomps[\frmonoidX{\thedim}]$ of the free $\ast$\-/monoid $\frmonoidX{\thedim}$ over $\gens{1},\ldots,\gens{\thedim}$ is the free $\ast$\-/algebra over $\gens{1},\ldots,\gens{\thedim}$. Hence, $\Scoordalg{S^{\thedim-1}_{\Scomps,+}}$ 
is a quotient $\ast$\-/algebra of $\Scomps[\frmonoidX{\thedim}]$. Let  $\sphereprojX{\thedim}$ be the surjective morphism  $\Sfromto{\Scomps[\frmonoidX{\thedim}]}{\Scoordalg{S^{\thedim-1}_{\Scomps,+}}}$ which divides by the relations $\sum_{\anyind=1}^{\thedim}\gens{\anyind}\gens{\anyind}^\ast=1=\sum_{\anyind=1}^{\thedim}\gens{\anyind}^\ast\gens{\anyind}$. 
\par
\newcommand{\anonymousmorph}{\psi_{\themod,\Gcompspace}}
Furthermore, for any closed nc subspace   $\Gcompspace$ of $S^{\thedim-1}_{\Scomps,+}$  let $\spaceprojX{\Gcompspace}$ be the $\ast$\-/algebra morphism $\Sfromto{\Scoordalg{S^{\thedim-1}_{\Scomps,+}}}{\Scoordalg{\Gcompspace}}$. The definition of $\Gcompspace^{\{\themod\}}$ then says that
$\Scoordalg{\Gcompspace^{\{\themod\}}}$ is the image of $((\spaceprojX{\Gcompspace}\Scomposition\sphereprojX{\thedim})^{\otimes \themod}\Smonoidalproduct \Sidentity)\Scomposition \Scomps[\bigwrmorph{\themod}{\thedim}]$. More precisely, $\spaceprojX{\Gcompspace^{\{\themod\}}}$ is the left, surjective part of the image factorization of the unique $\ast$\-/algebra morphism $\Sxfromto{\anonymousmorph}{\Scoordalg{S^{\thedim-1}_{\Scomps,+}}}{\Scoordalg{\Gcompspace}^{\otimes\themod}\rtimes\Scyclicgroup{\themod}}$ with $((\spaceprojX{\Gcompspace}\Scomposition\sphereprojX{\thedim})^{\otimes \themod}\Smonoidalproduct \Sidentity)\Scomposition \Scomps[\bigwrmorph{\themod}{\thedim}]=\anonymousmorph\Scomposition\sphereprojX{\thedim}$. Let $\embe{\themod}{\Gcompspace}$ be the right, injective part.
\begin{IEEEeqnarray*}{rCl}
  \begin{tikzpicture}
    \def\Mx{1cm}
    \def\My{1cm}
    \node (fr) at ({0*\Mx},{4*\Mx}) {$\Scomps[\frmonoidX{\thedim}]$};
    \node (frwr) at ({4*\Mx},{4*\Mx}) {$\Scomps[\frmonoidX{\thedim}]^{\otimes \themod}\rtimes\Scyclicgroup{\themod}$};
    \node (sp) at ({0*\Mx},{2*\Mx}) {$\Scoordalg{S^{\thedim-1}_{\Scomps,+}}$};
    \node (spwr) at ({4*\Mx},{2*\Mx}) {$\Scoordalg{S^{\thedim-1}_{\Scomps,+}}^{\otimes \themod}\rtimes\Scyclicgroup{\themod}$};
    \node (xhl) at ({0*\Mx},{0*\Mx}) {$\Scoordalg{\Gcompspace^{\{\themod\}}}$};
    \node (x) at ({-3*\Mx},{2*\Mx}) {$\Scoordalg{\Gcompspace}$};    
    \node (xwr) at ({4*\Mx},{0*\Mx}) {$\Scoordalg{\Gcompspace}^{\otimes \themod}\rtimes\Scyclicgroup{\themod}$};
    \draw[commutative diagrams/two heads] (fr) to node[left]  {$\sphereprojX{\thedim}$}  (sp);
    \draw[commutative diagrams/two heads] (sp) to node[above] {$\spaceprojX{\Gcompspace}$} (x);
    \draw[commutative diagrams/two heads] (sp) to node [left] {$\spaceprojX{\Gcompspace^{\{\themod\}}}$} (xhl);
    \draw[commutative diagrams/to head] (fr) to node[above]  {$\Scomps[\bigwrmorph{\themod}{\thedim}]$} (frwr);
    \draw[commutative diagrams/two heads] (frwr) to node[right]  {$(\sphereprojX{\thedim})^{\otimes \themod}\Smonoidalproduct \Sidentity$} (spwr);
    \draw[commutative diagrams/two heads] (spwr) to node[right]  {$(\spaceprojX{\Gcompspace})^{\otimes \themod}\Smonoidalproduct \Sidentity$} (xwr);
    \draw[commutative diagrams/to head, commutative diagrams/hook] (xhl) to node[below]  {$\embe{\themod}{\Gcompspace}$} (xwr);
    \draw[commutative diagrams/to head, densely dotted] (sp) to node[below left = {-.2cm}]  {$\anonymousmorph$} (xwr);    
  \end{tikzpicture}
\end{IEEEeqnarray*}
\par 
Thus, by the surjectivity of $\sphereprojX{\thedim}$, the desired description of the values of $\bigwrmorph{\themod}{\thedim}$ will simultaneously yield  explicit formulas for the values of the inducing morphism  $\embe{\themod}{\Gcompspace}\Scomposition\spaceprojX{\Gcompspace^{\{\themod\}}}$.
\subsection{Auxiliary mappings}
In order to describe the component functions of $\bigwrmorph{\themod}{\thedim}$ explicitly, a number of auxiliary mappings will be used.  They all depend only on the \enquote{coloring}, the sequence of $\Swhite$ and $\Sblack$, of a given $\ast$\-/monomials. 
\par
From now on, the free $\ast$\-/monoid $\frmonoidX{1}$ on a single generator $\gens{1}$  will also be written more simply as $\Scolormonoid$ with neutral element $\Sempty\Seqpd 1$ and generator  $\Swhite\Seqpd z_1$, and with $\Sblack\Seqpd z_1^\ast$. Then, the additive integers $\Sintegers$, with negation as involution, are a quotient $\ast$\-/monoid of $\Scolormonoid$ via the morphism $\colsum$ with $\colsumX{\Swhite}=1$ (and $\colsumX{\Sblack}=-1$). For any $\anycol\in \Scolormonoid$ the integer $\colsumX{\anycol}$ is the difference in the numbers of $\Swhite$ and $\Sblack$ appearing in $\anycol$.
    \begin{notation}
      For any $\Glength\in\Sintegersnn$ and any $\anycol\in\Scolors^{\Ssetmonoidalproduct\Glength}$ the following ab\-bre\-vi\-a\-tions will be used.
  \begin{enumerate}
  \item For any $\Gpos\in\SYnumbers{\Glength}$ let $\WlayerOX{\anycol}{\Gpos}{\themod}\Seqpd \TlayerX{\sum_{\Gposalt=1}^{\Gpos}\colsumX{\anycolX{\Gposalt}}+\Skronecker{\anycolX{\Gpos}}{\Sblack}}$.
  \item For any $\Glayer\in \SYnumbers{\themod}$ let  $\WlengthX{\anycol}{\Glayer}{\themod}$ be the number of  all $\Gpos\in\SYnumbers{\Glength}$ with $\WlayerOX{\anycol}{\Gpos}{\themod}=\Glayer$.
\item For any $\Gpos\in\SYnumbers{\Glength}$ let $\WsliceX{\anycol}{\Gpos}$ be the number of all $\Gposalt\in\SYnumbers{\Glength}$ such that $\WlayerOX{\anycol}{\Gpos}{\themod}=\WlayerX{\anycol}{\Gposalt}$ and $\Gposalt\leq\Gpos$.
  \item For any $\Glayer\in \SYnumbers{\themod}$ and any $\Gslice\in \SYnumbers{\WlengthX{\anycol}{\Glayer}{\themod}}$ let $\WinvOX{\anycol}{\Gslice}{\Glayer}{\themod}$ be the unique $\Gpos\in\SYnumbers{\Glength}$ with $\WlayerOX{\anycol}{\Gpos}{\themod}=\Glayer$ and    $\WsliceOX{\anycol}{\Gpos}{\themod}=\Gslice$.
  \item For any $\Glayer\in \SYnumbers{\themod}$ let  $\WllX{\anycol}{\Glayer}{\themod}$ be the  subtuple of $\anycol$ on all positions $\Gpos$ with $\WlayerOX{\anycol}{\Gpos}{\themod}=\Glayer$, i.e., exactly $ (\anycolX{\WinvOX{\anycol}{\Gslice}{\Glayer}{\themod}})_{\Gslice\in\SYnumbers{\WlengthX{\anycol}{\Glayer}{\themod}}}$.
  \end{enumerate}
\end{notation}
For any $\anycol\in\Scolormonoid$ the  mapping $\WlayerOX{\anycol}{\Sargph}{\themod}$ counts, modulo $\themod$, how many more $\Swhite$ have appeared than $\Sblack$ up to the curent position, adjusted by  $+1$ if the current color is $\Sblack$. All the remaining mappings help with describing the kernel of $\WlayerOX{\anycol}{\Sargph}{\themod}$. In particular, for any $\Glayer\in\SYnumbers{\themod}$ the preimage of $\{\Glayer\}$ under $\WlayerOX{\anycol}{\Sargph}{\themod}$ is of size $\WlengthX{\anycol}{\Glayer}{\themod}$ and its elements are enumerated by $\WinvOX{\anycol}{\Sargph}{\Glayer}{\themod}$ in ascending order. 
\begin{example}
  If $\Glength=9$ and $\anycol\Seqpd \Sblack\Sblack\Swhite\Swhite\Swhite\Sblack\Swhite\Swhite\Swhite$, then the following tables illustrate the above definitions for the two values $2$ and $3$ of $\themod$.
  \begin{enumerate}
  \item  Case $\themod=3$.
    \begin{IEEEeqnarray*}{C}
      \begin{tikzpicture}
  \def\Dx{1}
  \def\Dy{0.75}
  \def\Dp{0.5}
  \node at ({-.5*\Dx},{3*\Dy+2.125*\Dp}) {$\Gpos$};
  \node at ({-.5*\Dx},{2.*\Dy+1*\Dp}) {$\anycolX{\Gpos}$};  
  \node at ({-.5*\Dx},{1*\Dy}) {$\WlayerOX{\anycol}{\Gpos}{0}$};
  \node at ({-.5*\Dx},{0*\Dy}) {$\WsliceOX{\anycol}{\Gpos}{0}$};
  \node at ({1*\Dx},{3*\Dy+2.125*\Dp}) {$1$};
  \node at ({2*\Dx},{3*\Dy+2.125*\Dp}) {$2$};
  \node at ({3*\Dx},{3*\Dy+2.125*\Dp}) {$3$};
  \node at ({4*\Dx},{3*\Dy+2.125*\Dp}) {$4$};
  \node at ({5*\Dx},{3*\Dy+2.125*\Dp}) {$5$};
  \node at ({6*\Dx},{3*\Dy+2.125*\Dp}) {$6$};
  \node at ({7*\Dx},{3*\Dy+2.125*\Dp}) {$7$};
  \node at ({8*\Dx},{3*\Dy+2.125*\Dp}) {$8$};
  \node at ({9*\Dx},{3*\Dy+2.125*\Dp}) {$9$};
  \node at ({1*\Dx},{2*\Dy+2*\Dp}) {$\Sblack$};
  \node at ({2*\Dx},{2*\Dy+1*\Dp}) {$\Sblack$};
  \node at ({3*\Dx},{2*\Dy+1*\Dp}) {$\Swhite$};
  \node at ({4*\Dx},{2*\Dy+2*\Dp}) {$\Swhite$};
  \node at ({5*\Dx},{2*\Dy+0*\Dp}) {$\Swhite$};
  \node at ({6*\Dx},{2*\Dy+0*\Dp}) {$\Sblack$};
  \node at ({7*\Dx},{2*\Dy+0*\Dp}) {$\Swhite$};
  \node at ({8*\Dx},{2*\Dy+1*\Dp}) {$\Swhite$};
  \node at ({9*\Dx},{2*\Dy+2*\Dp}) {$\Swhite$};
  \node at ({1*\Dx},{1*\Dy}) {$3$};
  \node at ({2*\Dx},{1*\Dy}) {$2$};
  \node at ({3*\Dx},{1*\Dy}) {$2$};
  \node at ({4*\Dx},{1*\Dy}) {$3$};
  \node at ({5*\Dx},{1*\Dy}) {$1$};
  \node at ({6*\Dx},{1*\Dy}) {$1$};
  \node at ({7*\Dx},{1*\Dy}) {$1$};
  \node at ({8*\Dx},{1*\Dy}) {$2$};
  \node at ({9*\Dx},{1*\Dy}) {$3$};
  \node at ({1*\Dx},{0*\Dy}) {$1$};
  \node at ({2*\Dx},{0*\Dy}) {$1$};
  \node at ({3*\Dx},{0*\Dy}) {$2$};
  \node at ({4*\Dx},{0*\Dy}) {$2$};
  \node at ({5*\Dx},{0*\Dy}) {$1$};
  \node at ({6*\Dx},{0*\Dy}) {$2$};
  \node at ({7*\Dx},{0*\Dy}) {$3$};
  \node at ({8*\Dx},{0*\Dy}) {$3$};
  \node at ({9*\Dx},{0*\Dy}) {$3$};
  \draw ({0.5*\Dx},{-.5*\Dy}) -- ({0.5*\Dx},{3.5*\Dy+2*\Dp});
  \draw ({-1.5*\Dx},{.5*\Dy}) -- ({9.5*\Dx},{.5*\Dy});
  \draw ({-1.5*\Dx},{1.5*\Dy}) -- ({9.5*\Dx},{1.5*\Dy});
  \draw ({-1.5*\Dx},{4.*\Dy}) -- ({9.5*\Dx},{4.*\Dy});
\end{tikzpicture}
    \end{IEEEeqnarray*}
  \begin{center}
    \begin{tabular}{c|c|c|c}
\Bstrut     $\Glayer$ & $\WllX{\anycol}{\Glayer}{3}$ & $\WlengthX{\anycol}{\Glayer}{3}$ & $\WinvOX{\anycol}{\Sargph}{\Glayer}{3}$ \\ \hline
$3$ & $\Sblack\Swhite\Swhite$ & $3$ & $(1,4,9)$ \Tstrut \\ 
$2$ & $\Sblack\Swhite\Swhite$ & $3$ & $(2,3,8)$ \\
$1$ & $\Swhite\Sblack\Swhite$ & $3$ & $(5,6,7)$ \\      
    \end{tabular}    
\end{center}
\item Case $\themod=2$.
      \begin{IEEEeqnarray*}{C}
      \begin{tikzpicture}
  \def\Dx{1}
  \def\Dy{0.75}
  \def\Dp{0.5}
  \node at ({-.5*\Dx},{3*\Dy+1*\Dp}) {$\Gpos$};
  \node at ({-.5*\Dx},{2.*\Dy+.5*\Dp}) {$\anycolX{\Gpos}$};  
  \node at ({-.5*\Dx},{1*\Dy}) {$\WlayerOX{\anycol}{\Gpos}{2}$};
  \node at ({-.5*\Dx},{0*\Dy}) {$\WsliceOX{\anycol}{\Gpos}{2}$};
  \node at ({1*\Dx},{3*\Dy+1*\Dp}) {$1$};
  \node at ({2*\Dx},{3*\Dy+1*\Dp}) {$2$};
  \node at ({3*\Dx},{3*\Dy+1*\Dp}) {$3$};
  \node at ({4*\Dx},{3*\Dy+1*\Dp}) {$4$};
  \node at ({5*\Dx},{3*\Dy+1*\Dp}) {$5$};
  \node at ({6*\Dx},{3*\Dy+1*\Dp}) {$6$};
  \node at ({7*\Dx},{3*\Dy+1*\Dp}) {$7$};
  \node at ({8*\Dx},{3*\Dy+1*\Dp}) {$8$};
  \node at ({9*\Dx},{3*\Dy+1*\Dp}) {$9$};
  \node at ({1*\Dx},{2*\Dy+1*\Dp}) {$\Sblack$};
  \node at ({2*\Dx},{2*\Dy+0*\Dp}) {$\Sblack$};
  \node at ({3*\Dx},{2*\Dy+0*\Dp}) {$\Swhite$};
  \node at ({4*\Dx},{2*\Dy+1*\Dp}) {$\Swhite$};
  \node at ({5*\Dx},{2*\Dy+0*\Dp}) {$\Swhite$};
  \node at ({6*\Dx},{2*\Dy+0*\Dp}) {$\Sblack$};
  \node at ({7*\Dx},{2*\Dy+0*\Dp}) {$\Swhite$};
  \node at ({8*\Dx},{2*\Dy+1*\Dp}) {$\Swhite$};
  \node at ({9*\Dx},{2*\Dy+0*\Dp}) {$\Swhite$};
  \node at ({1*\Dx},{1*\Dy}) {$2$};
  \node at ({2*\Dx},{1*\Dy}) {$1$};
  \node at ({3*\Dx},{1*\Dy}) {$1$};
  \node at ({4*\Dx},{1*\Dy}) {$2$};
  \node at ({5*\Dx},{1*\Dy}) {$1$};
  \node at ({6*\Dx},{1*\Dy}) {$1$};
  \node at ({7*\Dx},{1*\Dy}) {$1$};
  \node at ({8*\Dx},{1*\Dy}) {$2$};
  \node at ({9*\Dx},{1*\Dy}) {$1$};
  \node at ({1*\Dx},{0*\Dy}) {$1$};
  \node at ({2*\Dx},{0*\Dy}) {$1$};
  \node at ({3*\Dx},{0*\Dy}) {$2$};
  \node at ({4*\Dx},{0*\Dy}) {$2$};
  \node at ({5*\Dx},{0*\Dy}) {$3$};
  \node at ({6*\Dx},{0*\Dy}) {$4$};
  \node at ({7*\Dx},{0*\Dy}) {$5$};
  \node at ({8*\Dx},{0*\Dy}) {$3$};
  \node at ({9*\Dx},{0*\Dy}) {$6$};
  \draw ({0.5*\Dx},{-.5*\Dy}) -- ({0.5*\Dx},{3.5*\Dy+1*\Dp});
  \draw ({-1.5*\Dx},{.5*\Dy}) -- ({9.5*\Dx},{.5*\Dy});
  \draw ({-1.5*\Dx},{1.5*\Dy}) -- ({9.5*\Dx},{1.5*\Dy});
  \draw ({-1.5*\Dx},{3.25*\Dy}) -- ({9.5*\Dx},{3.25*\Dy});
\end{tikzpicture}
    \end{IEEEeqnarray*}
  \begin{center}
    \begin{tabular}{c|c|c|c}
\Bstrut     $\Glayer$ & $\WllX{\anycol}{\Glayer}{2}$ & $\WlengthX{\anycol}{\Glayer}{2}$ & $\WinvOX{\anycol}{\Sargph}{\Glayer}{2}$ \\ \hline
    $2$ & $\Sblack\Swhite\Swhite$ & $3$ & $(1,4,8)$  \Tstrut \\ 
    $1$ & $\Sblack\Swhite\Swhite\Sblack\Swhite\Swhite$ & $6$ & $(2,3,5,6,7,9)$ 
    \end{tabular}    
\end{center}
  \end{enumerate}
\end{example}

\subsection{Algebraic properties of the auxiliary mappings}
The deduction of the anounced formulas for the images of $\ast$\-/monomials under $\bigwrmorph{\themod}{\thedim}$ will rely on knowing how the auxiliary mappings behave under multiplication, involution, and evaluation at the neutral and generating elements.

\subsubsection{Values on neutral element}
In the case of evaluation at the neutral element $\Sempty$ of $\Scolormonoid$ there is not much to say.
\begin{lemma}
  \label{result:color_dinstace_on_identity}
  \begin{enumerate}
  \item $\WlayerOX{\Sempty}{\Sargph}{\themod}$ is the empty mapping.
  \item $\WlengthX{\Sempty}{\Glayer}{\themod}=0$ for any $\Glayer\in \SYnumbers{\themod}$.
  \item $\WsliceOX{\Sempty}{\Sargph}{\themod}$ is the empty mapping.
\item $\WinvOX{\Sempty}{\Sargph}{\Glayer}{\themod}$ is the empty mapping for any $\Glayer\in \SYnumbers{\themod}$.
  \end{enumerate}
\end{lemma}
\begin{proof}
  Clear from the definitions.
\end{proof}

\subsubsection{Values on generating element}
The effects of evaluating at the generator $\Swhite$ of the $\ast$\-/monoid  $\Scolormonoid$ are also easily described.
\begin{lemma}
    \label{result:color_dinstace_on_generator}
  \label{result:value_computation-second_helper}
  \begin{enumerate}
  \item $\WlayerOX{\Swhite}{1}{\themod}=1$.
    \item
      $\WlengthX{\Swhite}{\Glayer}{\themod}=\Skronecker{\Glayer}{1}$ for any $\Glayer\in\SYnumbers{\themod}$.
      \item $\WsliceOX{\Swhite}{1}{\themod}=1$.
    \item $\WinvOX{\Swhite}{1}{1}{\themod}=1$, and $\WinvOX{\Swhite}{\Sargph}{\Glayer}{\themod}$ is the empty mapping for any $\Glayer\in\SYnumbers{\themod}$ with $\Glayer\neq 1$.
  \end{enumerate}
\end{lemma}
\begin{proof}
By definition, $\WlayerOX{\Swhite}{1}{\themod}=\TlayerOX{\colsumX{\Swhite}+\Skronecker{\Swhite}{\Sblack}}{\themod}=\TlayerOX{1}{\themod}=1$ by $\colsumX{\Swhite}=1$. The remaining claims are now clear.
\end{proof}

\subsubsection{Behavior under multiplication}
The next lemma describes how the auxiliary mappings react to multiplication in $\Scolormonoid$. In the following, let $\Tsumof{\Sargph}$ be the morphism of monoids from $\Scolormonoid$ to additive $\Sintegersnn$ with $\Tsumof{\Swhite}\Seqpd 1$ and $\Tsumof{\Sblack}\Seqpd 1$. The same symbol will be used to denote the absolute value in $\Sintegers$. Beware that precomposing the latter with $\colsum$ does not produce the former.
\begin{lemma}
  \label{result:color_distance_under_monoidal_product}
Let $\anycolI{1}$ and $\anycolI{2}$ be any elements of $\Scolormonoid$
  \begin{enumerate}
  \item\label{result:color_distance_under_monoidal_product-1} For any $\Gpos\in \SYnumbers{\Tsumof{\anycolI{1}\anycolI{2}}}$   
  \begin{IEEEeqnarray*}{rCl}
      \WlayerOX{\anycolI{1}\anycolI{2}}{\Gpos}{\themod}&=&
      \begin{dcases}
        \begin{rcases}
          \WlayerOX{\anycolI{1}}{\Gpos}{\themod} &\Scase \Gpos\leq \Tsumof{\anycolI{1}}\\
          \TlayerOX{\colsumX{\anycolI{1}}+\WlayerOX{\anycolI{2}}{\Gpos-\Tsumof{\anycolI{1}}}{\themod}}{\themod}&\Scase \Tsumof{\anycolI{1}}<\Gpos
        \end{rcases}
      \end{dcases}.
    \end{IEEEeqnarray*}
  \item\label{result:color_distance_under_monoidal_product-2} For any $\Glayer\in \SYnumbers{\themod}$
    \begin{IEEEeqnarray*}{rCl}
     \WlengthX{\anycolI{1}\anycolI{2}}{\Glayer}{\themod}=\WlengthX{\anycolI{1}}{\Glayer}{\themod}+\WlengthX{\anycolI{2}}{\TlayerOX{\Glayer-\colsumX{\anycolI{1}}}{\themod}}{\themod} .
   \end{IEEEeqnarray*}
 \item\label{result:color_distance_under_monoidal_product-3} For any $\Gpos\in\SYnumbers{\Tsumof{\anycolI{1}\anycolI{2}}}$
   \begin{IEEEeqnarray*}{rCl}
           \IEEEeqnarraymulticol{3}{l}{
             \WsliceOX{\anycolI{1}\anycolI{2}}{\Gpos}{\themod}
           }\\
           &=&
      \begin{dcases}
        \begin{rcases}
          \WsliceOX{\anycolI{1}}{\Gpos}{\themod} &\Scase\Gpos\leq \Tsumof{\anycolI{1}}\\
          \begin{aligned}          &\WlengthX{\anycolI{1}}{\TlayerOX{\colsumX{\anycolI{1}}+\WlayerOX{\anycolI{2}}{\Gpos-\Tsumof{\anycolI{1}}}{\themod}}{\themod}}{\themod}\\
&\hspace{8.6em}            {}+\WsliceOX{\anycolI{2}}{\Gpos-\Tsumof{\anycolI{1}}}{\themod}
            \end{aligned}&\left|\vphantom{\begin{aligned}          &\WlengthX{\anycolI{1}}{\TlayerOX{\colsumX{\anycolI{1}}+\WlayerOX{\anycolI{2}}{\Gpos-\Tsumof{\anycolI{1}}}{\themod}}{\themod}}{\themod}\\
&\hspace{8.6em}            {}+\WsliceOX{\anycolI{2}}{\Gpos-\Tsumof{\anycolI{1}}}{\themod}
            \end{aligned}} \Tsumof{\anycolI{1}}<\Gpos\right.
        \end{rcases}
      \end{dcases}.
    \end{IEEEeqnarray*}
  \item\label{result:color_distance_under_monoidal_product-4} For any $\Glayer\in \SYnumbers{\themod}$ and any $\Gslice\in \SYnumbers{\WlengthX{\anycolI{1}\anycolI{2}}{\Glayer}{\themod}}$
    \begin{IEEEeqnarray*}{rCl}
      \IEEEeqnarraymulticol{3}{l}{
        \WinvOX{\anycolI{1}\anycolI{2}}{\Gslice}{\Glayer}{\themod}
      }\\
      &=&
      \begin{dcases}
        \begin{rcases}
          \WinvOX{\anycolI{1}}{\Gslice}{\Glayer}{\themod} &\Scase  \Gslice\leq \WlengthX{\anycolI{1}}{\Glayer}{\themod}\\
          \begin{aligned}
            &\Tsumof{\anycolI{1}} \\
            & {}+\WinvOX{\anycolI{2}}{\Gslice-\WlengthX{\anycolI{1}}{\Glayer}{\themod}}{\TlayerOX{\Glayer-\colsumX{\anycolI{1}}}{\themod}}{\themod}
          \end{aligned}
          &\left| \vphantom{\begin{aligned}
            &\Tsumof{\anycolI{1}} \\
            & {}+\WinvOX{\anycolI{2}}{\Gslice-\WlengthX{\anycolI{1}}{\Glayer}{\themod}}{\TlayerOX{\Glayer-\colsumX{\anycolI{1}}}{\themod}}{\themod}
          \end{aligned}}\WlengthX{\anycolI{1}}{\Glayer}{\themod}<\Gslice\right.
        \end{rcases}
      \end{dcases}.
    \end{IEEEeqnarray*}    
  \end{enumerate}
  \end{lemma}
  \begin{proof}
    \begin{enumerate}[wide]
    \item For any $\Gposalt\in \SYnumbers{\Tsumof{\anycolI{1}\anycolI{2}}}$  the element
      $(\anycolI{1}\anycolI{2})_{\Gposalt}$ of $\Scolors$ is given by $\anycolIX{1}{\Gposalt}$ if $\Gposalt\leq \Tsumof{\anycolI{1}}$ and by $\anycolIX{2}{\Gposalt-\Tsumof{\anycolI{1}}}$ otherwise. Thus, if $\Gpos\leq \Tsumof{\anycolI{1}}$, then 
      \begin{IEEEeqnarray*}{rCl}        \textstyle\WlayerOX{\anycolI{1}\anycolI{2}}{\Gpos}{\themod}&=&\textstyle\TlayerOX{\sum_{\Gposalt=1}^{\Gpos}\colsumX{\anycolIX{1}{\Gposalt}}+\Skronecker{\anycolIX{1}{\Gpos}}{\Sblack}}{\themod}=\WlayerOX{\anycolI{1}}{\Gpos}{\themod}.
      \end{IEEEeqnarray*}
      And, if $\Tsumof{\anycolI{1}}<\Gpos$ instead, then
      \begin{IEEEeqnarray*}{rCl}
        \IEEEeqnarraymulticol{3}{l}{
          \textstyle\WlayerOX{\anycolI{1}\anycolI{2}}{\Gpos}{\themod}
        }\\        \hspace{1em}&=&\textstyle\TlayerOX{\sum_{\Gposalt=1}^{\Tsumof{\anycolI{1}}}\colsumX{\anycolIX{1}{\Gposalt}}+\sum_{\Gposalt=\Tsumof{\anycolI{1}}+1}^{\Gpos}\colsumX{\anycolIX{2}{\Gposalt-\Tsumof{\anycolI{1}}}}+\Skronecker{\anycolIX{2}{\Gpos-\Tsumof{\anycolI{1}}}}{\Sblack}}{\themod}\\
        &=&\TlayerOX{\colsumX{\anycolI{1}}+\WlayerOX{\anycolI{2}}{\Gpos-\Tsumof{\anycolI{1}}}{\themod}}{\themod}.
      \end{IEEEeqnarray*}
    \item By \ref{result:color_distance_under_monoidal_product-1} the set of all $\Gpos\in \SYnumbers{\Tsumof{\anycolI{1}\anycolI{2}}}$ with $\WlayerOX{\anycolI{1}\anycolI{2}}{\Gpos}{\themod}=\Glayer$ decomposes into a disjoint union of two parts.
      \par
      The first part consists of all  $\Gpos\in \SYnumbers{\Tsumof{\anycolI{1}}}$ with $\WlayerOX{\anycolI{1}}{\Glayer}{\themod}=\Glayer$, of which there are  exactly $\WlengthX{\anycolI{1}}{\Glayer}{\themod}$ by definition.
      \par
      What remains are those $\Gpos$ with $\Tsumof{\anycolI{1}}<\Gpos\leq \Tsumof{\anycolI{1}}+\Tsumof{\anycolI{2}}$ and $\TlayerOX{\colsumX{\anycolI{1}}+\WlayerOX{\anycolI{2}}{\Gpos-\Tsumof{\anycolI{1}}}{\themod}}{\themod}=\Glayer$. This last identity holds if and only if  $\WlayerOX{\anycolI{2}}{\Gpos-\Tsumof{\anycolI{1}}}{\themod}=\TlayerOX{\Glayer-\colsumX{\anycolI{1}}}{\themod}$ since $\WlayerOX{\anycolI{2}}{\Gpos-\Tsumof{\anycolI{1}}}{\themod}$ is an element of $\SYnumbers{\themod}$. Applying the change of variables $\Gpos\to \Gposalt+\Tsumof{\anycolI{1}}$ thus shows that this second part has the same cardinality $\WlengthX{\anycolI{2}}{\TlayerOX{\Glayer-\colsumX{\anycolI{1}}}{\themod}}{\themod}$ as the set of all $\Gposalt\in\SYnumbers{\Tsumof{\anycolI{2}}}$ with $\WlayerOX{\anycolI{2}}{\Gposalt}{\themod}=\TlayerOX{\Glayer-\colsumX{\anycolI{1}}}{\themod}$.
    \item \emph{Case~\ref*{result:color_distance_under_monoidal_product-3}.1.} If $\Gpos\leq \Tsumof{\anycolI{1}}$, then  \ref{result:color_distance_under_monoidal_product-1} shows that $\WlayerOX{\anycolI{1}\anycolI{2}}{\Gposalt}{\themod}=\WlayerOX{\anycolI{1}}{\Gposalt}{\themod}$ for any  $\Gposalt\in\SYnumbers{\themod}$ with $\Gposalt\leq \Gpos$, including $\WlayerOX{\anycolI{1}\anycolI{2}}{\Gpos}{\themod}=\WlayerOX{\anycolI{1}}{\Gpos}{\themod}$. Hence, the sets of all $\Gposalt\in\SYnumbers{\Tsumof{\anycolI{1}\anycolI{2}}}$ with $\WlayerOX{\anycolI{1}\anycolI{2}}{\Gposalt}{\themod}=\WlayerOX{\anycolI{1}\anycolI{2}}{\Gpos}{\themod}$ and $\Gposalt\leq \Gpos$, on the one hand, and all $\Gposalt\in\SYnumbers{\Tsumof{\anycolI{1}}}$ with $\WlayerOX{\anycolI{1}}{\Gposalt}{\themod}=\WlayerOX{\anycolI{1}}{\Gpos}{\themod}$ and $\Gposalt\leq \Gpos$, on the other hand, are actually identical. In particular, their cardinalities $\WsliceOX{\anycolI{1}\anycolI{2}}{\Gpos}{\themod}$ and $\WsliceOX{\anycolI{1}}{\Gpos}{\themod}$ agree. 
      \par
      \emph{Case~\ref*{result:color_distance_under_monoidal_product-3}.2.} If $\Tsumof{\anycolI{1}}<\Gpos$, then  $\Glayer\Seqpd\WlayerOX{\anycolI{1}\anycolI{2}}{\Gpos}{\themod}=\TlayerOX{\colsumX{\anycolI{1}}+\WlayerOX{\anycolI{2}}{\Gpos-\Tsumof{\anycolI{1}}}{\themod}}{\themod}$ by \ref{result:color_distance_under_monoidal_product-1}. In order to compute the cardinality $\WsliceOX{\anycolI{1}\anycolI{2}}{\Gpos}{\themod}$, the set of all $\Gposalt\in\SYnumbers{\Tsumof{\anycolI{1}\anycolI{2}}}$ with $\WlayerOX{\anycolI{1}\anycolI{2}}{\Gposalt}{\themod}=\Glayer$ and $\Gposalt\leq \Gpos$ can once more be split into two disjoint subsets.
      \par 
      First, since $\Tsumof{\anycolI{1}}<\Gpos$, it comprises all $\Gposalt\in\SYnumbers{\Tsumof{\anycolI{1}}}$ with $\WlayerOX{\anycolI{1}\anycolI{2}}{\Gposalt}{\themod}=\Glayer$. According to \ref{result:color_distance_under_monoidal_product-1}, those are exactly those $\Gposalt\in\SYnumbers{\Tsumof{\anycolI{1}}}$ with  $\WlayerOX{\anycolI{1}}{\Gposalt}{\themod}=\Glayer$. Hence, this first part contributes $\WlengthX{\anycolI{1}}{\Glayer}{\themod}$ to $\WsliceOX{\anycolI{1}\anycolI{2}}{\Gpos}{\themod}$.
      \par
      The  second part is the set of all $\Gposalt\in\SYnumbers{\Tsumof{\anycolI{1}\anycolI{2}}}$ with $\WlayerOX{\anycolI{1}\anycolI{2}}{\Gposalt}{\themod}=\Glayer$ and $\Tsumof{\anycolI{1}}<\Gposalt\leq \Gpos$. By \ref{result:color_distance_under_monoidal_product-1} the condition $\WlayerOX{\anycolI{1}\anycolI{2}}{\Gposalt}{\themod}=\Glayer$ is equivalent to $\TlayerOX{\colsumX{\anycolI{1}}+\WlayerOX{\anycolI{2}}{\Gposalt-\Tsumof{\anycolI{1}}}{\themod}}{\themod}=\Glayer$, and thus to $\WlayerOX{\anycolI{2}}{\Gposalt-\Tsumof{\anycolI{1}}}{\themod}=\TlayerOX{\Glayer-\colsumX{\anycolI{1}}}{\themod}$ since $\WlayerOX{\anycolI{2}}{\Gposalt-\Tsumof{\anycolI{1}}}{\themod}$ is an element of $\SYnumbers{\themod}$. Because, likewise, $\TlayerOX{\Glayer-\colsumX{\anycolI{1}}}{\themod}=\WlayerOX{\anycolI{2}}{\Gpos-\Tsumof{\anycolI{1}}}{\themod}$ by the definition of $\Glayer$ the second part is actually the set of all  $\Gposalt\in\{\Tsumof{\anycolI{1}}+1,\ldots,\Tsumof{\anycolI{1}}+\Tsumof{\anycolI{2}}\}$ with $\WlayerOX{\anycolI{2}}{\Gposalt-\Tsumof{\anycolI{1}}}{\themod}=\WlayerOX{\anycolI{2}}{\Gpos-\Tsumof{\anycolI{1}}}{\themod}$ and $\Gposalt\leq \Gpos$. By another change of variables this is the same as the set of all $\Gposalt\in\SYnumbers{\Tsumof{\anycolI{2}}}$ with $\WlayerOX{\anycolI{2}}{\Gposalt}{\themod}=\WlayerOX{\anycolI{2}}{\Gpos-\Tsumof{\anycolI{1}}}{\themod}$ and $\Gposalt\leq \Gpos-\Tsumof{\anycolI{1}}$. The cardinality of this set is $\WsliceOX{\anycolI{2}}{\Gpos-\Tsumof{\anycolI{1}}}{\themod}$ by definition.
    \item \emph{Case~\ref*{result:color_distance_under_monoidal_product-4}.1.} If $\Gslice\leq \WlengthX{\anycolI{1}}{\Glayer}{\themod}$,  then the fact that  $ \WinvOX{\anycolI{1}}{\Gslice}{\Glayer}{\themod}\leq \Tsumof{\anycolI{1}}$ implies
      \begin{IEEEeqnarray*}{rCl}
       \WlayerOX{\anycolI{1}\anycolI{2}}{\WinvOX{\anycolI{1}}{\Gslice}{\Glayer}{\themod}}{\themod}=\WlayerOX{\anycolI{1}}{\WinvOX{\anycolI{1}}{\Gslice}{\Glayer}{\themod}}{\themod}=\Glayer 
      \end{IEEEeqnarray*}
      by \ref{result:color_distance_under_monoidal_product-1}, and
      \begin{IEEEeqnarray*}{rCl}
       \WsliceOX{\anycolI{1}\anycolI{2}}{\WinvOX{\anycolI{1}}{\Gslice}{\Glayer}{\themod}}{\themod}=\WsliceOX{\anycolI{1}}{\WinvOX{\anycolI{1}}{\Gslice}{\Glayer}{\themod}}{\themod}=\Gslice 
      \end{IEEEeqnarray*}
       by \ref{result:color_distance_under_monoidal_product-3}. Thus, $\WinvOX{\anycolI{1}\anycolI{2}}{\Gslice}{\Glayer}{\themod}=\WinvOX{\anycolI{1}}{\Gslice}{\Glayer}{\themod}$ in this case.
      \par
      \emph{Case~\ref*{result:color_distance_under_monoidal_product-4}.2.} If $ \WlengthX{\anycolI{1}}{\Glayer}{\themod}<\Gslice$, instead,  and if $\GsliceI{2}\Seqpd \Gslice-\WlengthX{\anycolI{1}}{\Glayer}{\themod}$ and $\GlayerI{2}\Seqpd  \TlayerOX{\Glayer-\colsumX{\anycolI{1}}}{\themod}$ then \ref{result:color_distance_under_monoidal_product-2} guarantees that  $\Gpos\Seqpd \Tsumof{\anycolI{1}}+\WinvOX{\anycolI{2}}{\GsliceI{2}}{\GlayerI{2}}{\themod}$ is well\-/defined.       Moreover, since $\WlayerOX{\anycolI{2}}{\WinvOX{\anycolI{2}}{\GsliceI{2}}{\GlayerI{2}}{\themod}}{\themod}=\GlayerI{2}$, then $\WlayerOX{\anycolI{2}}{\Gpos-\Tsumof{\anycolI{1}}}{\themod}=\GlayerI{2}$. Because  $\Tsumof{\anycolI{1}}<\Gpos$, applying \ref{result:color_distance_under_monoidal_product-1} thus shows 
      \begin{IEEEeqnarray*}{rCl}
        \WlayerOX{\anycolI{1}\anycolI{2}}{\Gpos}{\themod}&=&\TlayerOX{\colsumX{\anycolI{1}}+\WlayerOX{\anycolI{2}}{\Gpos-\Tsumof{\anycolI{1}}}{\themod}}{\themod}\\
        &=&\TlayerOX{\colsumX{\anycolI{1}}+\GlayerI{2}}{\themod}\\
        &=&\Glayer.
      \end{IEEEeqnarray*}
      \par
      This can now be combined with the fact that  $\WsliceOX{\anycolI{2}}{\Gpos-\Tsumof{\anycolI{1}}}{\themod}=\GsliceI{2}$ since $\WsliceOX{\anycolI{2}}{\WinvOX{\anycolI{2}}{\GsliceI{2}}{\GlayerI{2}}{\themod}}{\themod}=\GsliceI{2}$.
Namely, these two, together with \ref{result:color_distance_under_monoidal_product-3}, imply
      \begin{IEEEeqnarray*}{rCl}
        \IEEEeqnarraymulticol{3}{l}{
          \WsliceOX{\anycolI{1}\anycolI{2}}{\Gpos}{\themod}
        }\\
\hspace{1em}        &=&           \WlengthX{\anycolI{1}}{\TlayerOX{\colsumX{\anycolI{1}}+\WlayerOX{\anycolI{2}}{\Gpos-\Tsumof{\anycolI{1}}}{\themod}}{\themod}}{\themod}+\WsliceOX{\anycolI{2}}{\Gpos-\Tsumof{\anycolI{1}}}{\themod}\\
        &=&           \WlengthX{\anycolI{1}}{\Glayer}{\themod}+\GsliceI{2}\\
        &=&\Gslice.
      \end{IEEEeqnarray*}
      Hence, $\Gpos=\WinvOX{\anycolI{1}\anycolI{2}}{\Gslice}{\Glayer}{\themod}$, as claimed.
      \qedhere
    \end{enumerate}
  \end{proof}

  \subsubsection{Behavior under involution}
  Finally, the below lemma explains how the the auxiliary mappings transform under the involution of $\Scolormonoid$.
\begin{lemma}
  \label{result:color_distance_under_monoidal_involution}
Let   $\anycol\in\Scolormonoid$ be arbitrary. 
  \begin{enumerate}
  \item\label{result:color_distance_under_monoidal_involution-1} For any $\Gpos\in\SYnumbers{\Tsumof{\anycol^\ast}}$ 
    \begin{IEEEeqnarray*}{rCl}
      \WlayerOX{\anycol^\ast}{\Gpos}{\themod}=\TlayerOX{-\colsumX{\anycol}+\WlayerOX{\anycol}{\Tsumof{\anycol}-\Gpos+1}{\themod}}{\themod}.
    \end{IEEEeqnarray*}
  \item\label{result:color_distance_under_monoidal_involution-2} For any $\Glayer\in \SYnumbers{\themod}$
    \begin{IEEEeqnarray*}{rCl}
      \WlengthX{\anycol^\ast}{\Glayer}{\themod}&=&\WlengthX{\anycol}{\TlayerOX{\Glayer+\colsumX{\anycol}}{\themod}}{\themod}.
    \end{IEEEeqnarray*}
  \item\label{result:color_distance_under_monoidal_involution-3} For any $\Gpos\in \SYnumbers{\Tsumof{\anycol^\ast}}$
    \begin{IEEEeqnarray*}{rCl}
      \WsliceOX{\anycol^\ast}{\Gpos}{\themod}&=&\WlengthX{\anycol}{\WlayerOX{\anycol}{\Tsumof{\anycol}-\Gpos+1}{\themod}}{\themod}-\WsliceOX{\anycol}{\Tsumof{\anycol}-\Gpos+1}{\themod}+1.
    \end{IEEEeqnarray*}
  \item\label{result:color_distance_under_monoidal_involution-4} For any $\Glayer\in \SYnumbers{\themod}$ and any $\Gslice\in \SYnumbers{\WlengthX{\anycol^\ast}{\Glayer}{\themod}}$
    \begin{IEEEeqnarray*}{rCl}
      \IEEEeqnarraymulticol{3}{l}{
        \WinvOX{\anycol^\ast}{\Gslice}{\Glayer}{\themod}
      }\\
      &=&\Tsumof{\anycol}-\WinvOX{\anycol}{\WlengthX{\anycol}{\TlayerOX{\Glayer+\colsumX{\anycol}}{\themod}}{\themod}-\Gslice+1}{\TlayerOX{\Glayer+\colsumX{\anycol}}{\themod}}{\themod}+1.
    \end{IEEEeqnarray*}
  \end{enumerate}
  \end{lemma}
  \begin{proof}
    \newcommand{\nustar}{\Gslice^\ast}
    \newcommand{\mustar}{\Glayer^\ast}
    \begin{enumerate}[wide]
    \item Since $(\anycol^\ast)_{\Gposalt}=(\anycolX{\Tsumof{\anycol}-\Gposalt+1})^\ast$ for any $\Gposalt\in \SYnumbers{\Tsumof{\anycol}}$ 
      \begin{IEEEeqnarray*}{rCl}
        \WlayerOX{\anycol^\ast}{\Gpos}{\themod}&=&\textstyle\TlayerOX{\sum_{\Gposalt=1}^{\Gpos}\colsumX{(\anycolX{\Tsumof{\anycol}-\Gposalt+1})^\ast}+\Skronecker{(\anycolX{\Tsumof{\anycol}-\Gpos+1})^\ast}{\Sblack}}{\themod}\\
        &=&\textstyle\TlayerOX{-\sum_{\Gposalt=\Tsumof{\anycol}-\Gpos+1}^{\Tsumof{\anycol}}\colsumX{\anycolX{\Gposalt}}+\Skronecker{\anycolX{\Tsumof{\anycol}-\Gpos+1}}{\Swhite}}{\themod}\\
        &=& \textstyle\TlayerOX{-\colsumX{\anycol}+\sum_{\Gposalt=1}^{\Tsumof{\anycol}-\Gpos}\colsumX{\anycolX{\Gposalt}}+\Skronecker{\anycolX{\Tsumof{\anycol}-\Gpos+1}}{\Swhite}}{\themod}\\
        &=&\TlayerOX{-\colsumX{\anycol}+\WlayerOX{\anycol}{\Tsumof{\anycol}-\Gpos+1}{\themod}}{\themod}.
      \end{IEEEeqnarray*}
      where the identity $\colsumX{\anycolX{\Tsumof{\anycol}-\Gpos+1}}=\Skronecker{\anycolX{\Tsumof{\anycol}-\Gpos+1}}{\Swhite}-\Skronecker{\anycolX{\Tsumof{\anycol}-\Gpos+1}}{\Sblack}$ was used in the the last step.
    \item By \ref{result:color_distance_under_monoidal_involution-1}  any $\Gpos\in \SYnumbers{\Tsumof{\anycol^\ast}}$ satisfies $\WlayerOX{\anycol^\ast}{\Gpos}{\themod}=\Glayer$ if and only if $\TlayerOX{-\colsumX{\anycol}+\WlayerOX{\anycol}{\Tsumof{\anycol}-\Gpos+1}{\themod}}{\themod}=\Glayer$. Since $\WlayerOX{\anycol}{\Tsumof{\anycol}-\Gpos+1}{\themod}$ is an element of $\SYnumbers{\themod}$ this is the case if and only if $\WlayerOX{\anycol}{\Tsumof{\anycol}-\Gpos+1}{\themod}=\TlayerOX{\Glayer+\colsumX{\anycol}}{\themod}$.
    \item If $\Glayer\Seqpd \WlayerOX{\anycol^\ast}{\Gpos}{\themod}$, then  $\WsliceOX{\anycol^\ast}{\Gpos}{\themod}$ is the cardinality of the set of all $\Gposalt\in \SYnumbers{\Tsumof{\anycol^\ast}}$ with $\WlayerOX{\anycol^\ast}{\Gposalt}{\themod}=\Glayer$ and $\Gposalt\leq \Gpos$. By  \ref{result:color_distance_under_monoidal_involution-1} those are exactly the $\Gposalt\in \SYnumbers{\Tsumof{\anycol}}$ with $\WlayerOX{\anycol}{\Tsumof{\anycol}-\Gpos+1}{\themod}=\TlayerOX{\Glayer+\colsumX{\anycol}}{\themod}$.
      \par
      The change of variables $\Gposalt\to\Tsumof{\anycol}-\Gposaltalt+1$ does not change the cardinality. Hence, $\WsliceOX{\anycol^\ast}{\Gpos}{\themod}$ is also the number of all $\Gposaltalt\in \SYnumbers{\Tsumof{\anycol}}$ with $\WlayerOX{\anycol}{\Gposaltalt}{\themod}=\TlayerOX{\Glayer+\colsumX{\anycol}}{\themod}$ and $\Tsumof{\anycol}-\Gposaltalt+1\leq \Gpos$.
      \par
      Now is the time to consider a complement of this set.      There are $\WlengthX{\anycol}{\TlayerOX{\Glayer+\colsumX{\anycol}}{\themod}}{\themod}$ many  $\Gposaltalt\in\SYnumbers{\Tsumof{\anycol}}$ with $\WlayerOX{\anycol}{\Gposaltalt}{\themod}=\TlayerOX{\Glayer+\colsumX{\anycol}}{\themod}$ overall. Therefore, $\WlengthX{\anycol}{\TlayerOX{\Glayer+\colsumX{\anycol}}{\themod}}{\themod}-\WsliceOX{\anycol^\ast}{\Gpos}{\themod}$ is the cardinality of the set of all $\Gposaltalt\in \SYnumbers{\Tsumof{\anycol}}$ with $\WlayerOX{\anycol}{\Gposaltalt}{\themod}=\TlayerOX{\Glayer+\colsumX{\anycol}}{\themod}$ and $ \Gpos<\Tsumof{\anycol}-\Gposaltalt+1$ or, equivalently, $ \Gposaltalt<\Tsumof{\anycol}-\Gpos+1$.
      \par
      Of course, by the definition of $\Glayer$ and by \ref{result:color_distance_under_monoidal_involution-1} the position $\Tsumof{\anycol}-\Gpos+1$ is itself an element $\Gposaltalt$ of $\SYnumbers{\Tsumof{\anycol}}$ with $\WlayerOX{\anycol}{\Gposaltalt}{\themod}=\TlayerOX{\Glayer+\colsumX{\anycol}}{\themod}$. Hence, by including it in the set, the cardinality increases by $1$. In conclusion, $\WlengthX{\anycol}{\TlayerOX{\Glayer+\colsumX{\anycol}}{\themod}}{\themod}-\WsliceOX{\anycol^\ast}{\Gpos}{\themod}+1$ is precisely the number $\WsliceOX{\anycol}{\Tsumof{\anycol}-\Gpos+1}{\themod}$ of all $\Gposaltalt\in \SYnumbers{\Tsumof{\anycol}}$ with $\WlayerOX{\anycol}{\Gposaltalt}{\themod}=\TlayerOX{\Glayer+\colsumX{\anycol}}{\themod}$ and $ \Gpos\leq \Tsumof{\anycol}-\Gposaltalt+1$. Rearranging the equation thus proves the claim. 
    \item Finally, if $\mustar\Seqpd\TlayerOX{\Glayer+\colsumX{\anycol}}{\themod}$ and  $\nustar\Seqpd \WlengthX{\anycol}{\mustar}{\themod}-\Gslice+1$, then $\Gpos\Seqpd \Tsumof{\anycol}-\WinvOX{\anycol}{\nustar}{\mustar}{\themod}+1$ is well\-/defined by \ref{result:color_distance_under_monoidal_involution-2}. 
Considering that $\WlayerOX{\anycol}{\WinvOX{\anycol}{\nustar}{\mustar}{\themod}}{\themod}=\mustar$, applying \ref{result:color_distance_under_monoidal_involution-1} yields
      \begin{IEEEeqnarray*}{rCl}
        \WlayerOX{\anycol^\ast}{\Gpos}{\themod}&=&\TlayerOX{-\colsumX{\anycol}+\WlayerOX{\anycol}{\Tsumof{\anycol}-\Gpos+1}{\themod}}{\themod}\\
        &=&\TlayerOX{-\colsumX{\anycol}+\mustar}{\themod}\\
        &=&\Glayer.
      \end{IEEEeqnarray*}
Since, moreover, $\WsliceOX{\anycol}{\WinvOX{\anycol}{\nustar}{\mustar}{\themod}}{\themod}=\nustar$ it follows from \ref{result:color_distance_under_monoidal_involution-3} that
      \begin{IEEEeqnarray*}{rCl}
        \WsliceOX{\anycol^\ast}{\Gpos}{\themod}&=& \WlengthX{\anycol}{\WlayerOX{\anycol}{\Tsumof{\anycol}-\Gpos+1}{\themod}}{\themod}-\WsliceOX{\anycol}{\Tsumof{\anycol}-\Gpos+1}{\themod}+1.\\
        &=&\WlengthX{\anycol}{\mustar}{\themod}-\nustar+1\\
        &=&\Gslice.
      \end{IEEEeqnarray*}
      Thus, $\WinvOX{\anycol^\ast}{\Gslice}{\Glayer}{\themod}$, as asserted.
      \qedhere
    \end{enumerate}
  \end{proof}

  \subsection{Components of the defining morphism}
  Now, the  images of $\ast$\-/monomials under  $\bigwrmorph{\themod}{\thedim}$ can  be described.

\begin{proposition}
  \label{result:value_computation}
  For any $\anycol\in\Scolormonoid$ and  $\anyind\in \SYnumbers{\thedim}^{\Ssetmonoidalproduct \Tsumof{\anycol}}$ the first com\-po\-nent of $\bigwrmorph{\themod}{\thedim}\left(\textstyle\prod_{\Gpos=1}^{\Tsumof{\anycol}}\gens{\anyindX{\Gpos}}^{\anycolX{\Gpos}}\right)$ is $ \left(\prod_{\Gslice=1}^{\WlengthX{\anycol}{\Glayer}{\themod}}\gens{\anyindX{\WinvOX{\anycol}{\Gslice}{\Glayer}{\themod}}}^{\anycolX{\WinvOX{\anycol}{\Gslice}{\Glayer}{\themod}}}\right)_{\Glayer\in\SYnumbers{\themod}}$ and the second is $\TlayerOX{\colsumX{\anycol}}{\themod}$.
\end{proposition}
\begin{proof}
  \newcommand{\anyindI}[1]{i^{#1}}
  \newcommand{\anyindIX}[2]{i^{#1}_{#2}}
  \newcommand{\prodstring}{d^{\pi}}
  \newcommand{\prodstringX}[1]{d^{\pi}_{#1}}
  \newcommand{\prodlevel}{t_{\pi}}
  \newcommand{\prodcol}{e^{\pi}}
  \newcommand{\prodcolX}[1]{e^{\pi}_{#1}}
  \newcommand{\prodind}{i^{\pi}}
  \newcommand{\prodindX}[1]{i^{\pi}_{#1}}
  \newcommand{\invcol}{e^\iota}
  \newcommand{\invcolX}[1]{e^\iota_{#1}}
  \newcommand{\invind}{i^\iota}
  \newcommand{\invindX}[1]{i^\iota_{#1}}
  \newcommand{\invstring}{d^{\iota}}
  \newcommand{\invstringX}[1]{d^{\iota}_{#1}}
  \newcommand{\invlevel}{t_{\iota}}
  \renewcommand{\MstringI}[1]{\Mstring^{#1}}
  \renewcommand{\MstringIX}[2]{\Mstring^{#1}_{#2}}
  \renewcommand{\anycolI}[1]{\anycol^{#1}}
  \renewcommand{\anycolIX}[2]{\anycol^{#1}_{#2}}
  It is enough to verify that the proposed mapping has the  properties determining $\bigwrmorph{\themod}{\thedim}$ uniquely.
  \par
  \emph{Neutral element.} Lem\-ma~\ref{result:color_dinstace_on_identity} shows that the neutral element $1$ of $\frmonoidX{\thedim}$ is mapped to the neutral element  $((1,\ldots,1),\themod)$ of $(\frmonoidX{\thedim})^{\Ssetmonoidalproduct\thedim}\rtimes\Scyclicgroup{\themod}$.  
  \par
  \emph{Generators.} Similarly, it is immediate from Lem\-ma~\ref{result:color_dinstace_on_generator} that $\gens{\anyind}$ is sent to $((\gens{\anyind},1,\ldots,1),1)$ for any $\anyind\in\SYnumbers{\themod}$.
  \par
  \emph{Multiplication.} The mapping is moreover multiplicative as shown in the following. For any two elements $\anycolI{1}$ and $\anycolI{2}$ of $\Scolormonoid$ and any multi\-/indices $\anyindI{1}\in \SYnumbers{\thedim}^{\Ssetmonoidalproduct \Tsumof{\anycolI{1}}}$ and  $\anyindI{2}\in \SYnumbers{\thedim}^{\Ssetmonoidalproduct \Tsumof{\anycolI{2}}}$ it needs to be proved that  the product  of the values $(\MstringI{1},\MlevelI{1})$ of  $\prod_{\Gpos=1}^{\Tsumof{\anycolI{1}}}\gens{\anyindIX{1}{\Gpos}}^{\anycolIX{1}{\Gpos}}$ and $(\MstringI{2},\MlevelI{2})$ of  $\prod_{\Gpos=1}^{\Tsumof{\anycolI{2}}}\gens{\anyindIX{2}{\Gpos}}^{\anycolIX{2}{\Gpos}}$ is equal to the value $(\prodstring,\prodlevel)$ of the product  $(\prod_{\Gpos=1}^{\Tsumof{\anycolI{1}}}\gens{\anyindIX{1}{\Gpos}}^{\anycolIX{1}{\Gpos}})(\prod_{\Gpos=1}^{\Tsumof{\anycolI{2}}}\gens{\anyindIX{2}{\Gpos}}^{\anycolIX{2}{\Gpos}})$.
  \par
  Let $\prodcol\Seqpd\anycolI{1}\anycolI{2}$, and let also $\prodind\in\SYnumbers{\thedim}^{\Ssetmonoidalproduct \Tsumof{\anycolI{1}\anycolI{2}}}$ be such that for any $\Gpos\in \SYnumbers{\Tsumof{\anycolI{1}\anycolI{2}}}$, if $\Gpos\leq \Tsumof{\anycolI{1}}$, then  $\prodindX{\Gpos}=\anyindIX{1}{\Gpos}$, and, if $\Tsumof{\anycolI{1}}<\Gpos$, then $\prodindX{\Gpos}=\anyindIX{2}{\Gpos-\Tsumof{\anycolI{2}}}$. With these abbreviations,  $(\prod_{\Gpos=1}^{\Tsumof{\anycolI{1}}}\gens{\anyindIX{1}{\Gpos}}^{\anycolIX{1}{\Gpos}})(\prod_{\Gpos=1}^{\Tsumof{\anycolI{2}}}\gens{\anyindIX{2}{\Gpos}}^{\anycolIX{2}{\Gpos}})=\prod_{\Gpos=1}^{\Tsumof{\prodcol}}\gens{\prodindX{\Gpos}}^{\prodcolX{\Gpos}}$.
  \par
  The definition of $(\frmonoidX{\thedim})^{\Ssetmonoidalproduct\themod}\rtimes\Scyclicgroup{\themod}$ implies that  the product $(\MstringI{1},\MlevelI{1})(\MstringI{2},\MlevelI{2})$ has the second component $\TlayerOX{\MlevelI{1}+\MlevelI{2}}{\themod}=\TlayerOX{\colsumX{\anycolI{1}}+\colsumX{\anycolI{2}}}{\themod}=\TlayerOX{\colsumX{\anycolI{1}\anycolI{2}}}{\themod}=\TlayerOX{\colsumX{\prodcol}}{\themod}=\prodlevel$. Hence, only the first components need  further attention. By definition, for any $\Glayer\in \SYnumbers{\themod}$ the $\Glayer$\-/th entry of the first component of $(\MstringI{1},\MlevelI{1})(\MstringI{2},\MlevelI{2})$ is given by
  \begin{IEEEeqnarray*}{rCl}
    \IEEEeqnarraymulticol{3}{l}{ \MstringIX{1}{\Glayer}\MstringIX{2}{\TlayerOX{\Glayer-\MlevelI{1}}{\themod}}
    }\\
    \hspace{.5em}&=&\left(\prod_{\GsliceI{1}=1}^{\WlengthX{\anycolI{1}}{\Glayer}{\themod}}\gens{\anyindIX{1}{\WinvOX{\anycolI{1}}{\GsliceI{1}}{\Glayer}{\themod}}}^{\anycolIX{1}{\WinvOX{\anycolI{1}}{\GsliceI{1}}{\Glayer}{\themod}}}\right)\left(\prod_{\GsliceI{2}=1}^{\WlengthX{\anycolI{2}}{\TlayerOX{\Glayer-\colsumX{\anycolI{1}}}{\themod}}{\themod}}\gens{\anyindIX{2}{\WinvOX{\anycolI{2}}{\GsliceI{2}}{\TlayerOX{\Glayer-\colsumX{\anycolI{1}}}{\themod}}{\themod}}}^{\anycolIX{2}{\WinvOX{\anycolI{2}}{\GsliceI{2}}{\TlayerOX{\Glayer-\colsumX{\anycolI{1}}}{\themod}}{\themod}}}\right)\\
    &=&
    \prod_{\Gslice=1}^{\substack{\WlengthX{\anycolI{1}}{\Glayer}{\themod} \\ {}+\WlengthX{\anycolI{2}}{\TlayerOX{\Glayer-\colsumX{\anycolI{1}}}{\themod}}{\themod} }}
    \begin{dcases}
      \begin{rcases}
\gens{\anyindIX{1}{\WinvOX{\anycolI{1}}{\Gslice}{\Glayer}{\themod}}}^{\anycolIX{1}{\WinvOX{\anycolI{1}}{\Gslice}{\Glayer}{\themod}}}        &\Scase \Gslice\leq  \WlengthX{\anycolI{1}}{\Glayer}{\themod}\\
\gens{\anyindIX{2}{\WinvOX{\anycolI{2}}{\Gslice-\WlengthX{\anycolI{1}}{\Glayer}{\themod}}{\TlayerOX{\Glayer-\colsumX{\anycolI{1}}}{\themod}}{\themod}}}^{\anycolIX{2}{\WinvOX{\anycolI{2}}{\Gslice-\WlengthX{\anycolI{1}}{\Glayer}{\themod}}{\TlayerOX{\Glayer-\colsumX{\anycolI{1}}}{\themod}}{\themod}}}        &\Scase \WlengthX{\anycolI{1}}{\Glayer}{\themod}<\Gslice 
      \end{rcases}
    \end{dcases}.
  \end{IEEEeqnarray*}
Applying  Lem\-ma~\ref{result:color_distance_under_monoidal_product}   shows that this is equal to 
  \begin{IEEEeqnarray*}{rCl}
\MstringIX{1}{\Glayer}\MstringIX{2}{\TlayerOX{\Glayer-\MlevelI{1}}{\themod}}
    &=&
    \prod_{\Gslice=1}^{\WlengthX{\prodcol}{\Glayer}{\themod}}
    \begin{dcases}
      \begin{rcases}
\gens{\anyindIX{1}{\WinvOX{\prodcol}{\Gslice}{\Glayer}{\themod}}}^{\anycolIX{1}{\WinvOX{\prodcol}{\Gslice}{\Glayer}{\themod}}}        &\Scase \Gslice\leq  \WlengthX{\anycolI{1}}{\Glayer}{\themod}\\
\gens{\anyindIX{2}{\WinvOX{\prodcol}{\Gslice}{\Glayer}{\themod}-\Tsumof{\anycolI{1}}}}^{\anycolIX{2}{\WinvOX{\prodcol}{\Gslice}{\Glayer}{\themod}-\Tsumof{\anycolI{1}}}}        &\Scase \WlengthX{\anycolI{1}}{\Glayer}{\themod}<\Gslice 
      \end{rcases}
    \end{dcases}\\
    &=&
    \prod_{\Gslice=1}^{\WlengthX{\prodcol}{\Glayer}{\themod}} \gens{\prodindX{\WinvOX{\prodcol}{\Gslice}{\Glayer}{\themod}}}^{\prodcolX{\WinvOX{\prodcol}{\Gslice}{\Glayer}{\themod}}}
    =\prodstringX{\Glayer}.
  \end{IEEEeqnarray*}
Thus, indeed, $(\MstringI{1},\MlevelI{1})(\MstringI{2},\MlevelI{2})=(\prodstring,\prodlevel)$. The mapping is multiplicative.
  \par
  \emph{Involution.} It remains to show that it also preserves the involution. For any $\anycol\in\Scolormonoid$ and any $\anyind\in \SYnumbers{\thedim}^{\Ssetmonoidalproduct \Tsumof{\anycol}}$, if $(\Mstring,\Mlevel)$ is the value of $\prod_{\Gpos=1}^{\Tsumof{\anycol}}\gens{\anyindX{\Gpos}}^{\anycolX{\Gpos}}$, then it needs to be proved that $(\Mstring,\Mlevel)^\ast$ is the value $(\invstring,\invlevel)$ of $(\prod_{\Gpos=1}^{\Tsumof{\anycol}}\gens{\anyindX{\Gpos}}^{\anycolX{\Gpos}})^\ast$.
  \par 
  If $\invcol\Seqpd \anycol^\ast$ and if the multi\-/index $\invind\in \SYnumbers{\thedim}^{\Ssetmonoidalproduct \Tsumof{\anycol}}$ is such that $\invindX{\Gpos}\Seqpd \anyindX{\Tsumof{\anycol}-\Gpos+1}$ for any $\Gpos\in \SYnumbers{\Tsumof{\anycol}}$, then $(\prod_{\Gpos=1}^{\Tsumof{\anycol}}\gens{\anyindX{\Gpos}}^{\anycolX{\Gpos}})^\ast=\prod_{\Gpos=1}^{\Tsumof{\anycol}}\gens{\invindX{\Gpos}}^{\invcolX{\Gpos}}$.
  \par
  According to the definition of $(\frmonoidX{\thedim})^{\Ssetmonoidalproduct\themod}\rtimes \Scyclicgroup{\themod}$ the second component of $(\Mstring,\Mlevel)^\ast$ is $\TlayerOX{-\Mlevel}{\themod}=\TlayerOX{-\colsumX{\anycol}}{\themod}=\TlayerOX{\colsumX{\anycol^\ast}}{\themod}=\TlayerOX{\colsumX{\invcol}}{\themod}=\invlevel$. The first components also agree: For any $\Glayer\in \SYnumbers{\themod}$ the $\Glayer$\-/th entry of the first component of $(\Mstring,\Mlevel)^\ast$ is given by
  \begin{IEEEeqnarray*}{rCl}
    (\MstringX{\TlayerOX{\Glayer+\Mlevel}{\themod}})^\ast
&=&\left(\prod_{\Gslice=1}^{\WlengthX{\anycol}{\TlayerOX{\Glayer+\colsumX{\anycol}}{\themod}}{\themod}}\gens{\anyindX{\WinvOX{\anycol}{\Gslice}{\TlayerOX{\Glayer+\colsumX{\anycol}}{\themod}}{\themod}}}^{\anycolX{\WinvOX{\anycol}{\Gslice}{\TlayerOX{\Glayer+\colsumX{\anycol}}{\themod}}{\themod}}}\right)^\ast\\
    &=&\prod_{\Gslice=1}^{\WlengthX{\anycol}{\TlayerOX{\Glayer+\colsumX{\anycol}}{\themod}}{\themod}}\gens{\anyindX{\WinvOX{\anycol}{\WlengthX{\anycol}{\TlayerOX{\Glayer+\colsumX{\anycol}}{\themod}}{\themod}-\Gslice+1}{\TlayerOX{\Glayer+\colsumX{\anycol}}{\themod}}{\themod}}}^{\left(\anycolX{\WinvOX{\anycol}{\WlengthX{\anycol}{\TlayerOX{\Glayer+\colsumX{\anycol}}{\themod}}{\themod}-\Gslice+1}{\TlayerOX{\Glayer+\colsumX{\anycol}}{\themod}}{\themod}}\right)^\ast}
  \end{IEEEeqnarray*}
  Now, it is Lem\-ma~\ref{result:color_distance_under_monoidal_involution} by whose application this is equal to
  \begin{IEEEeqnarray*}{rCl}
    (\MstringX{\TlayerOX{\Glayer+\Mlevel}{\themod}})^\ast&=&\prod_{\Gslice=1}^{\WlengthX{\anycol^\ast}{\Glayer}{\themod}}\gens{\anyindX{\Tsumof{\anycol}-\WinvOX{\anycol^\ast}{\Gslice}{\Glayer}{\themod}+1}}^{\left(\anycolX{\Tsumof{\anycol}-\WinvOX{\anycol^\ast}{\Gslice}{\Glayer}{\themod}+1}\right)^\ast}    =\prod_{\Gslice=1}^{\WlengthX{\invcol}{\Glayer}{\themod}}\gens{\invindX{\WinvOX{\invcol}{\Gslice}{\Glayer}{\themod}}}^{\invcolX{\WinvOX{\invcol}{\Gslice}{\Glayer}{\themod}}}
    =\invstringX{\Glayer}.
  \end{IEEEeqnarray*}
  Thus, $(\Mstring,\Mlevel)^\ast=(\invstring,\invlevel)$, as claimed. Altogether, this confirms that the mapping is identical to $\bigwrmorph{\themod}{\thedim}$.
\end{proof}
The morphism $\bigwrmorph{\themod}{1}$ of $\ast$\-/monoids from $\Scolormonoid$ to $(\Scolormonoid)^{\Ssetmonoidalproduct\themod}\rtimes\Scyclicgroup{\themod}$ will from now on be referred to more simply as $\wrmorph{\themod}$.
\begin{corollary}
  \label{result:value_computation-dimension_one}
For any $\anycol\in\Scolormonoid$ the first component of $\wrmorphX{\themod}{\anycol}$ is $(\WllX{\anycol}{\Glayer}{\themod})_{\Glayer\in \SYnumbers{\themod}}$ and the second is $\TlayerOX{\colsumX{\anycol}}{\themod}$.  
\end{corollary}
\begin{proof}
  The claim is the special case $\thedim=1$ of Pro\-po\-si\-tion~\ref{result:value_computation}.
\end{proof}

\begin{corollary}
  \label{result:value_computation-linear_version}
  For any closed nc subspace $\Gcompspace$ of $S^{\thedim-1}_{\Scomps,+}$, any  $\anycol\in\Scolormonoid$ and any $\anyind\in \SYnumbers{\thedim}^{\Ssetmonoidalproduct \Tsumof{\anycol}}$
\begin{IEEEeqnarray*}{rCl}
  \IEEEeqnarraymulticol{3}{l}{
\textstyle\embe{\themod}{\Gcompspace}\left(\spaceprojX{\Gcompspace^{\{\themod\}}}\left( \sphereprojX{\thedim}\left(\prod_{\Gpos=1}^{\Tsumof{\anycol}}\gens{\anyindX{\Gpos}}^{\anycolX{\Gpos}}\right)  \right)\right) }\\ \hspace{3em} &=&\textstyle\left(\bigotimes_{\Glayer=1}^{\themod}\left(\spaceprojX{\Gcompspace}\left(\sphereprojX{\thedim}\left(\prod_{\Gslice=1}^{\WlengthX{\anycol}{\Glayer}{\themod}}\gens{\anyindX{\WinvOX{\anycol}{\Gslice}{\Glayer}{\themod}}}^{\anycolX{\WinvOX{\anycol}{\Gslice}{\Glayer}{\themod}}}\right)\right)\right)\right)\otimes \TlayerOX{\colsumX{\anycol}}{\themod}.
  \end{IEEEeqnarray*}
\end{corollary}
\begin{proof} 
Follows by applying  $\Scomps[\Sargph]$ to the identity in Pro\-po\-si\-tion~\ref{result:value_computation} and using the fact that $\embe{\themod}{\Gcompspace}\Scomposition\spaceprojX{\Gcompspace^{\{\themod\}}}\Scomposition \sphereprojX{\thedim}= ((\spaceprojX{\Gcompspace}\Scomposition\sphereprojX{\thedim})^{\otimes\themod}\otimes \Sidentity)\Scomposition \Scomps[\bigwrmorph{\themod}{\thedim}]$.
\end{proof}

\section{\texorpdfstring{The lifted degrees of  $\ast$\-/monomials}{The partial degrees of  *-monomials}}
The morphism $\Sfromto{\Scoordalg{S^{\thedim-1}_{\Scomps,+}}}{\Scoordalg{\Gcompspace}^{\otimes\themod}\rtimes\Scyclicgroup{\themod}}$ as whose image $\Scoordalg{\Gcompspace^{\{\themod\}}}$ is defined for any closed nc subspace $\Gcompspace$ of $S^{\thedim-1}_{\Scomps,+}$, links two $\ast$\-/algebras which, if  $\Gcompspace$ is $\circlegroup$\-/invariant, are graded by different groups. This section points out that homogeneous elements of the domain are mapped to homogeneous elements of the codomain and explains how the degree in the codomain depends on the degree in the domain. The proof will be facilitated by the explicit formulas from Sec\-tion~\ref{division:explicit_formula_for_ast_monomials} for the images of $\ast$\-/monomials in the coordinate functions under the inducing morphism. The payoff will be a proof of \enquote{the first half} of the main result (see Co\-rol\-la\-ry~\ref{result:easy_inclusion}).

\subsection{The two different gradings}
  The $\ast$\-/monoid $\frmonoidX{\thedim}$ is $\Sintegers$\-/graded by the $\ast$\-/monoid morphism $\Sfromto{\frmonoidX{\thedim}}{\Sintegers}$ with $\gens{\anyind}\mapsto 1$ (and thus $\gens{\anyind}^\ast\mapsto-1$) for any $\anyind\in\SYnumbers{\thedim}$. In particular, the $\Sintegers$\-/grading of $\Scolormonoid=\frmonoidX{1}$ is induced by $\colsum$. The linear extension of this $\Sintegers$\-/grading on $\frmonoidX{\thedim}$ is the one inherited by $\Scoordalg{S^{\thedim-1}_{\Scomps,+}}$, and thus by $\Scoordalg{\Gcompspace}$ for any $\circlegroup$\-/invariant closed nc subspace $\Gcompspace$ of $S^{\thedim-1}_{\Scomps,+}$.
  \par
  In contrast, the $\Sintegers$\-/grading of $\frmonoidX{\thedim}$ induces a $\Sintegers^{\times \themod}\rtimes\Scyclicgroup{\themod}$\-/grading of the crossed product $(\frmonoidX{\thedim})^{\Ssetmonoidalproduct\themod}\rtimes\Scyclicgroup{\themod}$. Especially, in the $n=1$ case, the grading of $(\Scolormonoid)^{\Ssetmonoidalproduct \themod}\rtimes \Scyclicgroup{\themod}$ is induced by $\colsum^{\Ssetmonoidalproduct \themod}\Ssetmonoidalproduct \Sidentity$. The $\Sintegers^{\times \themod}\rtimes\Scyclicgroup{\themod}$\-/grading  of  $(\frmonoidX{\thedim})^{\Ssetmonoidalproduct\themod}\rtimes\Scyclicgroup{\themod}$ can be collapsed into a $\Sintegers$\-/grading by summing over the $\themod$ many $\Sintegers$\-/components and forgetting the  $\Scyclicgroup{\themod}$\-/component of the inducing $\ast$\-/monoid morphism.

\subsection{Existence of lifted degrees}
For the purpose of proving  the main result it will be sufficient to confine attention to the $\thedim=1$ case. The following lemma shows that for any $\anycol\in\Scolormonoid$ the $\Sintegers^{\times \themod}\rtimes\Scyclicgroup{\themod}$\-/degree of $\wrmorphX{\themod}{\anycol}$ only depends on the $\Sintegers$\-/degree of $\anycol$.
\begin{lemma}
  \label{result:descendence_to_integers}
  There exists a unique morphism   $\Sxfromto{\descwrmorph{\themod}}{\Sintegers}{\Sintegers^{\Ssetmonoidalproduct\themod}\rtimes\Scyclicgroup{\themod}}$ of $\ast$\-/monoids with $\descwrmorph{\themod}\Scomposition\colsum=(\colsum^{\Ssetmonoidalproduct \themod}\times\Sidentity)\Scomposition \wrmorph{\themod}$.
  \begin{IEEEeqnarray*}{rCl}
  \begin{tikzpicture}
    \def\Mx{1cm}
    \def\My{1cm}
    \node (fr) at ({0*\Mx},{4*\Mx}) {$\Scolormonoid$};
    \node (frwr) at ({4*\Mx},{4*\Mx}) {$(\Scolormonoid)^{\times \themod}\rtimes\Scyclicgroup{\themod}$};
    \node (sp) at ({0*\Mx},{2.5*\Mx}) {$\Sintegers$};
    \node (spwr) at ({4*\Mx},{2.5*\Mx}) {$\Sintegers^{\times \themod}\rtimes\Scyclicgroup{\themod}$};
    \draw[commutative diagrams/two heads] (fr) to node[left]  {$\colsum$}  (sp);
    \draw[commutative diagrams/to head] (fr) to node[above]  {$\wrmorph{\themod}$} (frwr);
    \draw[commutative diagrams/two heads] (frwr) to node[right]  {$\colsum^{\times \themod}\times \Sidentity$} (spwr);
    \draw[commutative diagrams/to head, commutative diagrams/hook] (sp) to node[below]  {$\descwrmorph{\themod}$} (spwr);
  \end{tikzpicture}
\end{IEEEeqnarray*}
\end{lemma}
\begin{proof}
  \newcommand{\anycolor}{c}
  \newcommand{\goodlayer}{\hat{\Glayer}}
  Since $\Sintegers$ is the quotient of $\Scolormonoid$ by the finest equivalence invariant under left and right multiplication and containing $\{(\Sempty,\Swhite\Sblack),(\Sempty,\Sblack\Swhite)\}$ it is enough to show that $(\colsum^{\Ssetmonoidalproduct \themod}\times\Sidentity)(\wrmorphX{\themod}{\Swhite\Sblack})=(\colsum^{\Ssetmonoidalproduct \themod}\times\Sidentity)(\wrmorphX{\themod}{\Sempty})=(\colsum^{\Ssetmonoidalproduct \themod}\times\Sidentity)(\wrmorphX{\themod}{\Sblack\Swhite})$, i.e., that $\wrmorphX{\themod}{\anycolor\anycolor^\ast}$ is annihilated by $\colsum^{\Ssetmonoidalproduct \themod}\times\Sidentity$ for any $\anycolor\in\Scolors$. By definition,  $\colsumX{\anycolor}=\Skronecker{\anycolor}{\Swhite}-\Skronecker{\anycolor}{\Sblack}$ or, equivalently, $\colsumX{\anycolor}+\Skronecker{\anycolor}{\Sblack}=\Skronecker{\anycolor}{\Swhite}$.
  Hence, the facts that $\WlayerOX{\anycolor\anycolor^\ast}{1}{\themod}=\TlayerOX{\colsumX{\anycolor}+\Skronecker{\anycolor}{\Sblack}}{\themod}$  and $\WlayerOX{\anycolor\anycolor^\ast}{2}{\themod}=\TlayerOX{\colsumX{\anycolor\anycolor^\ast}+\Skronecker{\anycolor^\ast}{\Sblack}}{\themod}=\TlayerOX{\Skronecker{\anycolor}{\Swhite}}{\themod}$ imply $\goodlayer\Seqpd\WlayerOX{\anycolor\anycolor^\ast}{1}{\themod}=\WlayerOX{\anycolor\anycolor^\ast}{2}{\themod}$.
  It follows that $\WsliceOX{\anycolor\anycolor^\ast}{\Gpos}{\themod}=\Gpos$ for any $\Gpos\in\SYnumbers{2}$, which means that for any $\Glayer\in\SYnumbers{\themod}$ the element $\WllX{\anycolor\anycolor^\ast}{\Glayer}{\themod}$ is $\anycolor\anycolor^\ast$ if $\Glayer=\goodlayer$ and is $\Sempty$ otherwise.
    According to Co\-rol\-la\-ry~\ref{result:value_computation-dimension_one}  and since $\TlayerOX{\colsumX{\anycolor\anycolor^\ast}}{\themod}=\themod$ this shows that $\wrmorphX{\themod}{\anycolor\anycolor^\ast}$ is indeed mapped to $0$ by $\colsum^{\Ssetmonoidalproduct \themod}\times\Sidentity$.    
\end{proof}

It will be useful to have names for the $\Sintegers^{\Ssetmonoidalproduct\themod} \rtimes\Scyclicgroup{\themod}$\-/degrees of the images of the elements of $\Sintegers$. Corollary~\ref{result:value_computation-dimension_one} shows that the $\Scyclicgroup{\themod}$\-/component is just $\TlayerOX{\Sargph}{\themod}$. 
\begin{notation}  
Let $(\TllX{\themod}{\Sargph}{\Glayer})_{\Glayer\in\SYnumbers{\themod}}$ be the $\Sintegers^{\Ssetmonoidalproduct\themod}$\-/component of the mapping $\descwrmorph{\themod}$ from Lem\-ma~\ref{result:descendence_to_integers}. 
\end{notation}
\subsection{Explicit formulas for the lifted degrees}
It is possible to be more precise about what the functions $(\TllX{\themod}{\Sargph}{\Glayer})_{\Glayer\in\SYnumbers{\themod}}$  actually compute about an integer. The following properties of the $1$\-/based quotient and remainder maps modulo $\themod$ will be used.
\begin{remark}
  \label{result:quotient_remainder-negatives}
  For any  $\Gdegree\in\Sintegers$
  \begin{enumerate}
  \item\label{result:quotient_remainder-negatives-1} $\TsliceOX{-\Gdegree}{\themod}$ is $-\TsliceOX{\Gdegree}{\themod}+1$ if $\TlayerOX{\Gdegree}{\themod}\neq \themod$ and is $-\TsliceOX{\Gdegree}{\themod}$ otherwise, and
\item\label{result:quotient_remainder-negatives-2}   $\TlayerOX{-\Gdegree}{\themod}$ is $\themod-\TlayerOX{\Gdegree}{\themod}$ if $\TlayerOX{\Gdegree}{\themod}\neq \themod$ and is $\themod$ otherwise.
  \end{enumerate}
\end{remark}
\begin{proof}
If $ \TlayerOX{\Gdegree}{\themod}\neq \themod$, then  $\Gdegree=(\TsliceOX{\Gdegree}{\themod}-1)\themod+\TlayerOX{\Gdegree}{\themod}$ shows that $-\Gdegree$ can be written as  $((-\TsliceOX{\Gdegree}{\themod}+1)-1)\themod+(\themod-\TlayerOX{\Gdegree}{\themod})$. If, instead, $ \TlayerOX{\Gdegree}{\themod}= \themod$, then $\Gdegree=\TsliceOX{\Gdegree}{\themod}\themod$ and thus $-\Gdegree=-\TsliceOX{\Gdegree}{\themod}\themod=(-\TsliceOX{\Gdegree}{\themod}-1)\themod+\themod$.
\end{proof}
\begin{proposition}
  \label{result:magic_numbers-expicit_formulas}
  For any $\Gdegree\in\Sintegers$ and any $\Glayer\in \SYnumbers{\themod}$ the integer  $\TllX{\themod}{\Gdegree}{\Glayer}$ is $\TsliceOX{\Gdegree}{\themod}$ if $\Glayer\leq \TlayerOX{\Gdegree}{\themod}$ and  is $\TsliceOX{\Gdegree}{\themod}-1$ otherwise. 
\end{proposition}
\begin{proof}
  \newcommand{\somecolor}{c}
  Let the element $\somecolor\in\Scolors$  be defined as  $\Swhite$ if $0\leq \Gdegree$, and as $\Sblack$ if $\Gdegree<0$. Then, $\colsumX{\somecolor^{|\Gdegree|}}=\Gdegree$ and thus by definition, $\TllX{\themod}{\Gdegree}{\Glayer}=\colsumX{\WllX{\somecolor^{|\Gdegree|}}{\Glayer}{\themod}}$. Moreover, being a subtuple of $\somecolor^{|\Gdegree|}$ of length $\WlengthX{\somecolor^{|\Gdegree|}}{\Glayer}{\themod}$, the element  $\WllX{\somecolor^{|\Gdegree|}}{\Glayer}{\themod}$ of $\Scolormonoid$ is necessarily given by $\somecolor^{\WlengthX{\somecolor^{|\Gdegree|}}{\Glayer}{\themod}}$. Hence, $\TllX{\themod}{\Gdegree}{\Glayer}=\colsumX{\somecolor^{\WlengthX{\somecolor^{|\Gdegree|}}{\Glayer}{\themod}}}=\colsumX{\somecolor}\WlengthX{\somecolor^{|\Gdegree|}}{\Glayer}{\themod}$. For any $\Gpos\in\SYnumbers{|\Gdegree|}$, furthermore,  $\WlayerOX{\somecolor^{|\Gdegree|}}{\Gpos}{\themod}=\TlayerOX{\sum_{\Gposalt=1}^{\Gpos}\colsumX{\somecolor}+\Skronecker{\somecolor}{\Sblack}}{\themod}=\TlayerOX{\colsumX{\somecolor}\Gpos+\Skronecker{\somecolor}{\Sblack}}{\themod}$. Thus, $\WlengthX{\somecolor^{|\Gdegree|}}{\Glayer}{\themod}$ is the number of all $\Gpos\in\SYnumbers{|\Gdegree|}$ with $\TlayerOX{\colsumX{\somecolor}\Gpos+\Skronecker{\somecolor}{\Sblack}}{\themod}=\Glayer$ or, equivalently, $\TlayerOX{\Gpos}{\themod}=\TlayerOX{\colsumX{\somecolor}(\Glayer-\Skronecker{\somecolor}{\Sblack})}{\themod}$. Thus, what has been shown so far is that
  \begin{IEEEeqnarray*}{rCl}
    \TllX{\themod}{\Gdegree}{\Glayer}&=&\colsumX{\somecolor}\, |\{\Gpos\in\SYnumbers{|\Gdegree|}\Ssetbuilder \TlayerOX{\Gpos}{\themod}=\TlayerOX{\colsumX{\somecolor}(\Glayer-\Skronecker{\somecolor}{\Sblack})}{\themod}\}|.    
  \end{IEEEeqnarray*}
Two cases can bedistinguished.
  \par
\emph{Case~1.}  If $0\leq \Gdegree$, then
  \begin{IEEEeqnarray*}{rCl}
    \TllX{\themod}{\Gdegree}{\Glayer}&=& |\{\Gpos\in\SYnumbers{\Gdegree}\Ssetbuilder \TlayerOX{\Gpos}{\themod}=\Glayer\}|.    
  \end{IEEEeqnarray*}
  Since $\Gdegree=(\TsliceOX{\Gdegree}{\themod}-1)\themod+\TlayerOX{\Gdegree}{\themod}$, there are in any case at least $\TsliceOX{\Gdegree}{\themod}-1$ many $\Gpos$ with $1\leq \Gpos\leq \Gdegree$ and  $\TlayerOX{\Gpos}{\themod}=\Glayer$, namely those of the form $(\Gslice-1)\themod+\Glayer$ for $\Gslice$ with $1\leq \Gslice< \TsliceOX{\Gdegree}{\themod}$. If and only if $\Glayer\leq \TlayerOX{\Gdegree}{\themod}$ is there one additional $\Gpos$, given by $(\TsliceOX{\Gdegree}{\themod}-1)\themod+\Glayer$. This proves the claim for $0\leq \Gdegree$.
  \par
\emph{Case~2.} Alternatively, if $ \Gdegree<0$, then
  \begin{IEEEeqnarray*}{rCl}
    \TllX{\themod}{\Gdegree}{\Glayer}
    &=& -|\{\Gpos\in\SYnumbers{-\Gdegree}\Ssetbuilder \TlayerOX{\Gpos}{\themod}=\themod+1-\Glayer\}|.    
  \end{IEEEeqnarray*}
since $\TlayerOX{1-\Glayer}{\themod}=\themod+1-\Glayer$ by  $-\themod+1\leq 1-\Glayer\leq 0$.
By the same reasoning as in Case~1 it follows that $\TllX{\themod}{\Gdegree}{\Glayer}$ is $-\TsliceOX{-\Gdegree}{\themod}$ if $\TlayerOX{1-\Glayer}{\themod}\leq \TlayerOX{-\Gdegree}{\themod}$ and $-(\TsliceOX{-\Gdegree}{\themod}-1)$ otherwise. As explained in the following, this is actually the same as $\TsliceOX{\Gdegree}{\themod}$ if $\Glayer\leq \TlayerOX{\Gdegree}{\themod}$ and $\TsliceOX{\Gdegree}{\themod}-1$ otherwise.
\par
  \emph{Case~2.1.} If $\TlayerOX{\Gdegree}{\themod}\neq \themod$, then 
  $\TlayerOX{-\Gdegree}{\themod}=\themod-\TlayerOX{\Gdegree}{\themod}$ by Lem\-ma~\hyperref[result:quotient_remainder-negatives-2]{\ref*{result:quotient_remainder-negatives}~\ref*{result:quotient_remainder-negatives-2}}. Hence, the condition $\themod+1-\Glayer\leq \TlayerOX{-\Gdegree}{\themod}$ is actually equivalent to $\TlayerOX{\Gdegree}{\themod}<\Glayer$. And, in this case $\TllX{\themod}{\Gdegree}{\Glayer}$ is $-\TsliceOX{-\Gdegree}{\themod}=\TsliceOX{\Gdegree}{\themod}-1$ by Lem\-ma~\hyperref[result:quotient_remainder-negatives-1]{\ref*{result:quotient_remainder-negatives}~\ref*{result:quotient_remainder-negatives-1}}, as claimed. Likewise, in the opposite case that $\Glayer\leq \TlayerOX{\Gdegree}{\themod}$ the value $-\TsliceOX{-\Gdegree}{\themod}+1$ is equal to the asserted $\TsliceOX{\Gdegree}{\themod}$ by the same lemma.
  \par 
  \emph{Case~2.2.} If, instead, $\TlayerOX{\Gdegree}{\themod}=\themod$, then 
Lem\-ma~\hyperref[result:quotient_remainder-negatives-2]{\ref*{result:quotient_remainder-negatives}~\ref*{result:quotient_remainder-negatives-2}}  gives $\TlayerOX{-\Gdegree}{\themod}=\themod$. Thus, the condition $\themod+1-\Glayer\leq \TlayerOX{-\Gdegree}{\themod}$ is always satisfied since $\themod+1-\Glayer\leq \themod$ by $1\leq \Glayer$. So is the inequality $\Glayer\leq \TlayerOX{\Gdegree}{\themod}$, which is why the two are equivalent. Moreover, the value $-\TsliceOX{-\Gdegree}{\themod}$ of  $\TllX{\themod}{\Gdegree}{\Glayer}$ is exactly the claimed $\TsliceOX{\Gdegree}{\themod}$ by Lem\-ma~\hyperref[result:quotient_remainder-negatives-1]{\ref*{result:quotient_remainder-negatives}~\ref*{result:quotient_remainder-negatives-1}}.
\end{proof}

For any closed nc subspace $\Gcompspace$ of $S^{\thedim-1}_{\Scomps,+}$ and any $\Gdegree\in\Sintegers$ let $\Scoordalg{\Gcompspace}_{\Gdegree}$ be the vector subspace of $\Scoordalg{\Gcompspace}$ spanned by all elements of the form $\spaceprojX{\Gcompspace}(\sphereprojX{\thedim}(\prod_{\Gpos=1}^{\Glength} \gens{\anyindX{\Gpos}}^{\anycolX{\Gpos}}))$, where $\Glength\in\Sintegersnn$ and $\anycol\in\Scolors^{\Ssetmonoidalproduct \Glength}$  and  $\anyind\in\SYnumbers{\thedim}^{\Ssetmonoidalproduct \Glength}$ can be arbitrary -- as long as $\colsumX{\anycol}=\Gdegree$. Beware that, while it is always true that $\Scoordalg{\Gcompspace}=\sum_{\Gdegree\in\Sintegers}\Scoordalg{\Gcompspace}_{\Gdegree}$, the sum is direct if only if $\Gcompspace$ is $\circlegroup$\-/invariant.

\begin{corollary}
  \label{result:easy_inclusion}
  For any closed nc subspace $\Gcompspace$ of $S^{\thedim-1}_{\Scomps,+}$  and any $\Gdegree\in\Sintegers$
  \begin{IEEEeqnarray*}{rCl}
    \IEEEeqnarraymulticol{3}{l}{
      \embe{\themod}{\Gcompspace}(\Scoordalg{\Gcompspace^{\{\themod\}}}_{\Gdegree})
      }\\ \hspace{3em}&\subseteq &\textstyle
\left(\Scoordalg{\Gcompspace}_{\TsliceOX{\Gdegree}{\themod}}\right)^{\TlayerOX{\Gdegree}{\themod}}\otimes\left(\Scoordalg{\Gcompspace}_{\TsliceOX{\Gdegree}{\themod}-1}\right)^{\themod-\TlayerOX{\Gdegree}{\themod}} \otimes \TlayerOX{\Gdegree}{\themod}.
  \end{IEEEeqnarray*}
\end{corollary}
\begin{proof}
 For any $\anycol\in\Scolormonoid$ with $\colsumX{\anycol}=\Gdegree$ and any $\anyind\in\SYnumbers{\thedim}^{\Ssetmonoidalproduct \Tsumof{\anycol}}$ by definition and Co\-rol\-la\-ry~\ref{result:value_computation-linear_version}
  \begin{IEEEeqnarray*}{rCl}
    \IEEEeqnarraymulticol{3}{l}{
      \textstyle   \embe{\themod}{\Gcompspace}(\spaceprojX{\Gcompspace^{\{\themod\}}}(\sphereprojX{\thedim}(\prod_{\Gpos=1}^{\Tsumof{\anycol}} \gens{\anyindX{\Gpos}}^{\anycolX{\Gpos}})))
    }\\
\hspace{4em}    &=&    \textstyle(\bigotimes_{\Glayer=1}^{\themod}\spaceprojX{\Gcompspace}(\sphereprojX{\thedim}(\prod_{\Gslice=1}^{\WlengthX{\anycol}{\Glayer}{\themod}}\gens{\anyindX{\WinvOX{\anycol}{\Gslice}{\Glayer}{\themod}}}^{\anycolX{\WinvOX{\anycol}{\Gslice}{\Glayer}{\themod}}})))\otimes \TlayerOX{\colsumX{\anycol}}{\themod}.
  \end{IEEEeqnarray*}
Since $\colsumX{\prod_{\Gslice=1}^{\WlengthX{\anycol}{\Glayer}{\themod}}\anycolX{\WinvOX{\anycol}{\Gslice}{\Glayer}{\themod}}}=\colsumX{\WllX{\anycol}{\Glayer}{\themod}}=\TllX{\themod}{\colsumX{\anycol}}{\Glayer}=\TllX{\themod}{\Gdegree}{\Glayer}$ for any $\Glayer\in \SYnumbers{\themod}$
 this proves $      \embe{\themod}{\Gcompspace}(\Scoordalg{\Gcompspace^{\{\themod\}}}_{\Gdegree})\subseteq
     (\bigotimes_{\Glayer=1}^{\themod}\Scoordalg{\Gcompspace}_{\TllX{\themod}{\Gdegree}{\Glayer}})\otimes \TlayerOX{\Gdegree}{\themod}
 $. Thus,  the claim follows by Proposition~\ref{result:magic_numbers-expicit_formulas}. 
\end{proof}

\subsection{Properties of the lifted degrees}
\label{division:properties_of_the_lifted_degrees}
The proof of the main result will use certain properties of the $\Sintegers^{\Ssetmonoidalproduct\themod}$\-/component $(\TllX{\themod}{\Sargph}{\Glayer})_{\Glayer\in \SYnumbers{\themod}}$ of   $\descwrmorph{\themod}$, the first one being injectivity.
\begin{lemma}
  \label{result:magic_numbers-sum}
  $\sum_{\Glayer=1}^{\themod}\TllX{\themod}{\Gdegree}{\Glayer}=\Gdegree$ for any $\Gdegree\in\Sintegers$.
\end{lemma}
\begin{proof}
The validity of the computation 
  \begin{IEEEeqnarray*}{rCl}   \textstyle\sum_{\Glayer=1}^{\themod}\TllX{\themod}{\Gdegree}{\Glayer}&=&\textstyle\sum_{\Glayer=1}^{\TlayerOX{\Gdegree}{\themod}}\TsliceOX{\Gdegree}{\themod}+\sum_{\Glayer=\TlayerOX{\Gdegree}{\themod}+1}^{\themod}(\TsliceOX{\Gdegree}{\themod}-1)\\
    &=&\TlayerOX{\Gdegree}{\themod}\TsliceOX{\Gdegree}{\themod}+(\themod-\TlayerOX{\Gdegree}{\themod})(\TsliceOX{\Gdegree}{\themod}-1)\\
    &=&(\TsliceOX{\Gdegree}{\themod}-1)\themod+\TlayerOX{\Gdegree}{\themod}\\
    &=&\Gdegree 
  \end{IEEEeqnarray*}
follows from Pro\-po\-si\-tion~\ref{result:magic_numbers-expicit_formulas}.
\end{proof}
In particular, if the $\Sintegers^{\Ssetmonoidalproduct\themod}\rtimes\Scyclicgroup{\themod}$\-/grading of $(\Scolormonoid)^{\Ssetmonoidalproduct \themod}\rtimes\Scyclicgroup{\themod}$ is collapsed to a $\Sintegers$\-/grading, then $\wrmorph{\themod}$ is a morphism of $\Sintegers$\-/graded $\ast$\-/monoids.
\par 
Since $\descwrmorph{\themod}$ is injective, its image can be given the induced total order of $\Sintegers$. Only the following few consequences of this fact will be employed later.
\begin{lemma}
    \label{result:magic_numbers-non_degeneracy-first_version}
    For any $\Gdegree\in\Sintegers$ the following are true.
      \begin{enumerate}
    \item\label{result:magic_numbers-non_degeneracy-first_version-1} If  $0<\Gdegree$, then  $0<\TllX{\themod}{\Gdegree}{1}$.
    \item\label{result:magic_numbers-non_degeneracy-first_version-2} If  $\Gdegree< 0$, then  $\TllX{\themod}{\Gdegree}{\themod}<0$.
    \end{enumerate}
\end{lemma}
\begin{proof}
By  Pro\-po\-si\-tion~\ref{result:magic_numbers-expicit_formulas}, for any $\Glayer\in \SYnumbers{\themod}$ the integer $\TllX{\themod}{\Gdegree}{\Glayer}$ is  $\TsliceOX{\Gdegree}{\themod}$ if  $\Glayer\leq \TlayerOX{\Gdegree}{\themod}$ and $\TsliceOX{\Gdegree}{\themod}-1$ otherwise.
  \par
Since $1\leq \TlayerOX{\Gdegree}{\themod}$ always holds,  $\TllX{\themod}{\Gdegree}{1}=\TsliceOX{\Gdegree}{\themod}$. But if
  $0<\Gdegree$, then $0<(\TsliceOX{\Gdegree}{\themod}-1)\themod+\TlayerOX{\Gdegree}{\themod}\leq (\TsliceOX{\Gdegree}{\themod}-1)\themod+\themod=\TsliceOX{\Gdegree}{\themod}\themod$ and thus $0<\TsliceOX{\Gdegree}{\themod}$. Hence, $0<\TllX{\themod}{\Gdegree}{1}$ then, as claimed in \ref{result:magic_numbers-non_degeneracy-first_version-1}.
  \par
  If $\Gdegree<0$, then it is always true that  $(\TsliceOX{\Gdegree}{\themod}-1)\themod\leq (\TsliceOX{\Gdegree}{\themod}-1)\themod+\TlayerOX{\Gdegree}{\themod}<0$ since $0\leq \TlayerOX{\Gdegree}{\themod}$. The conclusion that $\TsliceOX{\Gdegree}{\themod}-1<0$ proves \ref{result:magic_numbers-non_degeneracy-first_version-2} if $\TlayerOX{\Gdegree}{\themod}<\themod$ because then $\TllX{\themod}{\Gdegree}{\themod}=\TsliceOX{\Gdegree}{\themod}-1$. In the case that $\TlayerOX{\Gdegree}{\themod}=\themod$, and thus $\TllX{\themod}{\Gdegree}{\themod}=\TsliceOX{\Gdegree}{\themod}$, knowing that $\TsliceOX{\Gdegree}{\themod}-1<0$ is not enough in order to infer $\TllX{\themod}{\Gdegree}{\themod}<0$. However, $\TlayerOX{\Gdegree}{\themod}=\themod$ entails the stronger inequality $\TsliceOX{\Gdegree}{\themod}\themod=(\TsliceOX{\Gdegree}{\themod}-1)\themod+\TlayerOX{\Gdegree}{\themod}<0$ and thus $\TsliceOX{\Gdegree}{\themod}<0$. Thus,  \ref{result:magic_numbers-non_degeneracy-first_version-2} holds in this case also. 
\end{proof}
\begin{lemma}
    \label{result:magic_numbers-non_degeneracy}
For any $\Gdegree\in\Sintegers$, if   $\TllX{\themod}{\Gdegree}{\Glayer}=0$ for any $\Glayer\in \SYnumbers{\themod}$, then $\Gdegree=0$, and vice versa.
\end{lemma}
\begin{proof}
  Follows immediately from Lem\-ma~\ref{result:magic_numbers-non_degeneracy-first_version} by combining the contrapositions of  \ref{result:magic_numbers-non_degeneracy-first_version-1} and \ref{result:magic_numbers-non_degeneracy-first_version-2}.
\end{proof}

\begin{lemma}
\label{result:magic_numbers-sign_consistency}
  For any $\Gdegree\in\Sintegers$ with $\Gdegree\neq 0$ either $0<\Gdegree$ and $0\leq \TllX{\themod}{\Gdegree}{\Glayer}$ for all $\Glayer\in \SYnumbers{\themod}$ simultaneously or $\Gdegree<0$ and $ \TllX{\themod}{\Gdegree}{\Glayer}\leq 0$ for all $\Glayer\in \SYnumbers{\themod}$ simultaneously.
\end{lemma}
\begin{proof}
By Lem\-ma~\ref{result:magic_numbers-non_degeneracy-first_version} it is enough to prove that there can be no elements $\GlayerI{1} $ and $\GlayerI{2}$ of $\SYnumbers{\themod}$ with $\TllX{\themod}{\Gdegree}{\GlayerI{1}}<0<\TllX{\themod}{\Gdegree}{\GlayerI{2}}$. 
By Pro\-po\-si\-tion~\ref{result:magic_numbers-expicit_formulas} the existence of such $\GlayerI{1} $ and $\GlayerI{2}$ would imply  $\TsliceOX{\Gdegree}{\themod}-1\leq \TllX{\themod}{\Gdegree}{\GlayerI{1}}<0<\TllX{\themod}{\Gdegree}{\GlayerI{2}}\leq \TsliceOX{\Gdegree}{\themod}$, which is impossible.
\end{proof}

\section{Implications of the free sphere relations}
So far, it has been shown that for any $\circlegroup$\-/invariant closed nc subspace $\Gcompspace$ of $S^{\thedim-1}_{\Scomps,+}$ the inducing morphism $\Sfromto{\Scoordalg{S^{\thedim-1}_{\Scomps,+}}}{\Scoordalg{\Gcompspace}^{\otimes \themod}\rtimes\Scyclicgroup{\themod}}$ of $\Gcompspace^{\{\themod\}}$ maps $\Sintegers$\-/homogeneous elements to $\Sintegers^{\Ssetmonoidalproduct\themod}\rtimes\Scyclicgroup{\themod}$\-/homogeneous elements. It has also been recognized which $\Sintegers^{\Ssetmonoidalproduct\themod}\rtimes\Scyclicgroup{\themod}$\-/degrees these images have. What solely remains to be appreciated is that, actually, all conceivable $\Sintegers^{\Ssetmonoidalproduct\themod}\rtimes\Scyclicgroup{\themod}$\-/homogeneous elements of those degrees belong to the image of the inducing morphism. 
\par
In fact, recognizing this in the special case $\Gcompspace=S^{\thedim-1}_{\Scomps,+}$ will suffice in order to prove the \enquote{second half} of the main result  (Co\-rol\-la\-ry~\ref{result:hard_inclusion}). Even better, it will be possible to additionally assume $\thedim=1$ for much of the proof.

\subsection{The free sphere relations}
{
\newcommand{\anyleftcol}{b_1}
\newcommand{\anyrightcol}{b_2}
\newcommand{\anycolor}{c}
  In the $\thedim=1$ case the  relations
$\sum_{\anyind=1}^{\thedim}\gens{\anyind}\gens{\anyind}^\ast=1=\sum_{\anyind=1}^{\thedim}\gens{\anyind}^\ast\gens{\anyind}$ of $\Scoordalg{S^{\thedim-1}_{\Scomps,+}}$ degenerate to become the bimonomial relations $\Swhite\Sblack=\Sempty=\Sblack\Swhite$ of $\Sintegers$. The price for devolving the  general $\thedim$ case to this combinatorial setting is that the free sphere relations will appear in the following via a partial order instead of an equivalence. 
\par 
Let $\erasableto$ be the finest reflexive transitive binary relation  on $\Scolormonoid$ which is invariant under left and right multiplication and contains $(\Sempty,\Swhite\Sblack)$ and $(\Sempty,\Sblack\Swhite)$. For example, $\Swhite\erasabletoX\Swhite\Sblack\Swhite\erasabletoX\Swhite\Sblack\Sblack\Swhite\Swhite$ but $\Swhite\Sblack\nerasabletoX\Sempty$.
\par 
When working with $\erasableto$, it will be useful to consider also the fi\-nest re\-la\-tion  $\auxrelation$ on $\Scolormonoid$ invariant under left and right mul\-ti\-pli\-ca\-tion and including $\{(\Sempty,\Swhite\Sblack),(\Sempty,\Sblack\Swhite)\}$. In other words, $\auxrelation$ con\-sists of the pairs $(\anyleftcol\anyrightcol,\anyleftcol\anycolor\anycolor^\ast\anyrightcol)$ for any elements $\anyleftcol$ and $\anyrightcol$ of $\Scolormonoid$ and any $\anycolor\in\Scolors$. Then,   $\erasableto$ is the finest reflexive transitive relation on $\Scolormonoid$ containing $\auxrelation$.
It should be noted that  $\erasableto$ is a partial order.
\par
The following well-known  description of  $\erasableto$ will be required.
}
\par
{
\newcommand{\backins}{h}
\newcommand{\backinsX}[1]{\backins_{#1}}
\newcommand{\erasedcol}{d}
\newcommand{\erasedcolX}[1]{\erasedcol_{#1}}
\newcommand{\originalcol}{\anycol}
\newcommand{\originalpos}{\Gpos} 
\newcommand{\originalcolX}[1]{\originalcol_{#1}}
\newcommand{\erasedlength}{\Tsumof{\erasedcol}}
\newcommand{\originallength}{\Tsumof{\originalcol}}
  \newcommand{\numofsteps}{m}
  \newcommand{\stepc}{j}
  \newcommand{\colstep}[1]{e_{#1}}
  \newcommand{\colstepX}[2]{e_{#1,#2}}
  \newcommand{\lenstep}[1]{\Tsumof{\colstep{#1}}}
  \newcommand{\inspoint}{k_1}
  \newcommand{\anyleftcol}{b_1}
    \newcommand{\anyleftcolX}[1]{b_{1,#1}}  
    \newcommand{\anyrightcol}{b_2}
    \newcommand{\anyrightcolX}[1]{b_{2,#1}}
      \newcommand{\anyleftlen}{t_1}
    \newcommand{\anyrightlen}{t_2}
\newcommand{\erasedcolor}{c}
\newcommand{\smallbackins}{f}
\newcommand{\smallbackinsX}[1]{\smallbackins_{#1}}
\newcommand{\tinybackins}{g}
\newcommand{\tinybackinsX}[1]{\tinybackins_{#1}}
\newcommand{\succofinspoint}{k_2}
\newcommand{\aliaset}{\mathnormal{\preceq}}
\newcommand{\aliasetX}{\mathbin{\preceq}}
\newcommand{\backinsI}[1]{\backins_{#1}}
\newcommand{\backinsIX}[2]{\backins_{#1,#2}}
\newcommand{\firstlen}{\Glength}
\newcommand{\firstcol}{\anycol}
\newcommand{\firstcolX}[1]{\firstcol_{#1}}
\newcommand{\firstins}{\backins}
\newcommand{\firstinsX}[1]{\firstins_{#1}}
\newcommand{\secondlen}{\Glength'}
\newcommand{\secondcol}{\anycol'}
\newcommand{\secondcolX}[1]{\secondcol_{#1}}
\newcommand{\secondins}{\backins'}
\newcommand{\secondinsX}[1]{\secondins_{#1}}
\newcommand{\thirdlen}{\Glength''}
\newcommand{\thirdcol}{\anycol''}
\newcommand{\thirdcolX}[1]{\thirdcol_{#1}}
\newcommand{\thirdins}{\backins''}
\newcommand{\thirdinsX}[1]{\thirdins_{#1}}
\newcommand{\firstpos}{k}
\newcommand{\secondpos}{k'}
\newcommand{\anycolor}{c}
\newcommand{\bigbackins}{g}
\newcommand{\bigbackinsX}[1]{\bigbackins_{#1}}
\newcommand{\bigpos}{x}
\newcommand{\bigposalt}{\bigpos'}
\newcommand{\proderasedcol}{a^{-}}
\newcommand{\proderasedcolX}[1]{\proderasedcol_{#1}}
\newcommand{\prodoriginalcol}{a}
\newcommand{\prodoriginalcolX}[1]{\prodoriginalcol_{#1}}
\newcommand{\neulen}[1]{t_{#1}}
\newcommand{\neupart}[1]{b_{#1}}
\newcommand{\neupartX}[2]{b_{#1,#2}}
\newcommand{\neupos}{i}
\newcommand{\specialk}{j}
\newcommand{\specialx}{\hat{k}}
\newcommand{\erasedpos}{j}
\newcommand{\erasedposalt}{\erasedpos'}
\begin{lemma}  
  \label{result:reducing_relation-equivalent_description}
Any two  e\-le\-ments $\erasedcol$ and $\originalcol$ of $\Scolormonoid$ satisfy $\erasedcol\erasabletoX\originalcol$ if and only if $\erasedlength\leq \originallength$ and $\colsumX{\erasedcol}=\colsumX{\originalcol}$ and there exists a strict\-ly in\-crea\-sing map\-ping $\Sxfromto{\backins}{\SYnumbers{\erasedlength}}{\SYnumbers{\originallength}}$ such that $\erasedcolX{\erasedpos}=\originalcolX{\backinsX{\erasedpos}}$  for any $\erasedpos\in\SYnumbers{\erasedlength}$ and such that, if $\erasedcol\neq \Sempty$, then $\sum_{1\leq \originalpos<\backinsX{1}}\colsumX{\originalcolX{\originalpos}}=0$, and $\sum_{\backinsX{\erasedpos-1}<\originalpos<\backinsX{\erasedpos}}\colsumX{\originalcolX{\originalpos}}=0$ for any $\erasedpos\in\SYnumbers{\erasedlength}$ with $1<\erasedpos$, and  $\sum_{\backinsX{\erasedlength}<\originalpos\leq \originallength}\colsumX{\originalcolX{\originalpos}}=0$.
\end{lemma}
}
\par 
On   $\Scolormulti{\themod}$, let  $\Perasableto{\themod}$ be the relation which contains any pair  $(\Mstring,\Mstringalt)$ of elements if and only if $\MstringX{\Glayer}\erasabletoX\MstringaltX{\Glayer}$ for each $\Glayer\in\SYnumbers{\themod}$. It, too, is a partial order since $\erasableto$ is.
\par
Finally, let $\wrerasableto{\themod}$ be the relation on    $\Scolorwreath{\themod}$ which for any elements $(\Mstring,\Mlevel)$ and $(\Mstringalt,\Mlevelalt)$ contains $((\Mstring,\Mlevel),(\Mstringalt,\Mlevelalt))$ if and only if $\Mstring\PerasabletoX{\themod}\Mstringalt$  and $\Mlevel=\Mlevelalt$. Like $\erasableto$ and $\Perasableto{\themod}$, also $\wrerasableto{\themod}$ is a partial order.
\par
{
\newcommand{\speciallayer}{\hat{\Glayer}}
It will be useful to have another characterization of it. Let $\goodrelation{\themod}$ be the relation on $\Scolorwreath{\themod}$ consisting of all pairs  $((\Mstring,\Mlevel),(\Mstringalt,\Mlevelalt))$ of elements  such that $\Mlevel=\Mlevelalt$ and such that there exists $\speciallayer\in\SYnumbers{\themod}$ with $\MstringX{\speciallayer}\auxrelationX\MstringaltX{\speciallayer}$  and $\MstringX{\Glayer}=\MstringaltX{\Glayer}$ for any $\Glayer\in \SYnumbers{\themod}$ with $\Glayer\neq \speciallayer$.   Then, 
  $\wrerasableto{\themod}$ is the finest reflexive transitive relation on $\Scolorwreath{\themod}$ containing $\goodrelation{\themod}$. 
}

\subsection{Reduction to a combinatorial problem}
As shown in the following, the question which $\Sintegers^{\Ssetmonoidalproduct\themod}\rtimes \Scyclicgroup{\themod}$\-/homogeneous elements have preimages under the inducing morphism can be reduced to a combinatorial question about $\wrmorph{\themod}$ and $\wrerasableto{\themod}$.
\par
\begin{notation}
  Let $\goodset{\themod}{\thedim}$ denote the set of all $(\Mstring,\Mlevel)\in\Scolorwreath{\themod}$ such that the image of $((\sphereprojX{\thedim})^{\otimes\themod}\otimes\Sidentity)\Scomposition\Scomps[ \bigwrmorph{\themod}{\thedim}]$ contains
  \begin{IEEEeqnarray*}{rCl}
  \textstyle\left(\bigotimes_{\Glayer=1}^{\themod} \left(\prod_{\Gslice=1}^{\Tsumof{\MstringX{\Glayer}}}\sphereprojX{\thedim}(\gens{\MstringindXX{\Glayer}{\Gslice}}^{\MstringXX{\Glayer}{\Gslice}})\right)\right)\otimes \Mlevel  
  \end{IEEEeqnarray*}
   for any $(\MstringindX{\Glayer})_{\Glayer\in \SYnumbers{\themod}}$ such that  $\MstringindX{\Glayer}\in \SYnumbers{\thedim}^{\Ssetmonoidalproduct \Tsumof{\MstringX{\Glayer}}}$ for any $\Glayer\in\SYnumbers{\themod}$.
\end{notation}
The $\ast$\-/monoid $(\frmonoidX{\thedim})^{\Ssetmonoidalproduct\themod}\rtimes\Scyclicgroup{\themod}$ is graded not just by the group $\Sintegers^{\Ssetmonoidalproduct\themod}\rtimes\Scyclicgroup{\themod}$, as already noted, but also by the monoid $(\Scolormonoid)^{\Ssetmonoidalproduct\themod}\rtimes\Scyclicgroup{\themod}$. And, the grading by the former factors through that by the latter. The image of the subset $(\frmonoidX{\thedim})^{\Ssetmonoidalproduct\themod}\Ssetmonoidalproduct\SYnumbers{\themod}$ of $\Scomps[\frmonoidX{\thedim}^{\Ssetmonoidalproduct\themod}\rtimes\Scyclicgroup{\themod}]\cong \Scomps[\frmonoidX{\thedim}]^{\otimes\themod}\rtimes\Scyclicgroup{\themod}$ under $(\sphereprojX{\thedim})^{\otimes\themod}\otimes\Sidentity$ spans $\Scoordalg{S^{\thedim-1}_{\Scomps,+}}^{\otimes\themod}\rtimes \Scyclicgroup{\themod}$. The set $\goodset{\themod}{\thedim}$ contains exactly all  $(\Scolormonoid)^{\Ssetmonoidalproduct\themod}\rtimes\Scyclicgroup{\themod}$\-/degrees $(\Mstring,\Mlevel)$ for which any  element of that spanning set which has degree $(\Mstring,\Mlevel)$ is constructable by linear combination from the image of the image of $\bigwrmorph{\themod}{\thedim}$ under $(\sphereprojX{\thedim})^{\otimes\themod}\otimes\Sidentity$. Consequently, the following holds.
\begin{lemma}
  \label{result:subalgebra_contains_image}
  $\goodset{\themod}{\thedim}$ contains the image of $\wrmorph{\themod}$.
\end{lemma}
\begin{proof}
  Given any $\anycol\in\Scolormonoid$ and any $(\MstringindX{\Glayer})_{\Glayer\in \SYnumbers{\themod}}$ such that  $\MstringindX{\Glayer}\in \SYnumbers{\thedim}^{\Ssetmonoidalproduct \WlengthX{\anycol}{\Glayer}{\themod}}$ for any $\Glayer\in\SYnumbers{\themod}$, let $\anyindX{\Gpos}\Seqpd \MstringindXX{\WlayerOX{\anycol}{\Gpos}{\themod}}{\WsliceOX{\anycol}{\Gpos}{\themod}}$ for any $\Gpos\in\SYnumbers{\Tsumof{\anycol}}$. By definition, $\anyindX{\WinvOX{\anycol}{\Gslice}{\Glayer}{\themod}}=\MstringindXX{\Glayer}{\Gslice}$ for any $\Glayer\in \SYnumbers{\themod}$ and $\Gslice\in \SYnumbers{\WlengthX{\anycol}{\Glayer}{\themod}}$. Hence, $\wrmorphX{\themod}{\anycol}\in \goodset{\themod}{\thedim}$ follows by applying $(\sphereprojX{\thedim})^{\otimes\themod}\otimes\Sidentity$ to both sides of the identity in Co\-rol\-la\-ry~\ref{result:value_computation-linear_version}.
\end{proof}

The below lemma is  where the relations $\sum_{\anyind=1}^{\thedim}\gens{\anyind}\gens{\anyind}^\ast=1=\sum_{\anyind=1}^{\thedim}\gens{\anyind}^\ast\gens{\anyind}$ are used explicitly.

\begin{lemma}
  \label{result:subalgebra_downward_closed}
  $\goodset{\themod}{\thedim}$ is downward closed with respect to $\wrerasableto{\themod}$.
\end{lemma}
 \begin{proof}
   \newcommand{\relevantlayer}{\hat{\Glayer}}
   \newcommand{\relevantslice}{\hat{\Gslice}}
   \newcommand{\auxind}{j'}
   \newcommand{\auxindI}[1]{\auxind_{#1}}
   \newcommand{\auxindIX}[2]{\auxind_{#1;#2}}
   \newcommand{\auxindIXX}[3]{\auxind_{#1;#2\vert #3}}
   \newcommand{\auxcolor}{c}
   \newcommand{\auxelement}[1]{a_{#1}}
Since $\wrerasableto{\themod}$ is the finest reflexive and transitive relation on $\Scolorwreath{\themod}$ containing $\goodrelation{\themod}$   it is enough to show $(\Mstring,\Mlevel)\in \goodset{\themod}{\thedim}$ for any $(\Mstringalt,\Mlevelalt)\in \goodset{\themod}{\thedim}$ and any $(\Mstring,\Mlevel)\in\Scolorwreath{\themod}$ with $(\Mstring,\Mlevel)\goodrelationX{\themod}(\Mstringalt,\Mlevelalt)$. Let  $(\MstringindX{\Glayer})_{\Glayer\in \SYnumbers{\themod}}$ be arbitrary with $\MstringindX{\Glayer}\in \SYnumbers{\thedim}^{\Ssetmonoidalproduct \Tsumof{\MstringX{\Glayer}}}$ for any $\Glayer\in \SYnumbers{\themod}$.
   \par
   By the definition of $\goodrelation{\themod}$, then $\Mlevel=\Mlevelalt$ and there exists  $\relevantlayer\in\SYnumbers{\themod}$
with $\MstringX{\relevantlayer}\auxrelationX\MstringaltX{\relevantlayer}$ and   $\MstringX{\Glayer}=\MstringaltX{\Glayer}$ for any $\Glayer\in\SYnumbers{\themod}$ with $\Glayer\neq \relevantlayer$. According to the definition of $\auxrelation$ this requires that $\Tsumof{\MstringX{\relevantlayer}}=\Tsumof{\MstringaltX{\relevantlayer}}-2$ and that there exist
   $\relevantslice\in\SYnumbers{\Tsumof{\MstringaltX{\relevantlayer}}}$ with $1<\relevantslice$ such that $\auxcolor\Seqpd\MstringaltXX{\relevantlayer}{\relevantslice-1}\neq \MstringaltXX{\relevantlayer}{\relevantslice}$ and such that for any $\Gslice\in\SYnumbers{\Tsumof{\MstringX{\relevantlayer}}}$, if  $\Gslice<\relevantslice-1$, then   $\MstringXX{\relevantlayer}{\Gslice}\Seqpd\MstringaltXX{\relevantlayer}{\Gslice}$, and, if  $\relevantslice-1\leq \Gslice$, then 
   $\MstringXX{\relevantlayer}{\Gslice}\Seqpd\MstringaltXX{\relevantlayer}{\Gslice+2}$.
   \par
   Hence, for any $\anyind\in\SYnumbers{\thedim}$, any $\Glayer\in\SYnumbers{\themod}$, and any $\Gslice\in\SYnumbers{\Tsumof{\MstringaltX{\Glayer}}}$ it makes sense to define $\auxindIXX{\anyind}{\Glayer}{\Gslice}$  as $\MstringindXX{\Glayer}{\Gslice}$ if $\Glayer\neq \relevantlayer$ or both $\Glayer=\relevantlayer$ and $\Gslice<\relevantslice-1$, as $\anyind$ if both $\Glayer=\relevantlayer$ and $\Gslice\in\{\relevantslice-1,\relevantslice\}$, and as $\MstringindXX{\Glayer}{\Gslice-2}$ if both $\Glayer=\relevantlayer$ and $\relevantslice<\Gslice$.
   \par
   Then the assumption  $(\Mstringalt,\Mlevelalt)\in \goodset{\themod}{\thedim}$ ensures that the image of the linear map $((\sphereprojX{\thedim})^{\otimes\themod}\otimes \Sidentity)\Scomposition\Scomps[\bigwrmorph{\themod}{\thedim}]$  contains the element
   \begin{IEEEeqnarray*}{rCl}
\auxelement{\anyind}&\Seqpd&
       \textstyle   \sphereprojX{\thedim}^{\otimes\themod}\left(\bigotimes_{\Glayer=1}^{\themod}\left(\prod_{\Gslice=1}^{\Tsumof{\MstringX{\Glayer}}}\gens{\auxindIXX{\anyind}{\Glayer}{\Gslice}}^{\MstringaltXX{\Glayer}{\Gslice}}\right)\right)\otimes \Mlevelalt\\
&=&\sphereprojX{\thedim}^{\otimes\themod}\left(\bigotimes_{\Glayer=1}^{\themod}
    \begin{dcases}
      \begin{rcases}   \left(\prod_{\Gslice=1}^{\relevantslice-2}\gens{\MstringindXX{\relevantlayer}{\Gslice}}^{\MstringXX{\relevantlayer}{\Gslice}}\right)\gens{\anyind}^{\auxcolor}\gens{\anyind}^{\auxcolor^\ast}\left(\prod_{\Gslice=\relevantslice-1}^{\Tsumof{\MstringX{\relevantlayer}}}\gens{\MstringindXX{\relevantlayer}{\Gslice}}^{\MstringXX{\relevantlayer}{\Gslice}}\right)    &\Scase \Glayer= \relevantlayer\\ \prod_{\Gslice=1}^{\Tsumof{\MstringX{\Glayer}}}\gens{\MstringindXX{\Glayer}{\Gslice}}^{\MstringXX{\Glayer}{\Gslice}}    &\Scase \Glayer\neq \relevantlayer
      \end{rcases}    \end{dcases}\right)\otimes \Mlevel
\end{IEEEeqnarray*}
for any $\anyind\in\SYnumbers{\thedim}$. 
Since $\sphereprojX{\thedim}(\sum_{\anyind=1}^{\thedim}\gens{\anyind}^{\auxcolor}\gens{\anyind}^{\auxcolor^\ast})=\sphereprojX{\thedim}(1)$ this proves that 
\begin{IEEEeqnarray*}{rCl}
\textstyle  \sum_{\anyind=1}^{\thedim}\auxelement{\anyind}&=& \textstyle  \left(\bigotimes_{\Glayer=1}^{\themod} \left(\prod_{\Gslice=1}^{\Tsumof{\MstringX{\Glayer}}}\sphereprojX{\thedim}(\gens{\MstringindXX{\Glayer}{\Gslice}}^{\MstringXX{\Glayer}{\Gslice}})\right)\right)\otimes \Mlevel
\end{IEEEeqnarray*}
is an element of the image of $((\sphereprojX{\thedim})^{\otimes\themod}\otimes \Sidentity)\Scomposition\Scomps[\bigwrmorph{\themod}{\thedim}]$, as claimed.
\end{proof}
In other words, it has been shown that the image of $((\sphereprojX{\thedim})^{\otimes\themod}\otimes \Sidentity)\Scomposition\Scomps[\bigwrmorph{\themod}{\thedim}]$ contains at least all images of $(\Scolormonoid)^{\Ssetmonoidalproduct\themod}\rtimes\Scyclicgroup{\themod}$\-/homogeneous elements of $(\frmonoidX{\thedim})^{\Ssetmonoidalproduct\themod}\rtimes\Scyclicgroup{\themod}$ whose degrees belong to the downward closure of the image of $\wrmorph{\themod}$ with respect to $\wrerasableto{\themod}$. As will be shown in the next section, these extra elements are exactly the ones that are needed in order to prove the main result.

\subsection{Solution of the combinatorial problem}
The main objective from now on is to prove that the following set is the downward closure of the image of  $\wrmorph{\themod}$ with respect to $\wrerasableto{\themod}$.
\begin{notation}
Let $\Mstrings{\themod}$ denote the subset of $\Scolorwreath{\themod}$ consisting of all elements $(\Mstring,\Mlevel)$  
  such that, if $\Gdegree$ is short for $\sum_{\Glayer=1}^{\themod}\colsumX{\MstringX{\Glayer}}$, then  $\Mlevel=\TlayerOX{\Gdegree}{\themod}$ and   $\colsumX{\MstringX{\Glayer}}=\TllX{\themod}{\Gdegree}{\Glayer}$ for any $\Glayer\in \SYnumbers{\themod}$.
\end{notation}
The claim  that $\Mstrings{\themod}$ is the downward closure of the image of  $\wrmorph{\themod}$ has three parts. It must be proved that
\begin{itemize}
\item $\Mstrings{\themod}$ contains the image of  $\wrmorph{\themod}$, 
\item  $\Mstrings{\themod}$ is downward closed, 
\item  any element of $\Mstrings{\themod}$ is less than or equal to an element of the image of $\wrmorph{\themod}$.
\end{itemize}
\par
The first part is already known to be true.
In the language of Lem\-ma~\ref{result:descendence_to_integers} the set $\Mstrings{\themod}$ is exactly the union $\bigcup_{\Gdegree\in\Sintegers}((\Scolormonoid)^{\Ssetmonoidalproduct\themod}\rtimes\Scyclicgroup{\themod})_{\descwrmorphX{\themod}{\Gdegree}}$ of those $\Sintegers^{\Ssetmonoidalproduct\themod}\rtimes\Scyclicgroup{\themod}$\-/homogeneous components of $(\Scolormonoid)^{\Ssetmonoidalproduct\themod}\rtimes\Scyclicgroup{\themod}$ whose degrees belong to the image of $\descwrmorph{\themod}$.
\begin{lemma}
  \label{result:nonzero_modulus-downward_closure-image_contained}
  The image of $\wrmorph{\themod}$ is contained in $\Mstrings{\themod}$. 
\end{lemma}
\begin{proof}
  For any $\anycol\in\Scolormonoid$, if $(\Mstring,\Mlevel)\Seqpd \wrmorphX{\themod}{\anycol}$, then $\MstringX{\Glayer}=\WllX{\anycol}{\Glayer}{\themod}$ for any $\Glayer\in \SYnumbers{\themod}$ and $\Mlevel=\TlayerOX{\colsumX{\anycol}}{\themod}$ by Co\-rol\-la\-ry~\ref{result:value_computation-dimension_one}. The definition that $\colsumX{\WllX{\anycol}{\Glayer}{\themod}}=\TllX{\themod}{\colsumX{\anycol}}{\Glayer}$ for any $\Glayer\in \SYnumbers{\themod}$ thus implies in particular that $\Gdegree\Seqpd \sum_{\Glayer=1}^{\themod}\colsumX{\MstringX{\Glayer}}=\sum_{\Glayer=1}^{\themod}\colsumX{\WllX{\anycol}{\Glayer}{\themod}}=\sum_{\Glayer=1}^{\themod}\TllX{\themod}{\colsumX{\anycol}}{\Glayer}=\colsumX{\anycol}$ by Lem\-ma~\ref{result:magic_numbers-sum}. Hence, actually $\Mlevel=\TlayerOX{\colsumX{\anycol}}{\themod}=\TlayerOX{\Gdegree}{\themod}$  and $\colsumX{\MstringX{\Glayer}}=\colsumX{\WllX{\anycol}{\Glayer}{\themod}}=\TllX{\themod}{\colsumX{\anycol}}{\Glayer}=\TllX{\themod}{\Gdegree}{\Glayer}$ for any $\Glayer\in \SYnumbers{\themod}$, which is to say $\wrmorphX{\themod}{\anycol}=(\Mstring,\Mlevel)\in\Mstrings{\themod}$.
  \end{proof}
And, the second part of the claim can be proved immediately.
\begin{lemma}
  \label{result:nonzero_modulus-downward_closure-downward_closed}
  The set $\Mstrings{\themod}$ is downward closed with respect to $\wrerasableto{\themod}$. 
\end{lemma}
\begin{proof}
  For any $(\Mstringalt,\Mlevelalt)\in \Mstrings{\themod}$ and any $(\Mstring,\Mlevel)\in \Scolorwreath{\themod}$ with $(\Mstring,\Mlevel)\wrerasabletoX{\themod}(\Mstringalt,\Mlevelalt)$ the definition of  $\wrerasabletoX{\themod}$ demands  $\Mlevel=\Mlevelalt$ and $\Mstring\PerasabletoX{\themod}\Mstringalt$, i.e., $\MstringX{\Glayer}\erasabletoX\MstringaltX{\Glayer}$ for any $\Glayer\in \SYnumbers{\themod}$. According to Lem\-ma~\ref{result:reducing_relation-equivalent_description}
  this requires $\colsumX{\MstringX{\Glayer}}=\colsumX{\MstringaltX{\Glayer}}$ for any $\Glayer\in \SYnumbers{\themod}$. Thus, if $\Gdegree\Seqpd \sum_{\Glayer=1}^{\themod}\colsumX{\MstringX{\Glayer}}$ and $\Gdegreealt\Seqpd \sum_{\Glayer=1}^{\themod}\colsumX{\MstringaltX{\Glayer}}$, then $\Gdegree=\Gdegreealt$ in particular. Consequently, $\TlayerOX{\Gdegree}{\themod}=\TlayerOX{\Gdegreealt}{\themod}=\Mlevelalt=\Mlevel$ and $\colsumX{\MstringX{\Glayer}}=\colsumX{\MstringaltX{\Glayer}}=\TllX{\themod}{\Gdegreealt}{\Glayer}=\TllX{\themod}{\Gdegree}{\Glayer}$  for any $\Glayer\in \SYnumbers{\themod}$ by $(\Mstringalt,\Mlevelalt)\in\Mstrings{\themod}$. Hence, $(\Mstring,\Mlevel)\in\Mstrings{\themod}$, as claimed. 
\end{proof}
The third part is where  effort has to be expended. For any  $(\Mstring,\Mlevel)\in\Mstrings{\themod}$ some $\anycol\in\Scolormonoid$ with $(\Mstring,\Mlevel)\wrerasabletoX{\themod}\wrmorphX{\themod}{\anycol}$ needs to be constructed. 
\subsubsection{Later induction base case}
The construction will be inductive, using the $\wrerasableto{\themod}$\-/minimal elements of $(\Scolormonoid)^{\Ssetmonoidalproduct\themod}\rtimes\Scyclicgroup{\themod}$ as the base.  
\par
The neutral element of $(\Scolormonoid)^{\Ssetmonoidalproduct\themod}\rtimes\Scyclicgroup{\themod}$ is trivially minimal. 
\begin{lemma}
  \label{result:nonzero_modulus-downward_closure-computation-first_helper}
  For any $(\Mstring,\Mlevel)\in\Mstrings{\themod}$, if $\sum_{\Glayer=1}^{\themod}\Tsumof{\MstringX{\Glayer}}=0$, then there exists $\anycol\in\Scolormonoid$ with  $(\Mstring,\Mlevel)\wrerasabletoX{\themod}\wrmorphX{\themod}{\anycol}$.
\end{lemma}
\begin{proof}
The assumption  $\sum_{\Glayer=1}^{\themod}\Tsumof{\MstringX{\Glayer}}=0$ of course requires  $\Tsumof{\MstringX{\Glayer}}=0$ and thus $\MstringX{\Glayer}=\Sempty$ for any $\Glayer\in\SYnumbers{\themod}$. In particular,   $\Gdegree\Seqpd \sum_{\Glayer=1}^{\themod}\colsumX{\MstringX{\Glayer}}=\themod\colsumX{\Sempty}=0$ by $\colsumX{\Sempty}=0$. Since  $(\Mstring,\Mlevel)\in\Mstrings{\themod}$ and thus $\Mlevel=\TlayerOX{\Gdegree}{\themod}=\TlayerOX{0}{\themod}=\themod$ this proves that $(\Mstring,\Mlevel)$ is the neu\-tral e\-le\-ment of $\Scolorwreath{\themod}$. Thus, $(\Mstring,\Mlevel)=\wrmorphX{\themod}{\Sempty}$ since $\wrmorph{\themod}$ is a mor\-phism of mo\-noids. Since $\wrerasableto{\themod}$ is re\-fle\-xive, choo\-sing $\anycol\Seqpd \Sempty$ then achieves $(\Mstring,\Mlevel)\wrerasabletoX{\themod}\wrmorphX{\themod}{\anycol}$.
\end{proof}

The other minimal elements also fall within the image of $\wrmorph{\themod}$.
\begin{lemma}
  \label{result:nonzero_modulus-downward_closure-computation-second_helper}
  For any $(\Mstring,\Mlevel)\in\Mstrings{\themod}$, if $0<\sum_{\Glayer=1}^{\themod}\Tsumof{\MstringX{\Glayer}}$ and if there are  no $(\Gslice,\Glayer)$ with $\Glayer\in\SYnumbers{\themod}$ and $\Gslice\in \SYnumbers{\Tsumof{\MstringX{\Glayer}}}$ and $1<\Gslice$ and $\MstringXX{\Glayer}{\Gslice-1}\neq\MstringXX{\Glayer}{\Gslice}$, then there exists $\anycol\in\Scolormonoid$ with  $(\Mstring,\Mlevel)\wrerasabletoX{\themod}\wrmorphX{\themod}{\anycol}$.
\end{lemma}
\begin{proof}
  \newcommand{\startingcolor}{c}
  \newcommand{\startinglayer}{\hat{\mu}}  
  \emph{Step~1:  $\Gdegree$ is non-zero.} As explained hereafter, the assumptions require $\Gdegree\Seqpd \sum_{\Glayer=1}^{\themod}\colsumX{\MstringX{\Glayer}}\neq 0$.
Stated positively, one of the premises implies that $\MstringXX{\Glayer}{\Gslice-1}=\MstringXX{\Glayer}{\Gslice}$ for any $\Gslice\in\SYnumbers{\Tsumof{\MstringX{\Glayer}}}$ with $1<\Gslice$ and any $\Glayer\in \SYnumbers{\themod}$. Equivalently, $\MstringX{\Glayer}=(\MstringXX{\Glayer}{1})^{\Tsumof{\MstringX{\Glayer}}}$ for any $\Glayer\in \SYnumbers{\themod}$ with $\MstringX{\Glayer}\neq \Sempty$. Thus, by $(\Mstring,\Mlevel)\in\Mstrings{\themod}$, in particular, $\TllX{\themod}{\Gdegree}{\Glayer}=\colsumX{\MstringX{\Glayer}}=\colsumX{\MstringXX{\Glayer}{1}}\Tsumof{\MstringX{\Glayer}}$, and hence  $|\TllX{\themod}{\Gdegree}{\Glayer}|=\Tsumof{\MstringX{\Glayer}}$, and hence $\MstringX{\Glayer}=(\MstringXX{\Glayer}{1})^{|\TllX{\themod}{\Gdegree}{\Glayer}|}$ for any $\Glayer\in \SYnumbers{\themod}$  with $\MstringX{\Glayer}\neq 0$.
\par
If  $\Gdegree$ were $0$, then  $\TllX{\themod}{\Gdegree}{\Glayer}$ would equal $0$ for any $\Glayer\in \SYnumbers{\themod}$ by Lem\-ma~\ref{result:magic_numbers-non_degeneracy}. Since $|\TllX{\themod}{\Gdegree}{\Glayer}|=\Tsumof{\MstringX{\Glayer}}$   a contradiction would arise, were there any $\Glayer\in \SYnumbers{\themod}$ with $\MstringX{\Glayer}\neq \Sempty$. Thus,  $\Tsumof{\MstringX{\Glayer}}=0$ would have to hold for all $\Glayer\in\SYnumbers{\themod}$. But that would contradict $0<\sum_{\Glayer=1}^{\themod}\Tsumof{\MstringX{\Glayer}}$. Thus, $\Gdegree\neq 0$ has to be true instead.
\par
\emph{Step~2: Recognizing the shape of $\Mstring$.} Since $\Gdegree\neq 0$ it makes sense to define $\startingcolor\in\Scolors$ as $\Swhite$ if $0<\Gdegree$ and as $\Sblack$ if $\Gdegree<0$. With this definition,  $\MstringX{\Glayer}=\startingcolor^{|\TllX{\themod}{\Gdegree}{\Glayer}|}$ for any $\Glayer\in \SYnumbers{\themod}$, by the following case dinstinction, where  $\startinglayer$ is $1$ if $0<\Gdegree$ and $\themod$ if $\Gdegree<0$.
\par
\emph{Case~2.1.} If $\MstringX{\Glayer}=\Sempty$, then  $\MstringX{\Glayer}=\startingcolor^{|\TllX{\themod}{\Gdegree}{\Glayer}|}$ is trivially true because then $0=\colsumX{\Sempty}=\colsumX{\MstringX{\Glayer}}=\TllX{\themod}{\Gdegree}{\Glayer}$  by $(\Mstring,\Mlevel)\in\Mstrings{\themod}$ and because $\startingcolor^{0}=\Sempty$.
\par
\emph{Case~2.2.} If $\Glayer=\startinglayer$,  then
 Lem\-ma~\ref{result:magic_numbers-non_degeneracy-first_version} guarantees  $0<\Gdegree\TllX{\themod}{\Gdegree}{\startinglayer}$.  Since $\colsumX{\MstringX{\startinglayer}}=\TllX{\themod}{\Gdegree}{\startinglayer}$ by $(\Mstring,\Mlevel)\in\Mstrings{\themod}$ this shows   $0<\Gdegree\colsumX{\MstringX{\startinglayer}}$. Thus, in particular,  $\MstringX{\startinglayer}\neq \Sempty$ by  $\colsumX{\Sempty}=0$. Hence, $\TllX{\themod}{\Gdegree}{\startinglayer}=\colsumX{\MstringXX{\startinglayer}{1}}\Tsumof{\MstringX{\startinglayer}}$, as seen in Step~1. It has thus been proved that    $0<\Gdegree\colsumX{\MstringXX{\startinglayer}{1}}\Tsumof{\MstringX{\startinglayer}}$. Since $0< \Tsumof{\MstringX{\startinglayer}}$  this means  $0<\Gdegree\colsumX{\MstringXX{\startinglayer}{1}}$ and thus $\MstringXX{\startinglayer}{1}=\startingcolor$. In conclusion,  $\MstringX{\startinglayer}=(\MstringXX{\startinglayer}{1})^{|\TllX{\themod}{\Gdegree}{\startinglayer}|}=\startingcolor^{|\TllX{\themod}{\Gdegree}{\startinglayer}|}$.
\par
\emph{Case~2.3.} If both $\MstringX{\Glayer}\neq \Sempty$ and $\Glayer\neq \startinglayer$, then the first of these two assumptions implies $\TllX{\themod}{\Gdegree}{\Glayer}=\colsumX{\MstringX{\Glayer}}=\colsumX{\MstringXX{\Glayer}{1}}\Tsumof{\MstringX{\Glayer}}$ and thus  $0\neq\TllX{\themod}{\Gdegree}{\Glayer}$. Hence, the second assumption requires
$0<\TllX{\themod}{\Gdegree}{\Glayer}\TllX{\themod}{\Gdegree}{\startinglayer}$ by Lem\-ma~\ref{result:magic_numbers-sign_consistency}. Since  not only $\TllX{\themod}{\Gdegree}{\Glayer}=\colsumX{\MstringXX{\Glayer}{1}}\Tsumof{\MstringX{\Glayer}}$ but also $\TllX{\themod}{\Gdegree}{\startinglayer}=\colsumX{\MstringXX{\startinglayer}{1}}\Tsumof{\MstringX{\startinglayer}}=\colsumX{\startingcolor}\Tsumof{\MstringX{\startinglayer}}$ it follows that $0<\colsumX{\MstringXX{\Glayer}{1}}\colsumX{\startingcolor}$. Hence, $\MstringXX{\Glayer}{1}=\startingcolor$, and thus $\MstringX{\Glayer}=(\MstringXX{\Glayer}{1})^{|\TllX{\themod}{\Gdegree}{\Glayer}|}=\startingcolor^{|\TllX{\themod}{\Gdegree}{\Glayer}|}$, as asserted.
\par
\emph{Step~3: Producing $\anycol$.} Choosing $\anycol\Seqpd \startingcolor^{|\Gdegree|}$ achieves $\colsumX{\anycol}=\colsumX{\startingcolor}|\Gdegree|=\Gdegree$ and  $\WllX{\anycol}{\Glayer}{\themod}=\startingcolor^{|\TllX{\themod}{\Gdegree}{\Glayer}|}=\MstringX{\Glayer}$ for any $\Glayer\in \SYnumbers{\themod}$, which is to say  $\wrmorphX{\themod}{\anycol}=(\Mstring,\Mlevel)$ by Co\-rol\-la\-ry~\ref{result:value_computation-dimension_one}. As $\wrerasableto{\themod}$ is reflexive, this proves $(\Mstring,\Mlevel)\wrerasabletoX{\themod}\wrmorphX{\themod}{\anycol}$.
\end{proof}

\subsubsection{The technical lemma for the later induction step}
The induction will prove in particular that for any  $(\Mstring,\Mlevel)\in \Mstrings{\themod}$ an $\anycol\in\Scolormonoid$ with $(\Mstring,\Mlevel)\wrerasabletoX{\themod}\wrmorphX{\themod}{\anycol}$ can be obtained by successively inserting $\Sblack^{\themod}\Swhite^{\themod}$ or $\Swhite^{\themod}\Sblack^{\themod}$ into $\Swhite^{\Glength}$ or $\Sblack^{\Glength}$ for suitable $\Glength\in\Sintegersnn$.
The following lemma explains the effects such an insertion has on an element of $\Scolormonoid$.
{
  \newcommand{\critpos}{\hat{\Gpos}}
  \newcommand{\critlayer}{\hat{\Glayer}}
  \newcommand{\critcol}{\hat{c}}
  \newcommand{\newcol}{c}
  \newcommand{\critsliceX}[1]{\theta_{#1}}  
  \begin{lemma}
    \label{result:nonzero_modulus-downward_closure-computation-third_helper}
    Let $\Glengthalt\in \Sintegersnn$ and $\anycolalt\in\Scolors^{\Ssetmonoidalproduct \Glengthalt}$ as well as  $\critpos\in \{0,\ldots,\Glengthalt\}$ and $\newcol\in\Scolors$ be arbitrary. Moreover, let $\critlayer$ be $\WlayerOX{\anycolalt}{\critpos}{\themod}$ if $0<\critpos$ and $\TlayerOX{\Skronecker{\newcol}{\Swhite}}{\themod}$ otherwise, and let $\critcol$ be $ \anycolaltX{\critpos}$ if $0<\critpos$ and $\newcol^\ast$ otherwise. Furthermore, for any $\Glayer\in \SYnumbers{\themod}$ let  $\critsliceX{\Glayer}$ be the number of all $\Gposalt\in\SYnumbers{\Glengthalt}$ with $\Gposalt\leq \critpos$ and $\WlayerOX{\anycolalt}{\Gposalt}{\themod}=\Glayer$. Finally, let $\Glength\Seqpd \Glengthalt+2\themod$ and for any $\Gpos\in\SYnumbers{\Glength}$ let $\anycolX{\Gpos}$ be $\anycolaltX{\Gpos}$ if $\Gpos\leq \critpos$, be $\newcol$ if $\critpos<\Gpos\leq \critpos+\themod$, be $\newcol^\ast$ if $\critpos+\themod<\Gpos<\critpos+2\themod$, and be $\anycolaltX{\Gpos-2\themod}$ if $\critpos+2\themod<\Gpos$. In other words,  $\anycol\in\Scolors^{\Ssetmonoidalproduct\Glength}$ is 
    \begin{IEEEeqnarray*}{rCl}
       \anycol&=&\textstyle\left(\prod_{\Gpos=1}^{\critpos} \anycolaltX{\Gpos}\right)\newcol^{\themod}(\newcol^\ast)^{\themod}\left(\prod_{\Gpos=\critpos+1}^{\Glengthalt} \anycolaltX{\Gpos}\right),
     \end{IEEEeqnarray*}
     meaning $\anycolalt$ with $\newcol^{\themod}(\newcol^\ast)^{\themod}$ inserted at position $\critpos+1$.
       Then, the following are true.
       \begin{enumerate}
         \item    \label{result:nonzero_modulus-downward_closure-computation-third_helper-1} If $0<\critpos$, then $\critsliceX{\critlayer}=\WsliceOX{\anycolalt}{\critpos}{\themod}$.
       \item    \label{result:nonzero_modulus-downward_closure-computation-third_helper-2} For any $\Gpos\in \SYnumbers{\Glength}$ and any $\Glayer\in \SYnumbers{\themod}$
         \begin{IEEEeqnarray*}{rCl}
           \IEEEeqnarraymulticol{3}{l}{
             \WlayerOX{\anycol}{\Gpos}{\themod}
           }\\
           \hspace{1em}&=&
           \begin{dcases}
             \begin{rcases}
\WlayerOX{\anycolalt}{\Gpos}{\themod}               &\Scase \Gpos\leq\critpos\\
\TlayerOX{\critlayer+\colsumX{\newcol}(\Gpos-\critpos-1+\Skronecker{\critcol}{\newcol})}{\themod}               &\Scase \critpos<\Gpos\leq \critpos+\themod\\
\TlayerOX{\critlayer-\colsumX{\newcol}(\Gpos-\critpos-\Skronecker{\critcol}{\newcol})}{\themod}               &\Scase \critpos+\themod<\Gpos\leq \critpos+2\themod\\
 \WlayerOX{\anycolalt}{\Gpos-2\themod}{\themod}              &\Scase \critpos+2\themod<\Gpos
             \end{rcases}
           \end{dcases}.
         \end{IEEEeqnarray*}
  \item    \label{result:nonzero_modulus-downward_closure-computation-third_helper-3} For any $\Gpos\in \SYnumbers{\Glength}$ and any $\Glayer\in \SYnumbers{\themod}$ the identity $\WlayerOX{\anycol}{\Gpos}{\themod}=\Glayer$ holds if and only if one of the following is true
    \begin{itemize}
    \item $\Gpos\leq \critpos$ and $\WlayerOX{\anycolalt}{\Gpos}{\themod}=\Glayer$.
    \item $\critpos<\Gpos\leq \critpos+\themod$ and $\Gpos=\critpos+\TlayerOX{\colsumX{\newcol}(\Glayer-\critlayer)+1-\Skronecker{\critcol}{\newcol}}{\themod}$.
    \item $\critpos+\themod<\Gpos\leq \critpos+2\themod$ and $\Gpos=\critpos+\themod+\TlayerOX{-\colsumX{\newcol}(\Glayer-\critlayer)+\Skronecker{\critcol}{\newcol}}{\themod}$.
    \item $\critpos+2\themod<\Gpos$ and $\WlayerOX{\anycolalt}{\Gpos-2\themod}{\themod}=\Glayer$.
    \end{itemize}
  \item    \label{result:nonzero_modulus-downward_closure-computation-third_helper-4} $\WlengthX{\anycol}{\Glayer}{\themod}=\WlengthX{\anycolalt}{\Glayer}{\themod}+2$ for any $\Glayer\in \SYnumbers{\themod}$.
  \item    \label{result:nonzero_modulus-downward_closure-computation-third_helper-5} For any $\Glayer\in \SYnumbers{\themod}$ and any $\Gslice\in \SYnumbers{\WlengthX{\anycol}{\Glayer}{\themod}}$
    \begin{IEEEeqnarray*}{rCl}
      \IEEEeqnarraymulticol{3}{l}{
        \WinvOX{\anycol}{\Gslice}{\Glayer}{\themod}
      }\\
      \hspace{1em}&=&
      \begin{dcases}
        \begin{rcases}
          \WinvOX{\anycolalt}{\Gslice}{\Glayer}{\themod}&\Scase \Gslice\leq \critsliceX{\Glayer} \\
          \critpos+\TlayerOX{\colsumX{\newcol}(\Glayer-\critlayer)+1-\Skronecker{\critcol}{\newcol}}{\themod} &\Scase \Gslice\leq \critsliceX{\Glayer}+1\\
          \critpos+\themod+\TlayerOX{-\colsumX{\newcol}(\Glayer-\critlayer)+\Skronecker{\critcol}{\newcol}}{\themod} &\Scase \Gslice\leq \critsliceX{\Glayer}+2\\
          2\themod+\WinvOX{\anycolalt}{\Gslice-2}{\Glayer}{\themod}&\Scase \critsliceX{\Glayer}+2< \Gslice
        \end{rcases}
      \end{dcases}.
    \end{IEEEeqnarray*}
  \item    \label{result:nonzero_modulus-downward_closure-computation-third_helper-6} For any $\Glayer\in \SYnumbers{\themod}$ and any $\Gslice\in \SYnumbers{\WlengthX{\anycol}{\Glayer}{\themod}}$
    \begin{IEEEeqnarray*}{rCl}
        \anycolX{\WinvOX{\anycol}{\Gslice}{\Glayer}{\themod}}
      &=&
      \begin{dcases}
        \begin{rcases}
\anycolaltX{\WinvOX{\anycolalt}{\Gslice}{\Glayer}{\themod}}&\Scase \Gslice\leq \critsliceX{\Glayer} \\
          \newcol &\Scase \Gslice= \critsliceX{\Glayer}+1\\
          \newcol^\ast &\Scase \Gslice= \critsliceX{\Glayer}+2\\
\anycolaltX{\WinvOX{\anycolalt}{\Gslice-2}{\Glayer}{\themod}}&\Scase \critsliceX{\Glayer}+2< \Gslice
        \end{rcases}
      \end{dcases}.
    \end{IEEEeqnarray*}
    In other words,   $\WllX{\anycol}{\Glayer}{\themod}$ is $\WllX{\anycolalt}{\Glayer}{\themod}$ with $\newcol\newcol^\ast$ inserted at $\critsliceX{\Glayer}+1$ for any $\Glayer\in \SYnumbers{\themod}$.
    \item    \label{result:nonzero_modulus-downward_closure-computation-third_helper-7} $\colsumX{\WllX{\anycol}{\Glayer}{\themod}}=\colsumX{\WllX{\anycolalt}{\Glayer}{\themod}}$ for any $\Glayer\in \SYnumbers{\themod}$.
  \end{enumerate}  
\end{lemma}
\begin{proof}
  \newcommand{\auxpos}{j}
  \newcommand{\firstgoodpos}[1]{k_{#1,1}}
  \newcommand{\secondgoodpos}[1]{k_{#1,2}}
  \begin{enumerate}[wide]
  \item Clear by the definition of $\WsliceOX{\anycolalt}{\critpos}{\themod}$ since $\WlayerOX{\anycolalt}{\critpos}{\themod}=\critlayer$.
  \item In each case, the claim follows by application of Lem\-ma~\ref{result:color_distance_under_monoidal_product}. This is immediately apparent if $\Gpos\leq \critpos$.
    \par
    If $\critpos<\Gpos\leq \critpos+\themod$, then $\TlayerOX{\sum_{\auxpos=1}^{\critpos}\colsumX{\anycolaltX{\auxpos}}}{\themod}=\TlayerOX{\critlayer-\Skronecker{\critcol}{\Sblack}}{\themod}$ since
    \begin{IEEEeqnarray*}{rCl}
    \textstyle \TlayerOX{\sum_{\auxpos=1}^{\critpos}\colsumX{\anycolaltX{\auxpos}}}{\themod}&=& \textstyle\TlayerOX{\WlayerOX{\anycolalt}{\critpos}{\themod}-\Skronecker{\critcol}{\Sblack}}{\themod}=\TlayerOX{\critlayer-\Skronecker{\critcol}{\Sblack}}{\themod}
  \end{IEEEeqnarray*}
if $0<\critpos$ and $\TlayerOX{\sum_{\auxpos=1}^{\critpos}\colsumX{\anycolaltX{\auxpos}}}{\themod}=\TlayerOX{0}{\themod}=\TlayerOX{\Skronecker{\newcol}{\Swhite}-\Skronecker{\newcol^\ast}{\Sblack}}{\themod}=\TlayerOX{\critlayer-\Skronecker{\critcol}{\Sblack}}{\themod}$ otherwise. Moreover, 
    \begin{IEEEeqnarray*}{rCl}
    \WlayerOX{\newcol^\themod}{\Gpos-\critpos}{\themod}&=&\TlayerOX{\colsumX{\newcol}(\Gpos-\critpos)+\Skronecker{\newcol}{\Sblack}}{\themod}  
  \end{IEEEeqnarray*}
  as well as $-\Skronecker{\critcol}{\Sblack}+\Skronecker{\newcol}{\Sblack}=\colsumX{\newcol}(-1+\Skronecker{\critcol}{\newcol})$
    and hence
    \begin{IEEEeqnarray*}{rCl}
      \WlayerOX{\anycol}{\Gpos}{\themod}&=&\textstyle\TlayerOX{\sum_{\Gpos=1}^{\critpos}\colsumX{\anycolaltX{\auxpos}}+\WlayerOX{\newcol^\themod}{\Gpos-\critpos}{\themod}}{\themod}\\
      &=&\TlayerOX{\critlayer-\Skronecker{\critcol}{\Sblack}+\colsumX{\newcol}(\Gpos-\critpos)+\Skronecker{\newcol}{\Sblack}}{\themod}\\
      &=&\TlayerOX{\critlayer+\colsumX{\newcol}(\Gpos-\critpos-1+\Skronecker{\critcol}{\newcol})}{\themod}.
    \end{IEEEeqnarray*}
    \par
    Similarly, if $\critpos+\themod<\Gpos\leq \critpos+2\themod$, then
    \begin{IEEEeqnarray*}{rCl}
      \WlayerOX{(\newcol^\ast)^\themod}{\Gpos-\critpos-\themod}{\themod}&=&\TlayerOX{\colsumX{\newcol^\ast}(\Gpos-\critpos-\themod)+\Skronecker{\newcol^\ast}{\Sblack}}{\themod}  \\
      &=&\TlayerOX{-\colsumX{\newcol}(\Gpos-\critpos)+\Skronecker{\newcol}{\Swhite}}{\themod}
    \end{IEEEeqnarray*}
    and thus, since $\TlayerOX{\colsumX{\newcol^\themod}}{\themod}=\themod$ and $-\Skronecker{\critcol}{\Sblack}+\Skronecker{\newcol}{\Swhite}=\colsumX{\newcol}\Skronecker{\critcol}{\newcol}$,
    \begin{IEEEeqnarray*}{rCl}
      \WlayerOX{\anycol}{\Gpos}{\themod}&=&\textstyle\TlayerOX{\sum_{\auxpos=1}^{\critpos}\colsumX{\anycolaltX{\auxpos}}+\colsumX{\newcol^\themod}+\WlayerOX{(\newcol^\ast)^\themod}{\Gpos-\critpos-\themod}{\themod}}{\themod}\\
      &=&\TlayerOX{\critlayer-\Skronecker{\critcol}{\Sblack}-\colsumX{\newcol}(\Gpos-\critpos)+\Skronecker{\newcol}{\Swhite}}{\themod}\\
      &=&\TlayerOX{\critlayer-\colsumX{\newcol}(\Gpos-\critpos-\Skronecker{\critcol}{\newcol})}{\themod}.
    \end{IEEEeqnarray*}
    \par
    Finally, in the case where $\critpos+2\themod<\Gpos$ the claim is also immediately clear since $\colsumX{\newcol^\themod(\newcol^\ast)^{\themod}}=0$.
  \item The claim follows from \ref{result:nonzero_modulus-downward_closure-computation-third_helper-2} by distinguishing cases. If $\Gpos\leq \critpos$ or $\critpos+2\themod<\Gpos$  no further justification is required.
    \par 
     If $\critpos<\Gpos\leq \critpos+\themod$, then
    \begin{IEEEeqnarray*}{rClCrCl}
      \WlayerOX{\anycol}{\Gpos}{\themod}=\Glayer &\iff&\TlayerOX{\critlayer+\colsumX{\newcol}(\Gpos-\critpos-1+\Skronecker{\critcol}{\newcol})}{\themod}=\Glayer\\
      &\iff&\TlayerOX{\colsumX{\newcol}(\Gpos-\critpos-1+\Skronecker{\critcol}{\newcol})}{\themod}=\TlayerOX{\Glayer-\critlayer}{\themod}\\
      &\iff &\TlayerOX{\Gpos-\critpos-1+\Skronecker{\critcol}{\newcol}}{\themod}=\TlayerOX{\colsumX{\newcol}(\Glayer-\critlayer)}{\themod}\\
      &\iff &\TlayerOX{\Gpos-\critpos}{\themod}=\TlayerOX{\colsumX{\newcol}(\Glayer-\critlayer)+1-\Skronecker{\critcol}{\newcol}}{\themod},      
    \end{IEEEeqnarray*}
    from which the claim follows since $\TlayerOX{\Gpos-\critpos}{\themod}=\Gpos-\critpos$ by $1\leq \Gpos-\critpos\leq \themod$.
\par 
Similarly, if $\critpos+\themod<\Gpos\leq \critpos+2\themod$, then
    \begin{IEEEeqnarray*}{rClCrCl}
      \WlayerOX{\anycol}{\Gpos}{\themod}=\Glayer &\iff&\TlayerOX{\critlayer-\colsumX{\newcol}(\Gpos-\critpos-\Skronecker{\critcol}{\newcol})}{\themod}=\Glayer\\
      &\iff &      \TlayerOX{-\colsumX{\newcol}(\Gpos-\critpos-\Skronecker{\critcol}{\newcol})}{\themod}=\TlayerOX{\Glayer-\critlayer}{\themod}\\
      &\iff &      \TlayerOX{\Gpos-\critpos-\themod}{\themod}=\TlayerOX{-\colsumX{\newcol}(\Glayer-\critlayer)+\Skronecker{\critcol}{\newcol}}{\themod},
    \end{IEEEeqnarray*}
which proves  the assertion  by $\TlayerOX{\Gpos-\critpos-\themod}{\themod}=\Gpos-\critpos-\themod$.
\item
  Since $0< \TlayerOX{\colsumX{\newcol}(\Glayer-\critlayer)+1-\Skronecker{\critcol}{\newcol}}{\themod}\leq \themod$ the solution $\critpos+\TlayerOX{\colsumX{\newcol}(\Glayer-\critlayer)+1-\Skronecker{\critcol}{\newcol}}{\themod}$ really does constitute an element $\Gpos$ of $\SYnumbers{\Glength}$ with $\critpos<\Gpos\leq \critpos+2\themod$. Likewise, the fact that $0<\TlayerOX{-\colsumX{\newcol}(\Glayer-\critlayer)+\Skronecker{\critcol}{\newcol}}{\themod}\leq \themod$ implies that there is one and only one $\Gpos\in\SYnumbers{\Glength}$ with $\critpos+\themod< \Gpos\leq \critpos+2\themod$ equal to  $\critpos+\themod+\TlayerOX{-\colsumX{\newcol}(\Glayer-\critlayer)+\Skronecker{\critcol}{\newcol}}{\themod}$.
  \par
  Hence, 
 \ref{result:nonzero_modulus-downward_closure-computation-third_helper-3} shows, that the set of all  $\Gpos\in \SYnumbers{\Glength}$ with $\WlayerOX{\anycol}{\Gpos}{\themod}=\Glayer$ comprises in addition to those two elements all $\Gpos\in \SYnumbers{\Glengthalt}$ with $\Gpos\leq \critpos$ and $\WlayerOX{\anycolalt}{\Gpos}{\themod}=\Glayer$ as well as all $\Gpos\in \SYnumbers{\Glengthalt+2\themod}$ with $ \critpos+2\themod<\Gpos$ and $\WlayerOX{\anycolalt}{\Gpos-2\themod}{\themod}=\Glayer$. Since the latter are equinumerous to the $\Gpos\in\SYnumbers{\Glengthalt}$ with $\critpos<\Gpos$ and $\WlayerOX{\anycolalt}{\Gpos}{\themod}=\Glayer$ this proves $\WlengthX{\anycol}{\Glayer}{\themod}=\WlengthX{\anycolalt}{\Glayer}{\themod}+2$.
\item The four cases will be treated individually.
  \par
\emph{Case~\ref*{result:nonzero_modulus-downward_closure-computation-third_helper-5}.1.}  If $\Gslice\leq \critsliceX{\Glayer}$, then $\WinvOX{\anycolalt}{\Gslice}{\Glayer}{\themod}\leq \critpos$. Indeed, since $\WinvOX{\anycolalt}{\Sargph}{\Glayer}{\themod}$ is strictly increasing this is clear once $\WinvOX{\anycolalt}{\critsliceX{\Glayer}}{\Glayer}{\themod}\leq \critpos$ has been proved. By $\WlayerOX{\anycolalt}{\WinvOX{\anycolalt}{\critsliceX{\Glayer}}{\Glayer}{\themod}}{\themod}=\Glayer$, if $\critpos<\WinvOX{\anycolalt}{\critsliceX{\Glayer}}{\Glayer}{\themod}$ were true, then, with $\WinvOX{\anycolalt}{\critsliceX{\Glayer}}{\Glayer}{\themod}$, there would be at least one more  $\Gpos\in\SYnumbers{\Glengthalt}$ with $\WlayerOX{\anycolalt}{\Gpos}{\themod}=\Glayer$ such that $\Gpos\leq \WinvOX{\anycolalt}{\critsliceX{\Glayer}}{\Glayer}{\themod}$ than such that $\Gpos\leq \critpos$. But the numbers of these respective  $\Gpos$ must be equal by the definition of $\critsliceX{\Glayer}$ and by $\WsliceOX{\anycolalt}{\WinvOX{\anycolalt}{\critsliceX{\Glayer}}{\Glayer}{\themod}}{\themod}=\critsliceX{\Glayer}$.
\par
Combined with the fact that   $\WlayerOX{\anycol}{\Gpos}{\themod}=\WlayerOX{\anycolalt}{\Gpos}{\themod}$ for any $\Gpos\in \SYnumbers{\Glength}$ with $\Gpos\leq \critpos$,  by \ref{result:nonzero_modulus-downward_closure-computation-third_helper-2} the conclusion that $\WinvOX{\anycolalt}{\Gslice}{\Glayer}{\themod}\leq \critpos$  has two consequences. First, $\WlayerOX{\anycol}{\WinvOX{\anycolalt}{\Gslice}{\Glayer}{\themod}}{\themod}=\WlayerOX{\anycolalt}{\WinvOX{\anycolalt}{\Gslice}{\Glayer}{\themod}}{\themod}=\Glayer$. And, thus, the number $\WsliceOX{\anycol}{\WinvOX{\anycolalt}{\Gslice}{\Glayer}{\themod}}{\themod}$ of all $\Gpos\in \SYnumbers{\Glength}$ with $\Gpos\leq \WinvOX{\anycolalt}{\Gslice}{\Glayer}{\themod}$ and $\WlayerOX{\anycol}{\Gpos}{\themod}=\Glayer$ is equal to the number $\WsliceOX{\anycolalt}{\WinvOX{\anycolalt}{\Gslice}{\Glayer}{\themod}}{\themod}=\Gslice$ of all $\Gpos\in \SYnumbers{\Glengthalt}$ with $\Gpos\leq \WinvOX{\anycolalt}{\Gslice}{\Glayer}{\themod}$ and $\WlayerOX{\anycolalt}{\Gpos}{\themod}=\Glayer$. Hence, $\WinvOX{\anycol}{\Gslice}{\Glayer}{\themod}=\WinvOX{\anycolalt}{\Gslice}{\Glayer}{\themod}$, as claimed.
\par
\emph{Case~\ref*{result:nonzero_modulus-downward_closure-computation-third_helper-5}.2.} Next is the case $\Gslice=\critsliceX{\Glayer}+1$. It is already known from \ref{result:nonzero_modulus-downward_closure-computation-third_helper-3} that $\WlayerOX{\anycol}{\critpos+\TlayerOX{\colsumX{\newcol}(\Glayer-\critlayer)+1-\Skronecker{\critcol}{\newcol}}{\themod}}{\themod}=\Glayer$.
Moreover, the number $\WsliceOX{\anycol}{\critpos+\TlayerOX{\colsumX{\newcol}(\Glayer-\critlayer)+1-\Skronecker{\critcol}{\newcol}}{\themod}}{\themod}$ of all $\Gpos\in\SYnumbers{\Glength}$ with $\WlayerOX{\anycol}{\Gpos}{\themod}=\Glayer$ and $\Gpos\leq \critpos+\TlayerOX{\colsumX{\newcol}(\Glayer-\critlayer)+1-\Skronecker{\critcol}{\newcol}}{\themod}$  is the sum of two parts. First, there is the number of all $\Gpos\in\SYnumbers{\Glength}$ with $\WlayerOX{\anycol}{\Gpos}{\themod}=\Glayer$ and $\Gpos\leq \critpos$. Since $\WlayerOX{\anycol}{\Gpos}{\themod}=\WlayerOX{\anycolalt}{\Gpos}{\themod}$ for all $\Gpos\in\SYnumbers{\Glength}$ with $\Gpos\leq \critpos$ acording to \ref{result:nonzero_modulus-downward_closure-computation-third_helper-2} this first part is equal to the number $\critsliceX{\Glayer}$ of all $\Gpos\in\SYnumbers{\Glengthalt}$ with $\WlayerOX{\anycolalt}{\Gpos}{\themod}=\Glayer$ and $\Gpos\leq \critpos$. The remaining second part is the number of all $\Gpos\in \SYnumbers{\Glength}$ with $\WlayerOX{\anycol}{\Gpos}{\themod}=\Glayer$ and $\critpos<\Gpos\leq \critpos+\TlayerOX{\colsumX{\newcol}(\Glayer-\critlayer)+1-\Skronecker{\critcol}{\newcol}}{\themod}$. Since such $\Gpos$ in particular satisfy $\Gpos\leq \Gpos+\themod$ there is by \ref{result:nonzero_modulus-downward_closure-computation-third_helper-3} in fact exactly one such $\Gpos$, namely $\critpos+\TlayerOX{\colsumX{\newcol}(\Glayer-\critlayer)+1-\Skronecker{\critcol}{\newcol}}{\themod}$. Hence, $\WsliceOX{\anycol}{\critpos+\TlayerOX{\colsumX{\newcol}(\Glayer-\critlayer)+1-\Skronecker{\critcol}{\newcol}}{\themod}}{\themod}=\critsliceX{\Glayer}+1$ and thus $\WinvOX{\anycol}{\critsliceX{\Glayer}+1}{\Glayer}{\themod}=\critpos+\TlayerOX{\colsumX{\newcol}(\Glayer-\critlayer)+1-\Skronecker{\critcol}{\newcol}}{\themod}$. 
\par
\emph{Case~\ref*{result:nonzero_modulus-downward_closure-computation-third_helper-5}.3.} The case $\Gslice=\critsliceX{\Glayer}+2$ is similar to the preceding one. Once more, $\WlayerOX{\anycol}{\critpos+\themod+\TlayerOX{-\colsumX{\newcol}(\Glayer-\critlayer)+\Skronecker{\critcol}{\newcol}}{\themod}}{\themod}=\Glayer$ holds by \ref{result:nonzero_modulus-downward_closure-computation-third_helper-3}. And $\WsliceOX{\anycol}{\critpos+\themod+\TlayerOX{-\colsumX{\newcol}(\Glayer-\critlayer)+\Skronecker{\critcol}{\newcol}}{\themod}}{\themod}$ can be computed as the sum of three parts. The first is the same as for $\critsliceX{\Glayer}+1$: the number $\critsliceX{\Glayer}$ of all $\Gpos\in\SYnumbers{\Glength}$ with $\WlayerOX{\anycol}{\Gpos}{\themod}=\Glayer$ and $\Glayer\leq \critpos$. The second is the number of all $\Gpos\in\SYnumbers{\Glength}$ with $\WlayerOX{\anycol}{\Gpos}{\themod}=\Glayer$ and $\critpos<\Glayer\leq \critpos+\themod$. By \ref{result:nonzero_modulus-downward_closure-computation-third_helper-3} it is equal to $1$ since $\critpos+\TlayerOX{\colsumX{\newcol}(\Glayer-\critlayer)+1-\Skronecker{\critcol}{\newcol}}{\themod}$ is the only such $\Gpos$. What remains as the third part is the  number of all $\Gpos\in\SYnumbers{\Glength}$ with $\WlayerOX{\anycol}{\Gpos}{\themod}=\Glayer$ and $\critpos+\themod<\Glayer\leq \critpos+\themod+\TlayerOX{-\colsumX{\newcol}(\Glayer-\critlayer)+\Skronecker{\critcol}{\newcol}}{\themod}$. Again, since such $\Gpos$ satisfy $\critpos+\themod<\Gpos\leq \critpos+2\themod$ the element $\critpos+\themod+\TlayerOX{-\colsumX{\newcol}(\Glayer-\critlayer)+\Skronecker{\critcol}{\newcol}}{\themod}$ is the one and only such $\Gpos$ according to \ref{result:nonzero_modulus-downward_closure-computation-third_helper-3}. Hence, $\WsliceOX{\anycol}{\critpos+\themod+\TlayerOX{-\colsumX{\newcol}(\Glayer-\critlayer)+\Skronecker{\critcol}{\newcol}}{\themod}}{\themod}=\critsliceX{\Glayer}+2$ and thus $\WinvOX{\anycol}{\critsliceX{\Glayer}+2}{\Glayer}{\themod}=\critpos+\themod+\TlayerOX{-\colsumX{\newcol}(\Glayer-\critlayer)+\Skronecker{\critcol}{\newcol}}{\themod}$.
\par 
\emph{Case~\ref*{result:nonzero_modulus-downward_closure-computation-third_helper-5}.4.} Finally, if $\critsliceX{\Glayer}+2<\Gslice$, then $\critpos<\WinvOX{\anycolalt}{\Gslice-2}{\Glayer}{\themod}$ as proved hereafter. Since $\WinvOX{\anycolalt}{\cdot}{\Glayer}{\themod}$ is strictly increasing and since $\critsliceX{\Glayer}+1\leq \Gslice-2$ it is enough to show $\critpos<\WinvOX{\anycolalt}{\critsliceX{\Glayer}+1}{\Glayer}{\themod}$. But if $\WinvOX{\anycolalt}{\critsliceX{\Glayer}+1}{\Glayer}{\themod}\leq \critpos$ were true, then, with $\WinvOX{\anycolalt}{1}{\Glayer}{\themod},\ldots,\WinvOX{\anycolalt}{\critsliceX{\Glayer}+1}{\Glayer}{\themod}$, there would be at least $\critsliceX{\Glayer}+1$ many $\Gpos\in \SYnumbers{\Glengthalt}$ with $\WlayerOX{\anycolalt}{\Gpos}{\themod}=\Glayer$ and $\Gpos\leq \critpos$, which would violate the definition of $\critsliceX{\Glayer}$.
\par
By \ref{result:nonzero_modulus-downward_closure-computation-third_helper-2}, the fact that $\critpos<\WinvOX{\anycolalt}{\Gslice-2}{\Glayer}{\themod}$ and therefore $\critpos+2\themod<2\themod+\WinvOX{\anycolalt}{\Gslice-2}{\Glayer}{\themod}$ implies that $\WlayerOX{\anycol}{2\themod+\WinvOX{\anycolalt}{\Gslice-2}{\Glayer}{\themod}}{\Glayer}=\WlayerOX{\anycolalt}{\WinvOX{\anycolalt}{\Gslice-2}{\Glayer}{\themod}}{\themod}=\Glayer$. The number $\WsliceOX{\anycol}{2\themod+\WinvOX{\anycolalt}{\Gslice-2}{\Glayer}{\themod}}{\themod}$ of all $\Gpos\in \SYnumbers{\Glength}$ with $\WlayerOX{\anycol}{\Gpos}{\themod}=\Glayer$ and $\Gpos\leq 2\themod+\WinvOX{\anycolalt}{\Gslice-2}{\Glayer}{\themod}$ is the sum of four parts. As in the previous two cases, the first is the number $\critsliceX{\Glayer}$ of all $\Gpos\in \SYnumbers{\Glength}$ with $\WlayerOX{\anycol}{\Gpos}{\themod}=\Glayer$ and $\Gpos\leq\critpos$. The second and third parts, the numbers of those $\Gpos\in \SYnumbers{\Glength}$ with $\WlayerOX{\anycol}{\Gpos}{\themod}=\Glayer$ and $\critpos<\Gpos\leq\critpos+\themod$ respectively $\critpos+\themod<\Gpos\leq\critpos+2\themod$ are both $1$ since $\critpos+\TlayerOX{\colsumX{\newcol}(\Glayer-\critlayer)+1-\Skronecker{\critcol}{\newcol}}{\themod}$ respectively $\critpos+\themod+\TlayerOX{-\colsumX{\newcol}(\Glayer-\critlayer)+\Skronecker{\critcol}{\newcol}}{\themod}$ are the only such $\Gpos$. What remains is the fourth part, the number of all $\Gpos\in\SYnumbers{\Glength}$ with $\WlayerOX{\anycol}{\Gpos}{\themod}=\Glayer$ and $\critpos+2\themod<\Gpos\leq 2\themod+\WinvOX{\anycolalt}{\Gslice-2}{\Glayer}{\themod}$. By \ref{result:nonzero_modulus-downward_closure-computation-third_helper-2} the condition $\WlayerOX{\anycol}{\Gpos}{\themod}=\Glayer$ is equivalent to $\WlayerOX{\anycolalt}{\Gpos-2\themod}{\themod}=\Glayer$ under the constraint $\critpos+2\themod<\Gpos$. Hence, the fourth contribution to $\WsliceOX{\anycol}{2\themod+\WinvOX{\anycolalt}{\Gslice-2}{\Glayer}{\themod}}{\themod}$ is equal to the number of all $\Gpos\in\SYnumbers{\Glengthalt+2\themod}$ with $\WlayerOX{\anycolalt}{\Gpos-2\themod}{\themod}=\Glayer$ and $\critpos<\Gpos-2\themod\leq \WinvOX{\anycolalt}{\Gslice-2}{\Glayer}{\themod}$. Since translating a set of integers by $2\themod$ does not change its cardinality this fourth contribution is actually the number of $\Gpos\in\SYnumbers{\Glengthalt}$ with $\WlayerOX{\anycolalt}{\Gpos}{\themod}=\Glayer$ and $\critpos<\Gpos\leq \WinvOX{\anycolalt}{\Gslice-2}{\Glayer}{\themod}$. The sum of the first and the fourth contributions thus equals the number $\WsliceOX{\anycolalt}{\WinvOX{\anycolalt}{\Gslice-2}{\Glayer}{\themod}}{\themod}=\Gslice-2$ of all $\Gpos\in\SYnumbers{\Glengthalt}$ with $\WlayerOX{\anycolalt}{\Gpos}{\themod}=\Glayer$ and $\Gpos\leq \WinvOX{\anycolalt}{\Gslice-2}{\Glayer}{\themod}$. Considering that the second and third parts are both equal to $1$, this proves $\WsliceOX{\anycol}{2\themod+\WinvOX{\anycolalt}{\Gslice-2}{\Glayer}{\themod}}{\themod}=\Gslice$. Hence,         $\WinvOX{\anycol}{\Gslice}{\Glayer}{\themod}=
          2\themod+\WinvOX{\anycolalt}{\Gslice-2}{\Glayer}{\themod}$, as claimed.
  \item Follows immediately from \ref{result:nonzero_modulus-downward_closure-computation-third_helper-5} and the definition of $\anycol$.
  \item Clear since $\WllX{\anycol}{\Glayer}{\themod}$ and $\WllX{\anycolalt}{\Glayer}{\themod}$ only differ by $\newcol\newcol^\ast$, according to \ref{result:nonzero_modulus-downward_closure-computation-third_helper-6},  and since $\colsumX{\newcol\newcol^\ast}=0$.
 \qedhere
  \end{enumerate}
\end{proof}
}
In summary, for any $c\in\Scolors$ pasting $c^{\themod}(c^\ast)^{\themod}$ into an element of $\Scolormonoid$ inserts  $cc^\ast$ into each of the $\themod$ many $\Scolormonoid$\-/components of the image under $\wrmorph{\themod}$. And, for a single component, which one is free to select, the position at which $cc^\ast$ appears can be chosen at will by placing the original $c^{\themod}(c^\ast)^{\themod}$ appropriately. 

\subsubsection{The induction proof}
If the goal is to produce an upper bound with respect to $\wrerasableto{\themod}$ for an element of $\Mstrings{\themod}$, there is no such thing as \enquote{too many} instances of $\Swhite\Sblack$ and  $\Sblack\Swhite$. That is why even the crude algorithm of  inserting chunks of $\Swhite^\themod\Sblack^\themod$ and  $\Sblack^\themod\Swhite^\themod$ is sufficient. An illustration of how this is used in the induction step of the proof of the next proposition can be found in Example~\ref{example:induction_step} below. 
\begin{proposition}
  \label{result:nonzero_modulus-downward_closure-computation}
  $\Mstrings{\themod}$ is the downward closure of the image of $\wrmorph{\themod}$ with respect to $\wrerasableto{\themod}$.
\end{proposition}
\begin{proof}
  \newcommand{\numberofturnsOX}[2]{\mathsf{t}(#1,#2)}
  \newcommand{\somenumber}{x}
  \newcommand{\layercolor}{c}
  \newcommand{\layercolorX}[1]{\layercolor_{#1}}
  \newcommand{\turnlayer}{\tilde{\Glayer}}
  \newcommand{\turnslice}{\tilde{\Gslice}}
  \newcommand{\layerbackins}{h}
  \newcommand{\layerbackinsX}[1]{\layerbackins_{#1}}
  \newcommand{\layerbackinsXX}[2]{\layerbackins_{#1|#2}}  
  \newcommand{\layerbackinsalt}{\layerbackins'}
  \newcommand{\layerbackinsaltX}[1]{\layerbackinsalt_{#1}}
  \newcommand{\layerbackinsaltXX}[2]{\layerbackinsalt_{#1|#2}}  
  \newcommand{\turncolor}{c_2}
  \newcommand{\precedingcolor}{c_1}
  \newcommand{\pointofinsertion}{\tilde{k}}
  \newcommand{\leadingposX}[1]{\tilde{\nu}_{#1}}
  \newcommand{\critpos}{\hat{k}}
    \newcommand{\critlayer}{\hat{\mu}}
  \newcommand{\newcol}{c}
  \newcommand{\critcol}{\hat{c}}
  \newcommand{\critsliceX}[1]{\theta_{#1}}  
\newcommand{\auxslice}{x}
\newcommand{\auxslicealt}{x'}
  By Lem\-mata~\ref{result:nonzero_modulus-downward_closure-image_contained} and \ref{result:nonzero_modulus-downward_closure-downward_closed} it remains to prove that for any $(\Mstring,\Mlevel)\in\Mstrings{\themod}$ there exists $\anycol\in\Scolormonoid$ such that $(\Mstring,\Mlevel)\wrerasabletoX{\themod}\wrmorphX{\themod}{\anycol}$. 
  The bound $\anycol$ will be constructed by induction over the non\-/negative integer $\sum_{\Glayer=1}^{\themod}\Tsumof{\MstringX{\Glayer}}$. 
  \par
  \emph{Induction base.} If $\sum_{\Glayer=1}^{\themod}\Tsumof{\MstringX{\Glayer}}=0$, then $\anycol$ is provided by Lem\-ma~\ref{result:nonzero_modulus-downward_closure-computation-first_helper}. 
  \par
  \emph{Induction step.} If $0<\sum_{\Glayer=1}^{\themod}\Tsumof{\MstringX{\Glayer}}$, then two cases can be distinguished, depending on whether there are  $(\Gslice,\Glayer)$ with $\Glayer\in\SYnumbers{\themod}$ and $\Gslice\in \SYnumbers{\Tsumof{\MstringX{\Glayer}}}$ and $1<\Gslice$ and $\MstringXX{\Glayer}{\Gslice-1}\neq\MstringXX{\Glayer}{\Gslice}$. If no such $(\Gslice,\Glayer)$ exist, then Lem\-ma~\ref{result:nonzero_modulus-downward_closure-computation-first_helper} gives the desired $\anycol$.
\par  
    In the alternative case one may choose $(\turnslice,\turnlayer)$ with $\turnlayer\in\SYnumbers{\themod}$ and $\turnslice\in \SYnumbers{\Tsumof{\MstringX{\turnlayer}}}$ and $1<\turnslice$ and $\MstringXX{\turnlayer}{\turnslice-1}\neq \MstringXX{\turnlayer}{\turnslice}$. For any $\Glayer\in \SYnumbers{\themod}$ with $\Glayer\neq \turnlayer$ let $\MstringaltX{\Glayer}\Seqpd\MstringX{\Glayer}$. But let $\MstringaltX{\turnlayer}$ be such that
    $\Tsumof{\MstringaltX{\turnlayer}}=\Tsumof{\MstringX{\turnlayer}}-2$  and for any $\Gslice\in \SYnumbers{\Tsumof{\MstringaltX{\turnlayer}}}$, if $\Gslice<\turnslice-1$, then $\MstringaltXX{\turnlayer}{\Gslice}=\MstringXX{\turnlayer}{\Gslice}$, and, if  $\turnslice-1\leq \Gslice$, then $\MstringaltXX{\turnlayer}{\Gslice}=\MstringXX{\turnlayer}{\Gslice+2}$. In other words, $\Mstringalt\Seqpd (\MstringaltX{\Glayer})_{\Glayer\in \SYnumbers{\themod}}$ is $\Mstring$, except with $\MstringXX{\turnlayer}{\turnslice-1}\MstringXX{\turnlayer}{\turnslice}$ removed. In addition, let $\Mlevelalt\Seqpd\Mlevel$.
    \par
    Then $(\Mstringalt,\Mlevelalt)\in \Mstrings{\themod}$ for the following reasons. The assumption that $\MstringXX{\turnlayer}{\turnslice-1}\neq \MstringXX{\turnlayer}{\turnslice}$ ensures that $\colsumX{\MstringXX{\turnlayer}{\turnslice-1}\MstringXX{\turnlayer}{\turnslice}}=0$ and thus $\colsumX{\MstringaltX{\turnlayer}}=\colsumX{\MstringX{\turnlayer}}-\colsumX{\MstringXX{\turnlayer}{\turnslice-1}\MstringXX{\turnlayer}{\turnslice}}=\colsumX{\MstringX{\turnlayer}}$, as $\MstringaltX{\turnlayer}$ is $\MstringX{\turnlayer}$ without $\MstringXX{\turnlayer}{\turnslice-1}\MstringXX{\turnlayer}{\turnslice}$. Since $\MstringaltX{\Glayer}=\MstringX{\Glayer}$ for all $\Glayer\in\SYnumbers{\themod}$ with $\Glayer\neq \turnlayer$ this means that actually $\colsumX{\MstringaltX{\Glayer}}=\colsumX{\MstringX{\Glayer}}$ for any $\Glayer\in\SYnumbers{\themod}$. Hence, if $\Gdegree\Seqpd \sum_{\Glayer=1}^{\themod}\colsumX{\MstringX{\Glayer}}$ and $\Gdegreealt\Seqpd \sum_{\Glayer=1}^{\themod}\colsumX{\MstringaltX{\Glayer}}$, then $\Gdegreealt=\Gdegree$ and, by   $(\Mstring,\Mlevel)\in\Mstrings{\themod}$, hence  $\Mlevelalt=\Mlevel=\TlayerOX{\Gdegree}{\themod}=\TlayerOX{\Gdegreealt}{\themod}$ and $\colsumX{\MstringaltX{\Glayer}}=\colsumX{\MstringX{\Glayer}}=\TllX{\themod}{\Gdegree}{\Glayer}=\TllX{\themod}{\Gdegreealt}{\Glayer}$ for any $\Glayer\in\SYnumbers{\themod}$. Thus, $(\Mstringalt,\Mlevelalt)\in \Mstrings{\themod}$.
    \par
 Since $\sum_{\Glayer=1}^{\themod}\Tsumof{\MstringaltX{\Glayer}}=\sum_{\Glayer=1}^{\themod}\Tsumof{\MstringX{\Glayer}}-2$ the induction hypothesis guarantees the existence of $\Glengthalt\in\Sintegersnn$ and $\anycolalt\in\Scolors^{\Ssetmonoidalproduct \Glengthalt}$ with $(\Mstringalt,\Mlevelalt)\wrerasabletoX{\themod}\wrmorphX{\themod}{\anycolalt}$.
    By the definition of $\wrerasableto{\themod}$ and by Co\-rol\-la\-ry~\ref{result:value_computation-dimension_one} this means that $\TlayerOX{\colsumX{\anycolalt}}{\themod}=\Mlevel$ and  $\MstringaltX{\Glayer}\erasabletoX\WllX{\anycolalt}{\Glayer}{\themod}$ for any $\Glayer\in \SYnumbers{\themod}$.  Lem\-ma~\ref{result:reducing_relation-equivalent_description} explains that for any $\Glayer\in \SYnumbers{\themod}$ not only $\Tsumof{\MstringaltX{\Glayer}}\leq \WlengthX{\anycolalt}{\Glayer}{\themod}$ and $\colsumX{\MstringaltX{\Glayer}}=\colsumX{\WllX{\anycolalt}{\Glayer}{\themod}}$ but also there must exist a strictly increasing mapping $\Sxfromto{\layerbackinsaltX{\Glayer}}{\SYnumbers{\Tsumof{\MstringaltX{\Glayer}}}}{\SYnumbers{\WlengthX{\anycolalt}{\Glayer}{\themod}}}$ such that $\MstringaltXX{\Glayer}{\Gslice}=\anycolaltX{\WinvOX{\anycolalt}{\layerbackinsaltXX{\Glayer}{\Gslice}}{\Glayer}{\themod}}$ for any $\Gslice\in \SYnumbers{\Tsumof{\MstringaltX{\Glayer}}}$ and such that, if $\MstringaltX{\Glayer} \neq \Sempty$, then $\sum_{1\leq \auxslicealt<\layerbackinsaltXX{\Glayer}{1}}\colsumX{\anycolaltX{\WinvOX{\anycolalt}{\auxslicealt}{\Glayer}{\themod}}}=0$, and $\sum_{\layerbackinsaltXX{\Glayer}{\Gslice-1}<\auxslicealt<\layerbackinsaltXX{\Glayer}{\Gslice}}\colsumX{\anycolaltX{\WinvOX{\anycolalt}{\auxslicealt}{\Glayer}{\themod}}}=0$ for any $\Gslice\in \SYnumbers{\Tsumof{\MstringaltX{\Glayer}}}$ with $1<\Gslice$, and $\sum_{\layerbackinsaltXX{\Glayer}{\Tsumof{\MstringaltX{\Glayer}}}<\auxslicealt\leq \WlengthX{\anycolalt}{\Glayer}{\themod}}\colsumX{\anycolaltX{\WinvOX{\anycolalt}{\auxslicealt}{\Glayer}{\themod}}}=0$. 
    \par
Now, let $\newcol\Seqpd\MstringXX{\turnlayer}{\turnslice-1}$. Moreover, if $2<\turnslice$, let 
  $\critpos\Seqpd\WinvOX{\anycolalt}{\layerbackinsaltXX{\turnlayer}{\turnslice-2}}{\turnlayer}{\themod}$ and  $\critcol\Seqpd \anycolaltX{\critpos}=\MstringaltXX{\turnlayer}{\turnslice-2}$ and $\critlayer\Seqpd\WlayerOX{\anycolalt}{\critpos}{\themod}$. Otherwise, let $\critpos\Seqpd 0$ and $\critcol\Seqpd \newcol^\ast$ and $\critlayer\Seqpd \TlayerOX{\Skronecker{\newcol}{\Swhite}}{\themod}$. Moreover, for any $\Glayer\in \SYnumbers{\themod}$ let  $\critsliceX{\Glayer}$ be the number of all $\Gposalt\in\SYnumbers{\Glengthalt}$ with $\Gposalt\leq \critpos$ and $\WlayerOX{\anycolalt}{\Gposalt}{\themod}=\Glayer$. Finally, let $\Glength\Seqpd \Glengthalt+2\themod$ and for any $\Gpos\in\SYnumbers{\Glength}$ let $\anycolX{\Gpos}$ be $\anycolaltX{\Gpos}$ if $\Gpos\leq \critpos$, be $\newcol$ if $\critpos<\Gpos\leq \critpos+\themod$, be $\newcol^\ast$ if $\critpos+\themod<\Gpos<\critpos+2\themod$, and be $\anycolaltX{\Gpos-2\themod}$ if $\critpos+2\themod<\Gpos$. In other words, $\anycol$ is defined as in Lem\-ma~\ref{result:nonzero_modulus-downward_closure-computation-third_helper}.     
\par 
In order to show that $\anycol$ has the desired property, it must be proved that $\TlayerOX{\colsumX{\anycol}}{\themod}=\Mlevel$ and $\MstringX{\Glayer}\erasabletoX\WllX{\anycol}{\Glayer}{\themod}$ for any $\Glayer\in \SYnumbers{\themod}$. The first of these two claims is clearly true: Since $\anycol$ and $\anycolalt$ only differ by $\newcol^\themod(\newcol^\ast)^\themod$ and since thus $\colsumX{\anycol}=\colsumX{\anycolalt}+\colsumX{\newcol^\themod(\newcol^\ast)^\themod}=\colsumX{\anycolalt}$, necessarily, $\TlayerOX{\colsumX{\anycol}}{\themod}=\TlayerOX{\colsumX{\anycolalt}}{\themod}=\Mlevelalt=\Mlevel$. What remains to be verified is the second claim. 
    \par 
For that, Lem\-ma~\ref{result:reducing_relation-equivalent_description} will be employed. Let  $\Glayer\in \SYnumbers{\themod}$ be arbitrary and let  $\layerbackinsX{\Glayer}$ be the mapping with for any $\Gslice\in\SYnumbers{\Tsumof{\MstringX{\Glayer}}}$ 
    \begin{IEEEeqnarray*}{rCl}
      \layerbackinsXX{\Glayer}{\Gslice}\Seqpd
      \begin{dcases}
        \begin{rcases}
         \layerbackinsaltXX{\Glayer}{\Gslice} &\Scase \Glayer\neq \turnlayer\text{ and } \layerbackinsaltXX{\Glayer}{\Gslice}\leq \critsliceX{\Glayer} \\
         2+\layerbackinsaltXX{\Glayer}{\Gslice} &\Scase \Glayer\neq \turnlayer\text{ and } \critsliceX{\Glayer}<\layerbackinsaltXX{\Glayer}{\Gslice} \\
          \layerbackinsaltXX{\turnlayer}{\Gslice} &\Scase \Glayer= \turnlayer\text{ and } \Gslice<\turnslice-1\\
          1+\layerbackinsaltXX{\turnlayer}{\turnslice-2} &\Scase \Glayer= \turnlayer\text{ and } \Gslice=\turnslice-1\\
                    2+\layerbackinsaltXX{\turnlayer}{\Gslice-2} &\Scase \Glayer= \turnlayer\text{ and } \turnslice\leq \Gslice
        \end{rcases}
      \end{dcases},
    \end{IEEEeqnarray*}
    where $\layerbackinsaltXX{\turnlayer}{0}\Seqpd 0$ if $\turnslice=2$.
    \par
    \emph{Step~1.} 
As  $\Tsumof{\MstringX{\Glayer}}\leq \Tsumof{\MstringaltX{\Glayer}}+2$ by the definition of $\Mstring$, and since $\Tsumof{\MstringaltX{\Glayer}}\leq \WlengthX{\anycolalt}{\Glayer}{\themod}$ per the assumption on $\anycolalt$ the fact that $\WlengthX{\anycol}{\Glayer}{\themod}=\WlengthX{\anycolalt}{\Glayer}{\themod}+2$   by  Lem\-ma~\hyperref[result:nonzero_modulus-downward_closure-computation-third_helper-4]{\ref*{result:nonzero_modulus-downward_closure-computation-third_helper}~\ref*{result:nonzero_modulus-downward_closure-computation-third_helper-4}} implies  $\Tsumof{\MstringX{\Glayer}}\leq \Tsumof{\MstringaltX{\Glayer}}+2\leq  \WlengthX{\anycolalt}{\Glayer}{\themod}+2=\WlengthX{\anycol}{\Glayer}{\themod}$.
    \par
    \emph{Step~2.} Similarly, since $\colsumX{\MstringX{\Glayer}}=\colsumX{\MstringaltX{\Glayer}}$ by construction, the assumption that $\colsumX{\MstringaltX{\Glayer}}=\colsumX{\WllX{\anycolalt}{\Glayer}{\themod}}$ ensures $\colsumX{\MstringX{\Glayer}}=\colsumX{\WllX{\anycol}{\Glayer}{\themod}}$ because $\colsumX{\WllX{\anycol}{\Glayer}{\themod}}=\colsumX{\WllX{\anycolalt}{\Glayer}{\themod}}$ by Lem\-ma~\hyperref[result:nonzero_modulus-downward_closure-computation-third_helper-7]{\ref*{result:nonzero_modulus-downward_closure-computation-third_helper}~\ref*{result:nonzero_modulus-downward_closure-computation-third_helper-7}}.
    \par
    \emph{Step~3.} Moreover,     $\layerbackinsX{\Glayer}$ is a  mapping $\Sfromto{\SYnumbers{\Tsumof{\MstringX{\Glayer}}}}{\SYnumbers{\WlengthX{\anycol}{\Glayer}{\themod}}}$ since $1\leq \layerbackinsXX{\Glayer}{\Gslice}\leq  \WlengthX{\anycol}{\Glayer}{\themod}$ for any $\Gslice\in \SYnumbers{\Tsumof{\MstringX{\Glayer}}}$ by the following case analysis. 
    \par
    \emph{Case~3.1.} If $\Glayer\neq\turnlayer$, then  $1\leq \layerbackinsaltXX{\Glayer}{\Gslice}$ since $\layerbackinsX{\Glayer}$ is a mapping $\Sfromto{\SYnumbers{\Tsumof{\MstringaltX{\Glayer}}}}{\SYnumbers{\WlengthX{\anycolalt}{\Glayer}{\themod}}}$ and since  the extension $\layerbackinsaltXX{\turnlayer}{0}= 0$ is irrelevant.  Since  $\layerbackinsaltXX{\Glayer}{\Gslice}\leq \layerbackinsXX{\Glayer}{\Gslice}$ by the definition of $\layerbackinsX{\Glayer}$ this proves $1\leq \layerbackinsXX{\Glayer}{\Gslice}$. Similarly, $\layerbackinsX{\Glayer}$ being a mapping $\Sfromto{\SYnumbers{\Tsumof{\MstringaltX{\Glayer}}}}{\SYnumbers{\WlengthX{\anycolalt}{\Glayer}{\themod}}}$ ensures $\layerbackinsaltXX{\Glayer}{\Gslice}\leq \WlengthX{\anycolalt}{\Glayer}{\themod}$ and thus in particular $2+\layerbackinsaltXX{\Glayer}{\Gslice}\leq \WlengthX{\anycolalt}{\Glayer}{\themod}+2$. Since $\WlengthX{\anycol}{\Glayer}{\themod}=\WlengthX{\anycolalt}{\Glayer}{\themod}+2$   by  Lem\-ma~\hyperref[result:nonzero_modulus-downward_closure-computation-third_helper-4]{\ref*{result:nonzero_modulus-downward_closure-computation-third_helper}~\ref*{result:nonzero_modulus-downward_closure-computation-third_helper-4}} and since, definitionally,  $\layerbackinsXX{\Glayer}{\Gslice}\leq 2+\layerbackinsaltXX{\Glayer}{\Gslice}$ it follows that $\layerbackinsXX{\Glayer}{\Gslice}\leq\WlengthX{\anycol}{\Glayer}{\themod}$.
    \par
    \emph{Case~3.2.}
 If $\Glayer= \turnlayer$, then there are three possibilities. If $\Gslice<\turnslice-1$, then the definition implies $\layerbackinsXX{\Glayer}{\Gslice}=\layerbackinsaltXX{\turnlayer}{\Gslice}$ and thus $1\leq \layerbackinsXX{\Glayer}{\Gslice}\leq \WlengthX{\anycol}{\Glayer}{\themod}$ since $1\leq \layerbackinsaltXX{\turnlayer}{\Gslice}\leq \WlengthX{\anycolalt}{\turnlayer}{\themod}+2=\WlengthX{\anycol}{\turnlayer}{\themod}$. Once more, even if $\turnslice=2$, the definition $\layerbackinsaltXX{\turnlayer}{0}= 0$ is of no concern since $1\leq \Gslice$. Similarly, if $\Gslice=\turnslice-1$, then $\layerbackinsXX{\Glayer}{\Gslice}=1+\layerbackinsaltXX{\turnlayer}{\turnslice-2}$ and thus $1\leq \layerbackinsXX{\Glayer}{\Gslice}\leq \WlengthX{\anycol}{\Glayer}{\themod}$ since $\layerbackinsaltXX{\turnlayer}{\turnslice-2}\leq \WlengthX{\anycol}{\turnlayer}{\themod}-2$. Finally, the same inequality holds for the same reasons if $\turnslice\leq \Gslice$ and thus $\layerbackinsXX{\Glayer}{\Gslice}=2+\layerbackinsaltXX{\turnlayer}{\Gslice-2}$. 
\par 
        \emph{Step~4.} For any $\Gslice\in \SYnumbers{\Tsumof{\MstringX{\Glayer}}}$ with $1<\Gslice$ the following case distinction shows $\layerbackinsXX{\Glayer}{\Gslice-1}<\layerbackinsXX{\Glayer}{\Gslice}$, thus proving that   $\layerbackinsX{\Glayer}$ is  strictly increasing.
        \par
        \emph{Case~4.1.} If $\Glayer\neq \turnlayer$, then it is impossible that both $\layerbackinsaltXX{\Glayer}{\Gslice}\leq \critsliceX{\Glayer}$  and $\critsliceX{\Glayer}<\layerbackinsaltXX{\Glayer}{\Gslice-1} $  since $\layerbackinsaltX{\Glayer}$ is strictly increasing and thus $\layerbackinsaltXX{\Glayer}{\Gslice-1}<\layerbackinsaltXX{\Glayer}{\Gslice} $. Hence, there are only three possibilities in this case.
        If $\layerbackinsaltXX{\Glayer}{\Gslice-1}<\layerbackinsaltXX{\Glayer}{\Gslice}\leq \critsliceX{\Glayer}$, then $\layerbackinsXX{\Glayer}{\Gslice-1}=\layerbackinsaltXX{\Glayer}{\Gslice-1}<\layerbackinsaltXX{\Glayer}{\Gslice}=\layerbackinsXX{\Glayer}{\Gslice}$ by  the definition of $\layerbackinsX{\Glayer}$.
        Similarly, if $\layerbackinsaltXX{\Glayer}{\Gslice-1}\leq \critsliceX{\Glayer}<\layerbackinsaltXX{\Glayer}{\Gslice}$, then $\layerbackinsXX{\Glayer}{\Gslice-1}=\layerbackinsaltXX{\Glayer}{\Gslice-1}<\layerbackinsaltXX{\Glayer}{\Gslice}<\layerbackinsaltXX{\Glayer}{\Gslice}+2=\layerbackinsXX{\Glayer}{\Gslice}$.
         And, if $ \critsliceX{\Glayer}<\layerbackinsaltXX{\Glayer}{\Gslice-1}<\layerbackinsaltXX{\Glayer}{\Gslice}$, then, also, $\layerbackinsXX{\Glayer}{\Gslice-1}=2+\layerbackinsaltXX{\Glayer}{\Gslice-1}<2+\layerbackinsaltXX{\Glayer}{\Gslice}=\layerbackinsXX{\Glayer}{\Gslice}$. 
        \par
        \emph{Case~4.2.} If $\Glayer=\turnlayer$, then there are four subcases to consider. Of course, if $\Gslice<\turnslice-1$ and thus also $\Gslice-1<\turnslice-1$, then $\layerbackinsXX{\turnlayer}{\Gslice-1}=\layerbackinsaltXX{\turnlayer}{\Gslice-1}<\layerbackinsaltXX{\turnlayer}{\Gslice}=\layerbackinsXX{\turnlayer}{\Gslice}$ since $\layerbackinsaltX{\turnlayer}$ is strictly increasing. If $\Gslice=\turnslice-1$, then still $\Gslice-1<\turnslice-1$ and hence $\layerbackinsXX{\turnlayer}{\Gslice-1}=\layerbackinsaltXX{\turnlayer}{\Gslice-1}=\layerbackinsaltXX{\turnlayer}{\turnslice-2}<1+\layerbackinsaltXX{\turnlayer}{\turnslice-2}=\layerbackinsXX{\turnlayer}{\turnslice-1}=\layerbackinsXX{\turnlayer}{\Gslice}$. Next, if $\Gslice=\turnslice$, then $\layerbackinsXX{\turnlayer}{\Gslice-1}=\layerbackinsXX{\turnlayer}{\turnslice-1}=1+\layerbackinsaltXX{\turnlayer}{\turnslice-2}<2+\layerbackinsaltXX{\turnlayer}{\turnslice-2}=\layerbackinsXX{\turnlayer}{\turnslice}=\layerbackinsXX{\turnlayer}{\Gslice}$. And, finally, if $\turnslice<\Gslice$, then $\layerbackinsXX{\turnlayer}{\Gslice-1}=2+\layerbackinsaltXX{\turnlayer}{\Gslice-3}<2+\layerbackinsaltXX{\turnlayer}{\Gslice-2}=\layerbackinsXX{\turnlayer}{\Gslice}$, once more since $\layerbackinsaltX{\turnlayer}$ is strictly increasing.
        \par 
        \emph{Step~5.} Furthermore,  $\MstringXX{\Glayer}{\Gslice}=\anycolX{\WinvOX{\anycol}{\layerbackinsXX{\Glayer}{\Gslice}}{\Glayer}{\themod}}$ for any $\Gslice\in \SYnumbers{\Tsumof{\MstringX{\Glayer}}}$ for the following reasons. Two main cases can be distinguished. 
        \par
        \emph{Case~5.1.} If $\Glayer\neq \turnlayer$, 
        there are two possibilities. If $\layerbackinsaltXX{\Glayer}{\Gslice}\leq \critsliceX{\Glayer}$, then the definition of $\layerbackinsX{\Glayer}$ implies that also $\layerbackinsXX{\Glayer}{\Gslice}=\layerbackinsaltXX{\Glayer}{\Gslice}\leq \critsliceX{\Glayer}$. Thus,  $\anycolX{\WinvOX{\anycol}{\layerbackinsXX{\Glayer}{\Gslice}}{\Glayer}{\themod}}=\anycolaltX{\WinvOX{\anycol}{\layerbackinsaltXX{\Glayer}{\Gslice}}{\Glayer}{\themod}}$ by Lem\-ma~\hyperref[result:nonzero_modulus-downward_closure-computation-third_helper-6]{\ref*{result:nonzero_modulus-downward_closure-computation-third_helper}~\ref*{result:nonzero_modulus-downward_closure-computation-third_helper-6}}. This  proves $\MstringXX{\Glayer}{\Gslice}=\anycolX{\WinvOX{\anycol}{\layerbackinsXX{\Glayer}{\Gslice}}{\Glayer}{\themod}}$ in this case since $\anycolaltX{\WinvOX{\anycol}{\layerbackinsaltXX{\Glayer}{\Gslice}}{\Glayer}{\themod}}=\MstringaltXX{\Glayer}{\Gslice}$ by assumption and since  $\MstringaltXX{\Glayer}{\Gslice}=\MstringXX{\Glayer}{\Gslice}$ by $\Glayer\neq \turnlayer$.  Alternatively, if $ \critsliceX{\Glayer}<\layerbackinsaltXX{\Glayer}{\Gslice}$, then $ \critsliceX{\Glayer}+2<2+\layerbackinsaltXX{\Glayer}{\Gslice}=\layerbackinsXX{\Glayer}{\Gslice}$, which is why Lem\-ma~\hyperref[result:nonzero_modulus-downward_closure-computation-third_helper-6]{\ref*{result:nonzero_modulus-downward_closure-computation-third_helper}~\ref*{result:nonzero_modulus-downward_closure-computation-third_helper-6}} implies that likewise $\anycolX{\WinvOX{\anycol}{\layerbackinsXX{\Glayer}{\Gslice}}{\Glayer}{\themod}}=\anycolaltX{\WinvOX{\anycolalt}{\layerbackinsXX{\Glayer}{\Gslice}-2}{\Glayer}{\themod}}=\anycolaltX{\WinvOX{\anycolalt}{\layerbackinsaltXX{\Glayer}{\Gslice}}{\Glayer}{\themod}}=\MstringaltXX{\Glayer}{\Gslice}=\MstringXX{\Glayer}{\Gslice}$.
        \par
        \emph{Case~5.2.} The alternative is that $\Glayer=\turnlayer$. Then, $\layerbackinsaltXX{\turnlayer}{\turnslice-2}=\critsliceX{\turnlayer}$ for the following reasons. If $\turnslice=2$, then $\layerbackinsaltXX{\turnlayer}{\turnslice-2}=\layerbackinsaltXX{\turnlayer}{0}=0$ by special definition. But also there are no $\Gposalt\in\SYnumbers{\Glengthalt}$ with $\WlayerOX{\anycolalt}{\Gposalt}{\themod}=\turnlayer$ and $\Gposalt\leq \critpos$  since $\critpos=0$, meaning that $\critsliceX{\turnlayer}=0$. If, alternatively, $2<\turnslice$, then $\critpos=\WinvOX{\anycolalt}{\layerbackinsaltXX{\turnlayer}{\turnslice-2}}{\turnlayer}{\themod}$ and thus    $\critlayer=\WlayerOX{\anycolalt}{\critpos}{\themod}=\turnlayer$. Since also $0<\critpos$  and thus $\layerbackinsaltXX{\turnlayer}{\turnslice-2}=\WsliceOX{\anycolalt}{\critpos}{\themod}=\critsliceX{\critlayer}$ by    Lem\-ma~\hyperref[result:nonzero_modulus-downward_closure-computation-third_helper-1]{\ref*{result:nonzero_modulus-downward_closure-computation-third_helper}~\ref*{result:nonzero_modulus-downward_closure-computation-third_helper-1}} this proves $\layerbackinsaltXX{\turnlayer}{\turnslice-2}=\critsliceX{\turnlayer}$. With the help of this identity, $\MstringXX{\Glayer}{\Gslice}=\anycolX{\WinvOX{\anycol}{\layerbackinsXX{\Glayer}{\Gslice}}{\Glayer}{\themod}}$ can be proved by distinguishing four cases.
        \par
If $\Gslice<\turnslice-1$, then $\Gslice\leq \turnslice-2$ and thus $\layerbackinsaltXX{\turnlayer}{\Gslice}\leq \layerbackinsaltXX{\turnlayer}{\turnslice-2}$ since $\layerbackinsaltX{\turnlayer}$ is in particular non\-/decreasing. Thus, the definition of $\layerbackinsX{\turnlayer}$ implies $\layerbackinsXX{\Glayer}{\Gslice}=\layerbackinsXX{\turnlayer}{\Gslice}=\layerbackinsaltXX{\turnlayer}{\Gslice}\leq \layerbackinsaltXX{\turnlayer}{\turnslice-2}=\critsliceX{\turnlayer}=\critsliceX{\Glayer}$. Hence, $\anycolX{\WinvOX{\anycol}{\layerbackinsXX{\Glayer}{\Gslice}}{\Glayer}{\themod}}=\anycolaltX{\WinvOX{\anycolalt}{\layerbackinsXX{\Glayer}{\Gslice}}{\Glayer}{\themod}}=\anycolaltX{\WinvOX{\anycolalt}{\layerbackinsaltXX{\Glayer}{\Gslice}}{\Glayer}{\themod}}=\MstringaltXX{\Glayer}{\Gslice}=\MstringaltXX{\turnlayer}{\Gslice}$ by Lem\-ma~\hyperref[result:nonzero_modulus-downward_closure-computation-third_helper-6]{\ref*{result:nonzero_modulus-downward_closure-computation-third_helper}~\ref*{result:nonzero_modulus-downward_closure-computation-third_helper-6}}. Since $\Gslice<\turnslice-1$ and thus $\MstringaltXX{\turnlayer}{\Gslice}=\MstringXX{\turnlayer}{\Gslice}=\MstringXX{\Glayer}{\Gslice}$ this proves $\MstringXX{\Glayer}{\Gslice}=\anycolX{\WinvOX{\anycol}{\layerbackinsXX{\Glayer}{\Gslice}}{\Glayer}{\themod}}$ in this case.
        \par 
        The next subcase is the one where $\Gslice=\turnslice-1$. Then $\layerbackinsXX{\Glayer}{\Gslice}=\layerbackinsXX{\turnlayer}{\turnslice-1}=1+\layerbackinsXX{\turnlayer}{\turnslice-2}=\critsliceX{\turnlayer}+1=\critsliceX{\Glayer}+1$ by definition and hence $\anycolX{\WinvOX{\anycol}{\layerbackinsXX{\Glayer}{\Gslice}}{\themod}{\themod}}=\newcol=\MstringXX{\turnlayer}{\turnslice-1}=\MstringXX{\Glayer}{\Gslice}$ by Lem\-ma~\hyperref[result:nonzero_modulus-downward_closure-computation-third_helper-6]{\ref*{result:nonzero_modulus-downward_closure-computation-third_helper}~\ref*{result:nonzero_modulus-downward_closure-computation-third_helper-6}} and by the definition of $\newcol$.
        \par 
        Similarly, if $\Gslice=\turnslice$, then $\layerbackinsXX{\Glayer}{\Gslice}=\layerbackinsXX{\turnlayer}{\turnslice}=2+\layerbackinsXX{\turnlayer}{\turnslice-2}=\critsliceX{\turnlayer}+2=\critsliceX{\Glayer}+2$ and thus $\anycolX{\WinvOX{\anycol}{\layerbackinsXX{\Glayer}{\Gslice}}{\Glayer}{\themod}}=\newcol^\ast=(\MstringXX{\turnlayer}{\turnslice-1})^\ast=\MstringXX{\turnlayer}{\turnslice}=\MstringXX{\Glayer}{\Gslice}$ by Lem\-ma~\hyperref[result:nonzero_modulus-downward_closure-computation-third_helper-6]{\ref*{result:nonzero_modulus-downward_closure-computation-third_helper}~\ref*{result:nonzero_modulus-downward_closure-computation-third_helper-6}} and by $\MstringXX{\turnlayer}{\turnslice-1}\neq \MstringXX{\turnlayer}{\turnslice}$.
        \par
        Finally, if $\turnslice<\Gslice$, then $2+\critsliceX{\Glayer}=2+\critsliceX{\turnlayer}=2+\layerbackinsaltXX{\turnlayer}{\turnslice-2}<2+\layerbackinsaltXX{\turnlayer}{\Gslice-2}=\layerbackinsXX{\turnlayer}{\Gslice}=\layerbackinsXX{\Glayer}{\Gslice}$ since $\turnslice-2<\Gslice-2$ and since $\layerbackinsaltX{\turnlayer}$ is strictly increasing. Therefore, Lem\-ma~\hyperref[result:nonzero_modulus-downward_closure-computation-third_helper-6]{\ref*{result:nonzero_modulus-downward_closure-computation-third_helper}~\ref*{result:nonzero_modulus-downward_closure-computation-third_helper-6}} gives $\anycolX{\WinvOX{\anycol}{\layerbackinsXX{\Glayer}{\Gslice}}{\Glayer}{\themod}}=\anycolaltX{\WinvOX{\anycolalt}{\layerbackinsXX{\Glayer}{\Gslice}-2}{\Glayer}{\themod}}=\anycolaltX{\WinvOX{\anycolalt}{\layerbackinsaltXX{\Glayer}{\Gslice-2}}{\Glayer}{\themod}}=\MstringaltXX{\Glayer}{\Gslice-2}=\MstringaltXX{\turnlayer}{\Gslice-2}$. And this proves  
$\MstringXX{\Glayer}{\Gslice}=\anycolX{\WinvOX{\anycol}{\layerbackinsXX{\Glayer}{\Gslice}}{\Glayer}{\themod}}$ also in this case since $\MstringaltXX{\turnlayer}{\Gslice-2}=\MstringXX{\turnlayer}{\Gslice}=\MstringXX{\Glayer}{\Gslice}$ since $\turnslice<\Gslice$.
\par
\emph{Step~6.} Lastly, if $\MstringX{\Glayer}\neq \Sempty$, then  $\sum_{1\leq \auxslice<\layerbackinsXX{\Glayer}{1}}\colsumX{\anycolX{\WinvOX{\anycol}{\auxslice}{\Glayer}{\themod}}}=0$, and $\sum_{\layerbackinsXX{\Glayer}{\Gslice-1}<\auxslice<\layerbackinsXX{\Glayer}{\Gslice}}\colsumX{\anycolX{\WinvOX{\anycol}{\auxslice}{\Glayer}{\themod}}}=0$ for any $\Gslice\in\SYnumbers{\Tsumof{\MstringX{\Glayer}}}$ with $1<\Gslice$, and $\sum_{\layerbackinsXX{\Glayer}{\Tsumof{\MstringX{\Glayer}}}<\auxslice\leq \WlengthX{\anycol}{\Glayer}{\themod}}\colsumX{\anycolX{\WinvOX{\anycol}{\auxslice}{\Glayer}{\themod}}}=0$. Again, two main cases can be distinguished. 
\par
\emph{Case~6.1.} In the case $\Glayer\neq \turnlayer$ the following arguments can be given for  the three sums.
\par
\emph{Case~6.1.1.}
If $\layerbackinsaltXX{\Glayer}{1}\leq \critsliceX{\Glayer}$, then $\layerbackinsXX{\Glayer}{1}=\layerbackinsaltXX{\Glayer}{1}\leq \critsliceX{\Glayer}$ and also $\auxslice\leq \critsliceX{\Glayer}$ for any $\auxslice$ with $1\leq \auxslice< \layerbackinsXX{\Glayer}{1}$ and hence $\anycolX{\WinvOX{\anycol}{\auxslice}{\Glayer}{\themod}}=\anycolaltX{\WinvOX{\anycolalt}{\auxslice}{\Glayer}{\themod}}$ by Lem\-ma~\hyperref[result:nonzero_modulus-downward_closure-computation-third_helper-6]{\ref*{result:nonzero_modulus-downward_closure-computation-third_helper}~\ref*{result:nonzero_modulus-downward_closure-computation-third_helper-6}}. Thus,
\begin{IEEEeqnarray*}{rCl}
\textstyle \sum_{1\leq \auxslice<\layerbackinsXX{\Glayer}{1}}\colsumX{\anycolX{\WinvOX{\anycol}{\auxslice}{\Glayer}{\themod}}}=\textstyle\sum_{1\leq \auxslicealt<\layerbackinsaltXX{\Glayer}{1}}\colsumX{\anycolaltX{\WinvOX{\anycolalt}{\auxslicealt}{\Glayer}{\themod}}}=0
\end{IEEEeqnarray*}
by the assumption on $\layerbackinsaltX{\Glayer}$.
\par
In the alternative case that $\critsliceX{\Glayer}<\layerbackinsaltXX{\Glayer}{1}$ it is in particular true that $\critsliceX{\Glayer}+2<2+\layerbackinsaltXX{\Glayer}{1}=\layerbackinsXX{\Glayer}{1}$, whence
\begin{IEEEeqnarray*}{rCl}
  \IEEEeqnarraymulticol{3}{l}{
    \textstyle  \sum_{1\leq \auxslice<\layerbackinsXX{\Glayer}{1}}\colsumX{\anycolX{\WinvOX{\anycol}{\auxslice}{\Glayer}{\themod}}}
  }\\
  \hspace{.5em}&=&
  \textstyle\sum_{1\leq \auxslice\leq\critsliceX{\Glayer}}\colsumX{\anycolX{\WinvOX{\anycol}{\auxslice}{\Glayer}{\themod}}}+\colsumX{\anycolX{\WinvOX{\anycol}{\critsliceX{\Glayer}+1}{\Glayer}{\themod}}}\\
 &&\hspace{5em}\textstyle{}+ \colsumX{\anycolX{\WinvOX{\anycol}{\critsliceX{\Glayer}+2}{\Glayer}{\themod}}}+\sum_{\critsliceX{\Glayer}+2<\auxslice<2+\layerbackinsaltXX{\Glayer}{1}}\colsumX{\anycolX{\WinvOX{\anycol}{\auxslice}{\Glayer}{\themod}}}\\
  &=&\textstyle\sum_{1\leq \auxslice\leq\critsliceX{\Glayer}}\colsumX{\anycolaltX{\WinvOX{\anycolalt}{\auxslice}{\Glayer}{\themod}}}+\colsumX{\newcol}\\
  &&\hspace{8.5em}\textstyle{}+ \colsumX{\newcol^\ast}+\sum_{\critsliceX{\Glayer}+2<\auxslice<2+\layerbackinsaltXX{\Glayer}{1}}\colsumX{\anycolaltX{\WinvOX{\anycolalt}{\auxslice-2}{\Glayer}{\themod}}}\\
  &=&\textstyle\sum_{1\leq \auxslicealt<\layerbackinsaltXX{\Glayer}{1}}\colsumX{\anycolaltX{\WinvOX{\anycolalt}{\auxslicealt}{\Glayer}{\themod}}}\\
  &=&0
\end{IEEEeqnarray*}
by Lem\-ma~\hyperref[result:nonzero_modulus-downward_closure-computation-third_helper-6]{\ref*{result:nonzero_modulus-downward_closure-computation-third_helper}~\ref*{result:nonzero_modulus-downward_closure-computation-third_helper-6}}, by $\colsumX{\newcol}+\colsumX{\newcol^\ast}=0$, and by the assumption on $\layerbackinsaltX{\Glayer}$.
\par
\emph{Case~6.1.2.} For any $\Gslice\in \SYnumbers{\Tsumof{\Glayer}}$ with $1<\Gslice$ there are, as already mentioned in Step~4.1, only three possibilities.
\par
If $\layerbackinsaltXX{\Glayer}{\Gslice-1}<\layerbackinsaltXX{\Glayer}{\Gslice}\leq \critsliceX{\Glayer}$, then $\layerbackinsXX{\Glayer}{\Gslice-1}=\layerbackinsaltXX{\Glayer}{\Gslice-1}$ and $\layerbackinsXX{\Glayer}{\Gslice}=\layerbackinsaltXX{\Glayer}{\Gslice}$ and thus by Lem\-ma~\hyperref[result:nonzero_modulus-downward_closure-computation-third_helper-6]{\ref*{result:nonzero_modulus-downward_closure-computation-third_helper}~\ref*{result:nonzero_modulus-downward_closure-computation-third_helper-6}}
\begin{IEEEeqnarray*}{rCl}
\textstyle \sum_{\layerbackinsXX{\Glayer}{\Gslice-1}<\auxslice<\layerbackinsXX{\Glayer}{\Gslice}}\colsumX{\anycolX{\WinvOX{\anycol}{\auxslice}{\Glayer}{\themod}}}=\textstyle\sum_{\layerbackinsaltXX{\Glayer}{\Gslice-1}<\auxslicealt<\layerbackinsaltXX{\Glayer}{\Gslice}}\colsumX{\anycolaltX{\WinvOX{\anycolalt}{\auxslicealt}{\Glayer}{\themod}}}=0.
\end{IEEEeqnarray*}
\par 
In contrast, if $\layerbackinsaltXX{\Glayer}{\Gslice-1}\leq \critsliceX{\Glayer}<\layerbackinsaltXX{\Glayer}{\Gslice}$, then $\layerbackinsXX{\Glayer}{\Gslice-1}=\layerbackinsaltXX{\Glayer}{\Gslice-1}$, as before, but $\layerbackinsXX{\Glayer}{\Gslice}=2+\layerbackinsaltXX{\Glayer}{\Gslice}$, and thus in particular $\critsliceX{\Glayer}+2<\layerbackinsXX{\Glayer}{\Gslice}$. Hence, by Lem\-ma~\hyperref[result:nonzero_modulus-downward_closure-computation-third_helper-6]{\ref*{result:nonzero_modulus-downward_closure-computation-third_helper}~\ref*{result:nonzero_modulus-downward_closure-computation-third_helper-6}}
\begin{IEEEeqnarray*}{rCl}
  \IEEEeqnarraymulticol{3}{l}{
    \textstyle  \sum_{\layerbackinsXX{\Glayer}{\Gslice-1}<\auxslice<\layerbackinsXX{\Glayer}{\Gslice}}\colsumX{\anycolX{\WinvOX{\anycol}{\auxslice}{\Glayer}{\themod}}}
  }\\
  \hspace{.5em}&=&
  \textstyle\sum_{\layerbackinsaltXX{\Glayer}{\Gslice-1}<\auxslice\leq\critsliceX{\Glayer}}\colsumX{\anycolX{\WinvOX{\anycol}{\auxslice}{\Glayer}{\themod}}}+\colsumX{\anycolX{\WinvOX{\anycol}{\critsliceX{\Glayer}+1}{\Glayer}{\themod}}}\\
 &&\hspace{5em}\textstyle{}+ \colsumX{\anycolX{\WinvOX{\anycol}{\critsliceX{\Glayer}+2}{\Glayer}{\themod}}}+\sum_{\critsliceX{\Glayer}+2<\auxslice<2+\layerbackinsaltXX{\Glayer}{\Gslice}}\colsumX{\anycolX{\WinvOX{\anycol}{\auxslice}{\Glayer}{\themod}}}\\
  &=&\textstyle\sum_{\layerbackinsaltXX{\Glayer}{\Gslice-1}<\auxslice\leq\critsliceX{\Glayer}}\colsumX{\anycolaltX{\WinvOX{\anycolalt}{\auxslice}{\Glayer}{\themod}}}+\colsumX{\newcol}\\
  &&\hspace{8.5em}\textstyle{}+ \colsumX{\newcol^\ast}+\sum_{\critsliceX{\Glayer}+2<\auxslice<2+\layerbackinsaltXX{\Glayer}{\Gslice}}\colsumX{\anycolaltX{\WinvOX{\anycolalt}{\auxslice-2}{\Glayer}{\themod}}}\\
  &=&\textstyle\sum_{\layerbackinsaltXX{\Glayer}{\Gslice-1}<\auxslicealt<\layerbackinsaltXX{\Glayer}{\Gslice}}\colsumX{\anycolaltX{\WinvOX{\anycolalt}{\auxslicealt}{\Glayer}{\themod}}}\\
  &=&0.
\end{IEEEeqnarray*}
\par 
Lastly, if $\critsliceX{\Glayer}<\layerbackinsaltXX{\Glayer}{\Gslice-1}<\layerbackinsaltXX{\Glayer}{\Gslice}$, then both $\layerbackinsXX{\Glayer}{\Gslice-1}=2+\layerbackinsaltXX{\Glayer}{\Gslice-1}$ and $\layerbackinsXX{\Glayer}{\Gslice}=2+\layerbackinsaltXX{\Glayer}{\Gslice}$ and thus $\critsliceX{\Glayer}+2<\layerbackinsXX{\Glayer}{\Gslice-1}<\layerbackinsXX{\Glayer}{\Gslice}$. In conclusion, by Lem\-ma~\hyperref[result:nonzero_modulus-downward_closure-computation-third_helper-6]{\ref*{result:nonzero_modulus-downward_closure-computation-third_helper}~\ref*{result:nonzero_modulus-downward_closure-computation-third_helper-6}} 
\begin{IEEEeqnarray*}{rCl}
  \textstyle \sum_{\layerbackinsXX{\Glayer}{\Gslice-1}<\auxslice<\layerbackinsXX{\Glayer}{\Gslice}}\colsumX{\anycolX{\WinvOX{\anycol}{\auxslice}{\Glayer}{\themod}}}&=&\textstyle\sum_{2+\layerbackinsaltXX{\Glayer}{\Gslice-1}<\auxslice<2+\layerbackinsaltXX{\Glayer}{\Gslice}}\colsumX{\anycolaltX{\WinvOX{\anycolalt}{\auxslice-2}{\Glayer}{\themod}}}\\
  &=&\textstyle\sum_{\layerbackinsaltXX{\Glayer}{\Gslice-1}<\auxslicealt<\layerbackinsaltXX{\Glayer}{\Gslice}}\colsumX{\anycolaltX{\WinvOX{\anycolalt}{\auxslicealt}{\Glayer}{\themod}}}\\
  &=&0.
\end{IEEEeqnarray*}
\par
\emph{Case~6.1.3.} Since $\MstringaltX{\Glayer}=\MstringX{\Glayer}$ by $\Glayer\neq \turnlayer$  and since thus in particular $\Tsumof{\MstringaltX{\Glayer}}=\Tsumof{\MstringX{\Glayer}}$, if $\layerbackinsaltXX{\Glayer}{\Tsumof{\MstringaltX{\Glayer}}}\leq\critsliceX{\Glayer}$, then $\layerbackinsXX{\Glayer}{\Tsumof{\MstringX{\Glayer}}}=\layerbackinsaltXX{\Glayer}{\Tsumof{\MstringaltX{\Glayer}}}$. By taking into account the fact that $\WlengthX{\anycol}{\Glayer}{\themod}=\WlengthX{\anycolalt}{\Glayer}{\themod}+2$ by  Lem\-ma~\hyperref[result:nonzero_modulus-downward_closure-computation-third_helper-4]{\ref*{result:nonzero_modulus-downward_closure-computation-third_helper}~\ref*{result:nonzero_modulus-downward_closure-computation-third_helper-4}}, decomposing and applying Lem\-ma~\hyperref[result:nonzero_modulus-downward_closure-computation-third_helper-6]{\ref*{result:nonzero_modulus-downward_closure-computation-third_helper}~\ref*{result:nonzero_modulus-downward_closure-computation-third_helper-6}} therefore yields
\begin{IEEEeqnarray*}{rCl}
  \IEEEeqnarraymulticol{3}{l}{
    \textstyle  \sum_{\layerbackinsXX{\Glayer}{\Tsumof{\MstringX{\Glayer}}}<\auxslice\leq\WlengthX{\anycol}{\Glayer}{\themod}}\colsumX{\anycolX{\WinvOX{\anycol}{\auxslice}{\Glayer}{\themod}}}
  }\\
  \hspace{.5em}&=&
  \textstyle\sum_{\layerbackinsaltXX{\Glayer}{\Tsumof{\MstringaltX{\Glayer}}}<\auxslice\leq\critsliceX{\Glayer}}\colsumX{\anycolX{\WinvOX{\anycol}{\auxslice}{\Glayer}{\themod}}}+\colsumX{\anycolX{\WinvOX{\anycol}{\critsliceX{\Glayer}+1}{\Glayer}{\themod}}}\\
 &&\hspace{5em}\textstyle{}+ \colsumX{\anycolX{\WinvOX{\anycol}{\critsliceX{\Glayer}+2}{\Glayer}{\themod}}}+\sum_{\critsliceX{\Glayer}+2<\auxslice\leq 2+\WlengthX{\anycolalt}{\Glayer}{\themod}}\colsumX{\anycolX{\WinvOX{\anycol}{\auxslice}{\Glayer}{\themod}}}\\
  &=&\textstyle\sum_{\layerbackinsaltXX{\Glayer}{\Tsumof{\MstringX{\Glayer}}}<\auxslice\leq\critsliceX{\Glayer}}\colsumX{\anycolaltX{\WinvOX{\anycolalt}{\auxslice}{\Glayer}{\themod}}}+\colsumX{\newcol}\\
  &&\hspace{8.5em}\textstyle{}+ \colsumX{\newcol^\ast}+\sum_{\critsliceX{\Glayer}+2<\auxslice\leq 2+\WlengthX{\anycolalt}{\Glayer}{\themod}}\colsumX{\anycolaltX{\WinvOX{\anycolalt}{\auxslice-2}{\Glayer}{\themod}}}\\
  &=&\textstyle\sum_{\layerbackinsaltXX{\Glayer}{\Tsumof{\MstringaltX{\Glayer}}}<\auxslicealt\leq\WlengthX{\anycolalt}{\Glayer}{\themod}}\colsumX{\anycolaltX{\WinvOX{\anycolalt}{\auxslicealt}{\Glayer}{\themod}}}\\
  &=&0.  
\end{IEEEeqnarray*}
\par
If $\critsliceX{\Glayer}<\layerbackinsaltXX{\Glayer}{\Tsumof{\MstringaltX{\Glayer}}}$ instead, then $\layerbackinsXX{\Glayer}{\Tsumof{\MstringX{\Glayer}}}=2+\layerbackinsaltXX{\Glayer}{\Tsumof{\MstringaltX{\Glayer}}}$ and hence in particular $\critsliceX{\Glayer}+2<\layerbackinsXX{\Glayer}{\Tsumof{\MstringX{\Glayer}}}$. Consequently, Lem\-ma~\hyperref[result:nonzero_modulus-downward_closure-computation-third_helper-6]{\ref*{result:nonzero_modulus-downward_closure-computation-third_helper}~\ref*{result:nonzero_modulus-downward_closure-computation-third_helper-6}} gives
\begin{IEEEeqnarray*}{rCl}
  \textstyle \sum_{\layerbackinsXX{\Glayer}{\Tsumof{\MstringX{\Glayer}}}<\auxslice\leq\WlengthX{\anycol}{\Glayer}{\themod}}\colsumX{\anycolX{\WinvOX{\anycol}{\auxslice}{\Glayer}{\themod}}}&=&\textstyle\sum_{2+\layerbackinsaltXX{\Glayer}{\Tsumof{\MstringaltX{\Glayer}}}<\auxslice\leq 2+\WlengthX{\anycolalt}{\Glayer}{\themod}}\colsumX{\anycolaltX{\WinvOX{\anycolalt}{\auxslice-2}{\Glayer}{\themod}}}\\
  &=&\textstyle\sum_{\layerbackinsaltXX{\Glayer}{\Tsumof{\MstringaltX{\Glayer}}}<\auxslicealt\leq \WlengthX{\anycolalt}{\Glayer}{\themod}}\colsumX{\anycolaltX{\WinvOX{\anycolalt}{\auxslicealt}{\Glayer}{\themod}}}\\
  &=&0.
\end{IEEEeqnarray*}
\par
\emph{Case~6.2.} If $\Glayer=\turnlayer$, then, as in Step~5, it is critical for each of the three sums that $\layerbackinsaltXX{\turnlayer}{\turnslice-2}=\critsliceX{\turnlayer}$, regardless of whether $\turnslice$ is $2$ or not.
\par
\emph{Case~6.2.1.} If $\turnslice=2$, then $1=\turnslice-1$ and thus $\layerbackinsXX{\turnlayer}{1}=1+\layerbackinsaltXX{\turnlayer}{\turnslice-2}=1+\layerbackinsaltXX{\turnlayer}{0}=1$. Therefore, $\sum_{1\leq \auxslice<\layerbackinsXX{\turnlayer}{1}}\colsumX{\anycolX{\WinvOX{\anycol}{\auxslice}{\turnlayer}{\themod}}}$ is trivially zero.
\par
If, alternatively, $2<\turnslice$, then  $\layerbackinsXX{\turnlayer}{1}=\layerbackinsaltXX{\turnlayer}{1}$ by  $1<\turnslice-1$. Moreover, $\layerbackinsaltXX{\turnlayer}{1}\leq \layerbackinsaltXX{\turnlayer}{\turnslice-2}$ since $1\leq \turnslice-2$ and since $\layerbackinsaltX{\turnlayer}$ is in particular non\-/decreasing. The conclusion that thus $\layerbackinsXX{\turnlayer}{1}=\layerbackinsaltXX{\turnlayer}{1}\leq \critsliceX{\turnlayer}$ is the reason why Lem\-ma~\hyperref[result:nonzero_modulus-downward_closure-computation-third_helper-6]{\ref*{result:nonzero_modulus-downward_closure-computation-third_helper}~\ref*{result:nonzero_modulus-downward_closure-computation-third_helper-6}} implies
\begin{IEEEeqnarray*}{rCl}
  \textstyle  \sum_{1\leq \auxslice<\layerbackinsXX{\turnlayer}{1}}\colsumX{\anycolX{\WinvOX{\anycol}{\auxslice}{\turnlayer}{\themod}}}
  &=&\textstyle\sum_{1\leq \auxslicealt<\layerbackinsaltXX{\turnlayer}{1}}\colsumX{\anycolaltX{\WinvOX{\anycolalt}{\auxslicealt}{\turnlayer}{\themod}}}
  =0.
\end{IEEEeqnarray*}
\par
\emph{Case~6.2.2.} For any $\Gslice\in\SYnumbers{\Tsumof{\MstringX{\turnlayer}}}$ with $1<\Gslice$ and the associated sum $\sum_{\layerbackinsXX{\turnlayer}{\Gslice-1}<\auxslice<\layerbackinsXX{\turnlayer}{\Gslice}}\colsumX{\anycolX{\WinvOX{\anycol}{\auxslice}{\turnlayer}{\themod}}}$ four subcases can be considered.
\par
If $\Gslice<\turnslice-1$, then also $\Gslice-1<\turnslice-1$ and thus both $\layerbackinsXX{\turnlayer}{\Gslice-1}=\layerbackinsaltXX{\turnlayer}{\Gslice-1}$ and $\layerbackinsXX{\turnlayer}{\Gslice}=\layerbackinsaltXX{\turnlayer}{\Gslice}$. Since $\Gslice\leq \turnslice-2$, moreover, $\layerbackinsaltXX{\turnlayer}{\Gslice}\leq \layerbackinsaltXX{\turnlayer}{\turnslice-2}=\critsliceX{\turnlayer}$ since $\layerbackinsX{\turnlayer}$ is non\-/decreasing. Therefore, by Lem\-ma~\hyperref[result:nonzero_modulus-downward_closure-computation-third_helper-6]{\ref*{result:nonzero_modulus-downward_closure-computation-third_helper}~\ref*{result:nonzero_modulus-downward_closure-computation-third_helper-6}}
\begin{IEEEeqnarray*}{rCl}
  \textstyle \sum_{\layerbackinsXX{\turnlayer}{\Gslice-1}<\auxslice<\layerbackinsXX{\turnlayer}{\Gslice}}\colsumX{\anycolX{\WinvOX{\anycol}{\auxslice}{\turnlayer}{\themod}}} &=&\textstyle\sum_{\layerbackinsaltXX{\turnlayer}{\Gslice-1}<\auxslicealt<\layerbackinsaltXX{\turnlayer}{\Gslice}}\colsumX{\anycolaltX{\WinvOX{\anycolalt}{\auxslicealt}{\turnlayer}{\themod}}}
  =0.
\end{IEEEeqnarray*}
\par 
If $\Gslice=\turnslice-1$, and thus $\Gslice-1=\turnslice-2$, then, by definition, $\layerbackinsXX{\turnlayer}{\Gslice-1}=\layerbackinsaltXX{\turnlayer}{\turnslice-2}$ and $\layerbackinsXX{\turnlayer}{\Gslice}=1+\layerbackinsaltXX{\turnlayer}{\turnslice-2}=1+\layerbackinsXX{\turnlayer}{\Gslice-1}$. In consequence, there are no $\auxslice$ with $\layerbackinsXX{\turnlayer}{\Gslice-1}<\auxslice<\layerbackinsXX{\turnlayer}{\Gslice}$, whence  $ \sum_{\layerbackinsXX{\turnlayer}{\Gslice-1}<\auxslice<\layerbackinsXX{\turnlayer}{\Gslice}}\colsumX{\anycolX{\WinvOX{\anycol}{\auxslice}{\turnlayer}{\themod}}}=0$.
\par
Similarly, if $\Gslice=\turnslice$, then $\layerbackinsXX{\turnlayer}{\Gslice-1}=\layerbackinsXX{\turnlayer}{\turnslice-1}=1+\layerbackinsaltXX{\turnlayer}{\turnslice-2}$ and $\layerbackinsXX{\turnlayer}{\Gslice}=\layerbackinsXX{\turnlayer}{\turnslice}=2+\layerbackinsaltXX{\turnlayer}{\turnslice-2}=1+\layerbackinsXX{\turnlayer}{\Gslice-1}$ and thus $ \sum_{\layerbackinsXX{\turnlayer}{\Gslice-1}<\auxslice<\layerbackinsXX{\turnlayer}{\Gslice}}\colsumX{\anycolX{\WinvOX{\anycol}{\auxslice}{\turnlayer}{\themod}}}=0$.
\par
The last possibility is that $\turnslice<\Gslice$. By $\turnslice\leq \Gslice-1$, then  $\layerbackinsXX{\turnlayer}{\Gslice-1}=2+\layerbackinsaltXX{\turnlayer}{\Gslice-3}$ as well as $\layerbackinsXX{\turnlayer}{\Gslice}=2+\layerbackinsaltXX{\turnlayer}{\Gslice-2}$. Furthermore, $\turnslice-2\leq \Gslice-3$ and therefore $\critsliceX{\turnlayer}=\layerbackinsaltXX{\turnlayer}{\turnslice-2}\leq \layerbackinsaltXX{\turnlayer}{\Gslice-2}$, trivially  if $\turnslice=2$. In particular, $\critsliceX{\turnlayer}+2\leq \layerbackinsXX{\turnlayer}{\Gslice-1}$. For that reason, any $\auxslicealt$ with $\layerbackinsaltXX{\turnlayer}{\Gslice-3}<\auxslicealt$ satisfies $\critsliceX{\turnlayer}+2<\auxslicealt$. Hence, Lem\-ma~\hyperref[result:nonzero_modulus-downward_closure-computation-third_helper-6]{\ref*{result:nonzero_modulus-downward_closure-computation-third_helper}~\ref*{result:nonzero_modulus-downward_closure-computation-third_helper-6}} shows
\begin{IEEEeqnarray*}{rCl}
  \textstyle  \sum_{\layerbackinsXX{\turnlayer}{\Gslice-1}<\auxslice<\layerbackinsXX{\turnlayer}{\Gslice}}\colsumX{\anycolX{\WinvOX{\anycol}{\auxslice}{\turnlayer}{\themod}}} &=&\textstyle\sum_{\layerbackinsaltXX{\turnlayer}{\Gslice-3}<\auxslicealt<\layerbackinsaltXX{\turnlayer}{\Gslice-2}}\colsumX{\anycolaltX{\WinvOX{\anycolalt}{\auxslicealt}{\turnlayer}{\themod}}}
  =0,
\end{IEEEeqnarray*}
even if $\turnslice=2$ and $\Gslice=3$ and thus $\layerbackinsaltXX{\turnlayer}{\Gslice-3}=\layerbackinsaltXX{\turnlayer}{0}=0$ since then also $\layerbackinsaltXX{\turnlayer}{\Gslice-2}=\layerbackinsaltXX{\turnlayer}{1}$.
\par
\emph{Case~6.2.3.} Since $\turnslice\leq \Tsumof{\MstringX{\turnlayer}}$ and since $\Tsumof{\MstringX{\turnlayer}}=\Tsumof{\MstringaltX{\turnlayer}}+2$ the definition of $\layerbackinsX{\turnlayer}$ implies $\layerbackinsXX{\turnlayer}{\Tsumof{\MstringX{\turnlayer}}}=2+\layerbackinsaltXX{\turnlayer}{\Tsumof{\MstringX{\turnlayer}}-2}=2+\layerbackinsaltXX{\turnlayer}{\Tsumof{\MstringaltX{\turnlayer}}}$. Since  $\layerbackinsaltX{\turnlayer}$ is strictly increasing the fact that $\turnslice-2<\turnslice\leq \Tsumof{\MstringaltX{\turnlayer}}$ also ensures that $\critsliceX{\turnlayer}=\layerbackinsaltXX{\turnlayer}{\turnslice-2}<\layerbackinsaltXX{\turnlayer}{\Tsumof{\MstringaltX{\turnlayer}}}$, and thus $2+\critsliceX{\turnlayer}<\layerbackinsXX{\turnlayer}{\Tsumof{\MstringX{\turnlayer}}}$. As, moreover, $\WlengthX{\anycol}{\turnlayer}{\themod}=\WlengthX{\anycolalt}{\turnlayer}{\themod}+2$  by Lem\-ma~\hyperref[result:nonzero_modulus-downward_closure-computation-third_helper-4]{\ref*{result:nonzero_modulus-downward_closure-computation-third_helper}~\ref*{result:nonzero_modulus-downward_closure-computation-third_helper-4}}, applying Lem\-ma~\hyperref[result:nonzero_modulus-downward_closure-computation-third_helper-6]{\ref*{result:nonzero_modulus-downward_closure-computation-third_helper}~\ref*{result:nonzero_modulus-downward_closure-computation-third_helper-6}} shows
\begin{IEEEeqnarray*}{rCl}
  \textstyle  \sum_{\layerbackinsXX{\turnlayer}{\Tsumof{\MstringX{\turnlayer}}}<\auxslice\leq \WlengthX{\anycol}{\turnlayer}{\themod}}\colsumX{\anycolX{\WinvOX{\anycol}{\auxslice}{\turnlayer}{\themod}}}&=&\textstyle\sum_{2+\layerbackinsaltXX{\turnlayer}{\Tsumof{\MstringaltX{\turnlayer}}}<\auxslice\leq 2+\WlengthX{\anycolalt}{\turnlayer}{\themod}}\colsumX{\anycolaltX{\WinvOX{\anycolalt}{\auxslice-2}{\turnlayer}{\themod}}}\\
  &=&\textstyle\sum_{\layerbackinsaltXX{\turnlayer}{\Tsumof{\MstringaltX{\turnlayer}}}<\auxslicealt\leq \WlengthX{\anycolalt}{\turnlayer}{\themod}}\colsumX{\anycolaltX{\WinvOX{\anycolalt}{\auxslicealt}{\turnlayer}{\themod}}}\\
  &=&0.
\end{IEEEeqnarray*}
\par
In conclusion, $\MstringX{\Glayer}\erasabletoX\WllX{\anycol}{\Glayer}{\themod}$ by Lem\-ma~\ref{result:reducing_relation-equivalent_description}, as claimed, which completes the proof.  
\end{proof}

The below example illustrates the induction step in the proof of Pro\-po\-si\-tion~\ref{result:nonzero_modulus-downward_closure-computation}.
\begin{example}
  \label{example:induction_step}
    \newcommand{\numberofturnsOX}[2]{\mathsf{t}(#1,#2)}
  \newcommand{\somenumber}{x}
  \newcommand{\layercolor}{c}
  \newcommand{\layercolorX}[1]{\layercolor_{#1}}
  \newcommand{\turnlayer}{\hat{\Glayer}}
  \newcommand{\turnslice}{\hat{\Gslice}}
  \newcommand{\layerbackins}{h}
  \newcommand{\layerbackinsX}[1]{\layerbackins_{#1}}
  \newcommand{\layerbackinsXX}[2]{\layerbackins_{#1|#2}}  
  \newcommand{\layerbackinsalt}{\layerbackins'}
  \newcommand{\layerbackinsaltX}[1]{\layerbackinsalt_{#1}}
  \newcommand{\layerbackinsaltXX}[2]{\layerbackinsalt_{#1|#2}}  
  \newcommand{\turncolor}{c_2}
  \newcommand{\precedingcolor}{c_1}
  \newcommand{\pointofinsertion}{\tilde{k}}
  \newcommand{\leadingposX}[1]{\tilde{\nu}_{#1}}
  \newcommand{\critpos}{\hat{k}}
  \newcommand{\newcol}{c}
  \newcommand{\critcol}{\hat{c}}
  \newcommand{\critsliceX}[1]{\theta_{#1}}  
  In the case where $\themod=3$ the induction step in the proof of Pro\-po\-si\-tion~\ref{result:nonzero_modulus-downward_closure-computation} might require the construction of $\anycol$ for $(\Mstring,\Mlevel)$, where  $\MstringX{1}=\Swhite$ and $\MstringX{2}=\Sempty$  and $\MstringX{3}=\Swhite\Swhite\Sblack\Sblack$ and $\Mlevel=1$. If $\turnlayer=3$ and $\turnslice=3$, then $\MstringXX{\turnlayer}{\turnslice-1}\neq \MstringXX{\turnlayer}{\turnslice}$. Hence, $\anycol$ is not already provided by Lem\-ma~\ref{result:nonzero_modulus-downward_closure-computation-second_helper}. Removing $\MstringXX{\turnlayer}{\turnslice-1} \MstringXX{\turnlayer}{\turnslice}$ from $\Mstring$ produces $\Mstringalt$ with $\MstringaltX{1}=\Swhite$ and $\MstringaltX{2}=\Sempty$  and $\MstringaltX{3}=\Swhite\Sblack$.
      \begin{IEEEeqnarray*}{C}
      \begin{tikzpicture}
  \def\Dx{1}
  \def\Dy{0.75}
  \def\Dp{0.75}
  \node at ({0*\Dx},{1*\Dy}) {$\MstringX{1}$};
  \node at ({0*\Dx},{2*\Dy}) {$\MstringX{2}$};
  \node at ({0*\Dx},{3*\Dy}) {$\MstringX{3}$};
  \node[anchor=west] at ({.5*\Dx},{3*\Dy}) {$\Swhite\Swhite\Sblack\Sblack$};
  \node[anchor=west] at ({.5*\Dx},{1*\Dy}) {$\Swhite$};
  \node at ({4*\Dx},{1*\Dy}) {$\MstringaltX{1}$};
  \node at ({4*\Dx},{2*\Dy}) {$\MstringaltX{2}$};
  \node at ({4*\Dx},{3*\Dy}) {$\MstringaltX{3}$};
  \node[anchor=west] at ({4.5*\Dx},{3*\Dy}) {$\Swhite\Sblack$};
  \node[anchor=west] at ({4.5*\Dx},{1*\Dy}) {$\Swhite$};
  \node at ({8.*\Dx+0*\Dp},{1*\Dy}) {$\Swhite$};
  \node at ({8.*\Dx+1*\Dp},{2*\Dy}) {$\Swhite$};
  \node at ({8.*\Dx+2*\Dp},{3*\Dy}) {$\Swhite$};
  \node at ({8.*\Dx+3*\Dp},{3*\Dy}) {$\Sblack$};
  \node at ({8.*\Dx+4*\Dp},{2*\Dy}) {$\Sblack$};
  \draw[->] ({2.25*\Dx+0*\Dp},{2*\Dy}) -- ({2.75*\Dx+0*\Dp},{2*\Dy});
  \node at ({6.5*\Dx+0*\Dp},{2*\Dy}) {${}\wrerasabletoX{\themod}\wrmorph{\themod}$};
  \node at ({8.*\Dx+2*\Dp},{0*\Dy}) {$\anycolalt$};
\end{tikzpicture}
\end{IEEEeqnarray*}
\par
  A preimage of the bound for $(\Mstringalt,\Mlevelalt)$ which the induction hypothesis might give is $\anycolalt=\Swhite\Swhite\Swhite\Sblack\Sblack$. That is because $\WllX{\anycolalt}{1}{3}=\Swhite$ and $\WllX{\anycolalt}{2}{3}=\Swhite\Sblack$ and $\WllX{\anycolalt}{3}{3}=\Swhite\Sblack$. Thus, if $\layerbackinsaltX{1}$ is the identity on $\SYnumbers{1}$, if $\layerbackinsaltX{2}$ is the empty mapping $\Sfromto{\SYnumbers{0}}{\SYnumbers{2}}$, and if $\layerbackinsaltX{3}$ is the identity on $\SYnumbers{2}$, then  $\layerbackinsaltX{1},\layerbackinsaltX{2},\layerbackinsaltX{3}$ witness $(\Mstringalt,\Mlevelalt)\wrerasabletoX{3}\wrmorphX{3}{\anycolalt}$.
  \par
  In particular, $\layerbackinsaltXX{\turnlayer}{\turnslice-2}=\layerbackinsaltXX{3}{1}=1$ and thus  $\critpos=\WinvOX{\anycolalt}{\layerbackinsaltXX{3}{2}}{\turnlayer}{3}=\WinvOX{\Swhite^3\Sblack^2}{1}{3}{3}=3$. Hence, 
  $\critcol=\anycolaltX{\critpos}=\Swhite$ and $\critsliceX{1}=\critsliceX{2}=\critsliceX{3}=1$. Since $\newcol=\MstringXX{\turnlayer}{\turnslice-1}=\MstringXX{3}{2}=\Swhite$ and the supposed preimage   $\anycol=\Swhite\Swhite\Swhite(\Swhite\Swhite\Swhite\Sblack\Sblack\Sblack)\Sblack\Sblack$ of the bound for $(\Mstring,\Mlevel)$ is constructed by inserting $\newcol^\themod(\newcol^\ast)^\themod=\Swhite\Swhite\Swhite\Sblack\Sblack\Sblack$ into $\anycolalt$ at position $\critpos+1=4$.
    \begin{IEEEeqnarray*}{C}
      \begin{tikzpicture}
  \def\Dx{1}
  \def\Dy{0.75}
  \def\Dp{0.75}
  \node at ({8.*\Dx+0*\Dp},{1*\Dy}) {$\Swhite$};
  \node at ({8.*\Dx+1*\Dp},{2*\Dy}) {$\Swhite$};
  \node at ({8.*\Dx+2*\Dp},{3*\Dy}) {$\Swhite$};
  \node at ({8.*\Dx+3*\Dp},{1*\Dy}) {$\Swhite$};
  \node at ({8.*\Dx+4*\Dp},{2*\Dy}) {$\Swhite$};
  \node at ({8.*\Dx+5*\Dp},{3*\Dy}) {$\Swhite$};
  \node at ({8.*\Dx+6*\Dp},{3*\Dy}) {$\Sblack$};
  \node at ({8.*\Dx+7*\Dp},{2*\Dy}) {$\Sblack$};
  \node at ({8.*\Dx+8*\Dp},{1*\Dy}) {$\Sblack$};
  \node at ({8.*\Dx+9*\Dp},{3*\Dy}) {$\Sblack$};
  \node at ({8.*\Dx+10*\Dp},{2*\Dy}) {$\Sblack$};
  \node at ({8.*\Dx+5.5*\Dp},{0*\Dy}) {$\anycol$};  
\end{tikzpicture}
    \end{IEEEeqnarray*}
  \par
  Then $\WllX{\anycol}{1}{3}=\Swhite\Swhite\Sblack$ and $\WllX{\anycol}{2}{3}=\WllX{\anycol}{3}{3}=\Swhite\Swhite\Sblack\Sblack$. In particular, it is evident that $\Mstring$ can be obtained by canceling the $\Swhite\Sblack$ in  $\WllX{\anycol}{1}{3}$ and canceling $\WllX{\anycol}{2}{3}$ entirely and leaving $\WllX{\anycol}{3}{3}$ untouched. In fact, this is the only way of doing it.
  \par
Correspondingly, it is also what the definition of $\layerbackins$ prescribes: $\layerbackinsXX{1}{1}=\layerbackinsaltXX{1}{1}=1$ since $\Glayer=1\neq 3=\turnlayer$ and since $1\leq 1=\critsliceX{1}$. By $\Tsumof{\MstringX{2}}=0$ the empty mapping is $\layerbackinsX{2}$. Finally, at $\Glayer=\turnlayer=3$ there are four possible $\Gslice$. If $\Gslice=1$, then $\Gslice=1<2=3-1=\turnslice-1$ and hence $\layerbackinsXX{3}{1}=\layerbackinsaltXX{3}{1}=1$. By $2=3-1=\turnslice-1$, moreover, $\layerbackinsXX{3}{2}=1+\layerbackinsaltXX{\turnlayer}{\turnslice-2}=1+\layerbackinsaltXX{3}{1}=1+1=2$. Similarly,  $3=\turnslice$ and thus $\layerbackinsXX{3}{3}=2+\layerbackinsaltXX{\turnlayer}{\turnslice-2}=2+\layerbackinsaltXX{3}{1}=2+1=3$. Finally, $\turnslice=3<4$ and hence $\layerbackinsXX{3}{4}=2+\layerbackinsaltXX{\turnlayer}{\Gslice-2}=2+\layerbackinsaltXX{3}{2}=2+2=4$.
\end{example}

\subsection{Proof of the main result}

The following consequence of Pro\-po\-si\-tion~\ref{result:nonzero_modulus-downward_closure-computation} is the converse of Co\-rol\-la\-ry~\ref{result:easy_inclusion}.
\begin{corollary}
 \label{result:hard_inclusion} 
  For any closed nc subspace $\Gcompspace$ of $S^{\thedim-1}_{\Scomps,+}$  and any $\Gdegree\in\Sintegers$
  \begin{IEEEeqnarray*}{rCl}
    \IEEEeqnarraymulticol{3}{l}{
      \embe{\themod}{\Gcompspace}\left(\Scoordalg{\Gcompspace^{\{\themod\}}}_{\Gdegree}\right)
    }\\
\hspace{3em}    &\supseteq &\textstyle\left(\Scoordalg{\Gcompspace}_{\TsliceOX{\Gdegree}{\themod}}\right)^{\TlayerOX{\Gdegree}{\themod}}\otimes\left(\Scoordalg{\Gcompspace}_{\TsliceOX{\Gdegree}{\themod}-1}\right)^{\themod-\TlayerOX{\Gdegree}{\themod}} \otimes \TlayerOX{\Gdegree}{\themod}.
  \end{IEEEeqnarray*}
\end{corollary}
\begin{proof}
  Let $\MstringX{\Glayer}\in\Scolormonoid$ and $\colsumX{\MstringX{\Glayer}}=\TllX{\themod}{\Gdegree}{\Glayer}$ and $\MstringindX{\Glayer}\in\SYnumbers{\thedim}^{\Ssetmonoidalproduct \Tsumof{\MstringX{\Glayer}}}$ for any $\Glayer\in \SYnumbers{\themod}$ be arbitrary. If  $\Mstring\Seqpd (\MstringX{\Glayer})_{\Glayer\in \SYnumbers{\themod}}$ and $\Mlevel\Seqpd \TlayerOX{\Gdegree}{\themod}$, then $(\Mstring,\Mlevel)\in \Mstrings{\themod}$ by Lem\-ma~\ref{result:magic_numbers-sum}.
  \par
  Since the set $\goodset{\themod}{\thedim}$ both  contains the image of $\wrmorph{\themod}$ by  Lem\-ma~\ref{result:subalgebra_contains_image} and is downward closed with respect to $\wrerasableto{\themod}$ by Lem\-ma~\ref{result:subalgebra_downward_closed} it must also include the set $\Mstrings{\themod}$ which is the downward closure of the image of $\wrmorph{\themod}$  with respect to $\wrerasableto{\themod}$ by Pro\-po\-si\-tion~\ref{result:nonzero_modulus-downward_closure-computation}.
  Thus, $(\Mstring,\Mlevel)\in \goodset{\themod}{\thedim}$.
  \par
  This makes  $(\bigotimes_{\Glayer=1}^{\themod}(\prod_{\Gslice=1}^{\Tsumof{\MstringX{\Glayer}}}\sphereprojX{\thedim}(\gens{\MstringindXX{\Glayer}{\Gslice}}^{\MstringXX{\Glayer}{\Gslice}})))\otimes \TlayerOX{\Gdegree}{\themod}$  an element of  the image of $((\sphereprojX{\thedim})^{\otimes\themod}\otimes\Sidentity)\Scomposition \Scomps[\bigwrmorph{\themod}{\thedim}]$ by the definition of $\goodset{\themod}{\thedim}$. 
Hence, the image of  $((\spaceprojX{\Gcompspace}\Scomposition\sphereprojX{\thedim})^{\otimes\themod}\Smonoidalproduct \Sidentity)\Scomposition \Scomps[\bigwrmorph{\themod}{\thedim}]$ contains $(\bigotimes_{\Glayer=1}^{\themod}(\spaceprojX{\Gcompspace}(\sphereprojX{\thedim}(\prod_{\Gslice=1}^{\Tsumof{\MstringX{\Glayer}}}\gens{\MstringindXX{\Glayer}{\Gslice}}^{\MstringXX{\Glayer}{\Gslice}})))\otimes \TlayerOX{\Gdegree}{\themod}$. Since $\embe{\themod}{\Gcompspace}\Scomposition\spaceprojX{\Gcompspace^{\{\themod\}}}\Scomposition \sphereprojX{\thedim}=((\spaceprojX{\Gcompspace}\Scomposition\sphereprojX{\thedim})^{\otimes\themod}\Smonoidalproduct \Sidentity)\Scomposition \Scomps[\bigwrmorph{\themod}{\thedim}]$ this proves the claim. 
\end{proof}

\begin{proof}[Proof of the main result]
In the special case where $\Gcompspace$ is $\circlegroup$\-/invariant, combining Co\-rol\-la\-ries~\ref{result:easy_inclusion} and \ref{result:hard_inclusion} gives the main result. 
\end{proof}

\section{Concluding remarks}
While the main result provided some insight into the effects of the operation $\Gcompspace\mapsto \Gcompspace^{\{\themod\}}$, much  still remains to be understood (see Sec\-tion~\ref{division:concluding_remarks-open_questions}). Furthermore, there are several ways in which the construction can be generalized. Repeating the same analysis might yield useful results 
(see Sec\-tion~\ref{division:concluding_remarks-similar_constructions}).
\subsection{The original operation}
\label{division:concluding_remarks-open_questions}
\newcommand{\critlayer}{\hat{\Glayer}}
\newcommand{\firstmonomial}{a_1}
\newcommand{\secondmonomial}{a_2}

A $\ast$\-/algebra can be presented explicitly by a \emph{basis and structure constants} or implicitly by \emph{generators and relations}. The main result of the present article is an extremely simple way of  computing for $\circlegroup$\-/invariant $\Gcompspace$ a basis\-/and\-/structure\-/constants presentation of $\Scoordalg{\Gcompspace^{\{\themod\}}}$ from one of $\Scoordalg{\Gcompspace}$. But  such explicit presentations of the input $\ast$\-/algebra $\Scoordalg{\Gcompspace}$ are hard to come by in general. For most $\Gcompspace$, at best, a generators\-/and\-/relations  presentation of $\Scoordalg{\Gcompspace}$ will be available. Thus, it would be highly useful to know an easy way of producing a generators\-/and\-/relations  presentation of  $\Scoordalg{\Gcompspace^{\{\themod\}}}$ from one of $\Scoordalg{\Gcompspace}$.  
\par 
Concretely, this would mean  finding a minimal set of $\ast$\-/polynomials which generates the kernel of $\spaceprojX{\Gcompspace^{\{\themod\}}}\Scomposition \sphereprojX{\thedim}$ as a $\ast$\-/ideal of $\Scomps[\frmonoidX{\thedim}]$ if a minimal set generating the kernel of $\spaceprojX{\Gcompspace}\Scomposition \sphereprojX{\thedim}$ is known. 
Since $\embe{\themod}{\Gcompspace}$ is injective the kernel of  $\spaceprojX{\Gcompspace^{\{\themod\}}}\Scomposition \sphereprojX{\thedim}$ is exactly the same as the kernel of  $\embe{\themod}{\Gcompspace}\Scomposition \spaceprojX{\Gcompspace^{\{\themod\}}}\Scomposition \sphereprojX{\thedim}=((\spaceprojX{\Gcompspace}\Scomposition \sphereprojX{\thedim})^{\otimes\themod}\otimes\Sidentity)\Scomposition\Scomps[\bigwrmorph{\themod}{\thedim}]$. Thus, the objective is equivalently described as computing a minimal generating set of the kernel of $((\spaceprojX{\Gcompspace}\Scomposition \sphereprojX{\thedim})^{\otimes\themod}\otimes\Sidentity)\Scomposition\Scomps[\bigwrmorph{\themod}{\thedim}]$ from a minimal generating set of the kernel of $\spaceprojX{\Gcompspace}\Scomposition \sphereprojX{\thedim}$.
\par
It seems likely to me that, in order to achieve this goal, a much deeper understanding of $\bigwrmorph{\themod}{\thedim}$  will be required than the one developed in the present article.
\par
In particular, I believe it will be necessary to have an equational  description   of the image of $\bigwrmorph{\themod}{\thedim}$, one which no longer involves an existential quantifier. Even in the case $\thedim=1$, such a description has eluded me. It is easy to give necessary conditions an element $(\Mstring,\Mlevel)$ of $(\Scolormonoid)^{\Ssetmonoidalproduct\themod}\rtimes \Scyclicgroup{\themod}$ has to satisfy in order to belong to the image of $\wrmorph{\themod}$. For example, unless $(\Mstring,\Mlevel)$ is the neutral element, at least one of $\MstringXX{1}{1}=\Swhite$ and $\MstringXX{\themod}{1}=\Sblack$ has to hold since any potential $\anycol\in\Scolormonoid$ with $\wrmorphX{\themod}{\anycol}=(\Mstring,\Mlevel)$ needs to start with either $\Swhite$ or $\Sblack$. But I do not know a full set of necessary conditions. This might be a good starting point for continuing the investigation of the operation $\Gcompspace\mapsto\Gcompspace^{\{\themod\}}$ started by Banica and Bichon and continued in the present article.

\subsection{Similar constructions}
\label{division:concluding_remarks-similar_constructions}
\newcommand{\pcr}{\mathnormal{\sim}}
\newcommand{\pcrX}{\mathbin{\sim}}
\newcommand{\Gunknown}[2]{z_{#1\vert #2}}
\newcommand{\Grels}{R_{\Gcompspace}}
\newcommand{\Grel}{r}
\newcommand{\biggrwrmorph}[3]{\varphi_{#1,#2,#3}}
\newcommand{\anonymousgrmorph}{\psi_{\themod,\pcr,\Gcompspace}}
\newcommand{\embegr}{\iota_{\themod,\pcr,\Gcompspace}}
There are at least two ways of generalizing Banica and Bichon's template $\Gcompspace\mapsto \Gcompspace^{\{\themod\}}$ from \cite[Definition~6.9]{BanicaBichon2017b}. One is to also allow crossed products with the \emph{infinite} cyclic group, rather than only  finite cyclic groups. The other is to permit \emph{less commutative powers} than the tensor power. 
At the purely $\ast$\-/algebraic level, the following framework covers both those possibilities simultaneously.
\par 
Differently from the assumption so far,  $\themod$ will henceforth be allowed (but not required) to be $0$. If $\TlayerOX{\Gpos}{0}\Seqpd \Gpos$ for any $\Gpos\in\Sintegers$, then $\TlayerOX{\Sargph}{\themod}$ is defined, no matter the value of $\themod$,  (whereas $\TsliceOX{\Sargph}{\themod}$ need not be). Likewise, if $\Scyclicgroup{0}\Seqpd \Sintegers$, then $\Scyclicgroup{\themod}$ is always well\-/defined. This change will account for the aforementioned possibility of admitting crossed products with the infinite cyclic group. 
\par
The second modification is to replace the tensor power by a graph power. Thus, a second parameter  enters into the construction,  a partial commutation   relation $\pcr$ on $\Scyclicgroup{\themod}$ which is invariant under the regular action of $\Scyclicgroup{\themod}$. For any closed nc subspace $\Gcompspace$ of $S^{\thedim-1}_{\Scomps,+}$, what used to be  $\Scoordalg{\Gcompspace}^{\otimes \themod}$ in the polynomial version of Banica and Bichon's construction will now be $\Scoordalg{\Gcompspace}^{\ast (\Scyclicgroup{\themod},\pcr)}$,  
the initial $\ast$\-/algebra generated by a $\Scyclicgroup{\themod}$\-/indexed family of copies of $\Scoordalg{\Gcompspace}$ where two distinct copies commute if the pair of their $\Scyclicgroup{\themod}$\-/indices belongs to $\pcr$. The assumption that $\pcr$ is $\Scyclicgroup{\themod}$\-/invariant ensures  the existence of the crossed product $\Scoordalg{\Gcompspace}^{\ast (\Scyclicgroup{\themod},\pcr)}\rtimes \Scyclicgroup{\themod}$, where $\Scyclicgroup{\themod}$ permutes the copies of $\Scoordalg{\Gcompspace}$.
\par
In detail, the construction goes as follows. Let $(\frmonoidX{\thedim})^{\ast (\Scyclicgroup{\themod},\pcr)}\rtimes \Scyclicgroup{\themod}$ denote the universal $\ast$\-/monoid generated by
a family of elements $(\Gunknown{\Glayer}{\anyind})_{(\Glayer,\anyind)\in \Scyclicgroup{\themod}\Ssetmonoidalproduct \SYnumbers{\thedim}}$ and an additional element $\tau$ such that
\begin{itemize}
\item $\Gunknown{\GlayerI{1}}{\anyindX{1}}\Gunknown{\GlayerI{2}}{\anyindX{2}}=\Gunknown{\GlayerI{2}}{\anyindX{2}}\Gunknown{\GlayerI{1}}{\anyindX{1}}$ and $\Gunknown{\GlayerI{1}}{\anyindX{1}}\Gunknown{\GlayerI{2}}{\anyindX{2}}^\ast=\Gunknown{\GlayerI{2}}{\anyindX{2}}^\ast\Gunknown{\GlayerI{1}}{\anyindX{1}}$ for any pair $(\GlayerI{1},\GlayerI{2})$ of elements of $\Scyclicgroup{\themod}$ with $\GlayerI{1}\pcrX \GlayerI{2}$ and any pair $(\anyindX{1},\anyindX{2})$ of elements of $\SYnumbers{\thedim}$,
\item $\tau\tau^\ast=1$ and $\tau^\ast\tau=1$ as well as $\tau^{\themod}=1$, and
\item $\tau \Gunknown{\Glayer}{\anyind}= \Gunknown{\TlayerOX{\Glayer+1}{\themod}}{\anyind}\tau$ and $\tau \Gunknown{\Glayer}{\anyind}^\ast= \Gunknown{\TlayerOX{\Glayer+1}{\themod}}{\anyind}^\ast \tau$ for any $\Glayer\in \Scyclicgroup{\themod}$ and any $\anyind\in\SYnumbers{\thedim}$.
\end{itemize}
\par 
Moreover, let $\biggrwrmorph{\themod}{\pcr}{\thedim}$ be the unique morphism $\Sfromto{\frmonoidX{\thedim}}{(\frmonoidX{\thedim})^{\ast (\Scyclicgroup{\themod},\pcr)}\rtimes \Scyclicgroup{\themod}}$  of  $\ast$\-/monoids with $\gens{\anyind}\mapsto \Gunknown{1}{\anyind}\tau$ for any $\anyind\in\SYnumbers{\themod}$.
Since the free vector space functor $\Scomps[\Sargph]$ is strong monoidal  $\Scomps[(\frmonoidX{\thedim})^{\ast (\Scyclicgroup{\themod},\pcr)}\rtimes \Scyclicgroup{\themod}]$ and $\Scomps[\frmonoidX{\thedim}]^{\ast (\Scyclicgroup{\themod},\pcr)}\rtimes \Scyclicgroup{\themod}$ can be identified. Therefore, $\Scomps[\biggrwrmorph{\themod}{\pcr}{\thedim}]$ can be interpreted as a $\ast$\-/algebra mor\-phism  $\Sfromto{\Scomps[\frmonoidX{\thedim}]}{\Scomps[\frmonoidX{\thedim}]^{\ast (\Scyclicgroup{\themod},\pcr)}\rtimes \Scyclicgroup{\themod}}$.
\par
The fact that $\tau$ is unitary is enough to ensure for any closed nc subspace $\Gcompspace$ of $S^{\thedim-1}_{\Scomps,+}$ the existence of a $\ast$\-/algebra morphism $\anonymousgrmorph$ with $\anonymousgrmorph\Scomposition \sphereprojX{\thedim}=((\spaceprojX{\Gcompspace}\Scomposition \sphereprojX{\thedim})^{\ast(\Scyclicgroup{\themod},\pcr)}\otimes\Sidentity)\Scomposition \Scomps[\biggrwrmorph{\themod}{\pcr}{\thedim}]$.
\begin{IEEEeqnarray*}{rCl}
  \begin{tikzpicture}
    \def\Mx{1cm}
    \def\My{1cm}
    \node (fr) at ({0*\Mx},{4*\Mx}) {$\Scomps[\frmonoidX{\thedim}]$};
    \node (frwr) at ({4.5*\Mx},{4*\Mx}) {$\Scomps[\frmonoidX{\thedim}]^{\ast(\Scyclicgroup{\themod},\pcr)}\rtimes\Scyclicgroup{\themod}$};
    \node (sp) at ({0*\Mx},{2*\Mx}) {$\Scoordalg{S^{\thedim-1}_{\Scomps,+}}$};
    \node (spwr) at ({4.5*\Mx},{2*\Mx}) {$\Scoordalg{S^{\thedim-1}_{\Scomps,+}}^{\ast(\Scyclicgroup{\themod},\pcr)}\rtimes\Scyclicgroup{\themod}$};
    \node (xhl) at ({0*\Mx},{0*\Mx}) {$\Scoordalg{\Gcompspace^{\{\themod,\pcr\}}}$};
    \node (x) at ({-3*\Mx},{2*\Mx}) {$\Scoordalg{\Gcompspace}$};    
    \node (xwr) at ({4.5*\Mx},{0*\Mx}) {$\Scoordalg{\Gcompspace}^{\ast(\Scyclicgroup{\themod}, \pcr)}\rtimes\Scyclicgroup{\themod}$};
    \draw[commutative diagrams/two heads] (fr) to node[left]  {$\sphereprojX{\thedim}$}  (sp);
    \draw[commutative diagrams/two heads] (sp) to node[above] {$\spaceprojX{\Gcompspace}$} (x);
    \draw[commutative diagrams/two heads] (sp) to node [left] {$\spaceprojX{\Gcompspace^{\{\themod,\pcr\}}}$} (xhl);
    \draw[commutative diagrams/to head] (fr) to node[above]  {$\Scomps[\biggrwrmorph{\themod}{\pcr}{\thedim}]$} (frwr);
    \draw[commutative diagrams/two heads] (frwr) to node[right]  {$(\sphereprojX{\thedim})^{\ast(\Scyclicgroup{\themod},\pcr)}\Smonoidalproduct \Sidentity$} (spwr);
    \draw[commutative diagrams/two heads] (spwr) to node[right]  {$(\spaceprojX{\Gcompspace})^{\ast(\Scyclicgroup{\themod},\pcr)}\Smonoidalproduct \Sidentity$} (xwr);
    \draw[commutative diagrams/to head, commutative diagrams/hook] (xhl) to node[below]  {$\embegr$} (xwr);
    \draw[commutative diagrams/to head, densely dotted] (sp) to node[below left = {-.2cm}]  {$\anonymousgrmorph$} (xwr);    
  \end{tikzpicture}
\end{IEEEeqnarray*}
Thus, one may define a $\ast$\-/algebra $\Scoordalg{\Gcompspace^{\{\themod,\pcr\}}}$ as the image of $\anonymousgrmorph$, and $\spaceprojX{\Gcompspace^{\{\themod,\pcr\}}}$ and $\embegr$ as the surjective respectively injective parts of the image factorization of $\anonymousgrmorph$.
\par
And, Banica and Bichon's construction corresponds exactly to the case where $0<\themod$ and where $\pcr$ is the maximal commutation relation $\SYnumbers{\themod}^{\Ssetmonoidalproduct 2}\backslash \{(\Glayer,\Glayer)\Ssetbuilder \Glayer\in \SYnumbers{\themod}\}$, which allows any two distinct copies to commute.
\par
Of course, the same question asked by Banica and Bichon about their operation can be asked about $\Gcompspace\mapsto \Gcompspace^{\{\themod,\pcr\}}$ for  $\themod=0$ or $\pcr$ not necessarily maximal: How does one compute a generators-and-relations presentation of $\Scoordalg{\Gcompspace^{\{\themod,\pcr\}}}$ from one of $\Scoordalg{\Gcompspace}$?
\par 
In \cite[Chapter~3]{Mang2022}  an answer was found for, mainly, $\Gcompspace$ equal to $U_{\theuniorigdim}$ or $U_{\theuniorigdim}^+$ in the case where $\thedim=\theuniorigdim^2$, where $\themod=0$, and where $\pcr$ is of the form $\{(\GlayerI{1},\GlayerI{2})\in\Sintegers^{\Ssetmonoidalproduct 2}\Ssetbuilder |\GlayerI{1}-\GlayerI{2}|\notin D \}$ for an additive subsemigroup $D$ of $\Sintegersp$. However, the proof  strategy used there relies heavily on the fact that $U_{\theuniorigdim}$ and $U_{\theuniorigdim}^+$ are quantum groups. And, I do not see how to generalize it to arbitrary $\Gcompspace$.
\par
In the face of these difficulties, it is a natural question whether the analysis carried out in the present article can be repeated successfully for the general construction $\Gcompspace\mapsto \Gcompspace^{\{\themod,\pcr\}}$. If so, it would at least yield a way of computing for $\circlegroup$\-/invariant $\Gcompspace$ a basis\-/and\-/structure\-/constants\-/presentation of $\Scoordalg{\Gcompspace^{\{\themod,\pcr\}}}$ from one of $\Scoordalg{\Gcompspace}$.

\printbibliography
\end{document}